\documentclass[11pt,oneside,reqno]{amsart}

\usepackage{fullpage}
\usepackage{amsmath}
\usepackage{amsthm,amsfonts,amssymb,amsmath,amsxtra,mathtools}
\usepackage[dvipsnames]{xcolor}
\usepackage[all]{xy}
\SelectTips{cm}{}
\usepackage{tikz}
\usepackage{verbatim}
\usepackage{todonotes}
\usepackage{mathrsfs}
\usepackage{import}

\RequirePackage{xspace}
\RequirePackage{etoolbox}
\RequirePackage{varwidth}
\RequirePackage{enumitem}
\RequirePackage{tensor}
\RequirePackage{mathtools}
\RequirePackage{longtable}
\RequirePackage{multirow}
\RequirePackage{makecell}
\RequirePackage{bigints}

\usepackage[backref=page]{hyperref} %

\newcommand{\chv}{\chi_{V}^{\Gamma}}

\newcommand{\disc}{{\mathrm{disc}}}

\newcommand{\val}{{\mathrm{val}}}

\DeclareMathOperator{\tr}{Tr}

\newcommand{\U}{\mathrm{U}}

\DeclareMathOperator{\vol}{vol}

\newcommand{\isoarrow}{%
	\ifbool{@display}{\overset{\sim}{\longrightarrow}}{\xrightarrow\sim}%
}

\newcommand{\Herm}{\mathrm{Herm}}

\newcommand{\Den}{\mathrm{Den}}

\newcommand{\Nor}{\mathrm{Nor}}

\newcommand{\of}{\mathcal{O}_F}
\newcommand{\res}{\textup{res}}

\DeclareFontFamily{U}{matha}{\hyphenchar\font45}
\DeclareFontShape{U}{matha}{m}{n}{
	<5> <6> <7> <8> <9> <10> gen * matha
	<10.95> matha10 <12> <14.4> <17.28> <20.74> <24.88> matha12
}{}
\DeclareSymbolFont{matha}{U}{matha}{m}{n}
\DeclareFontFamily{U}{mathx}{\hyphenchar\font45}
\DeclareFontShape{U}{mathx}{m}{n}{
	<5> <6> <7> <8> <9> <10>
	<10.95> <12> <14.4> <17.28> <20.74> <24.88>
	mathx10
}{}
\DeclareSymbolFont{mathx}{U}{mathx}{m}{n}

\DeclareMathSymbol{\obot}         {2}{matha}{"6B}

\newcommand{\A}{\mathbb{A}}

\newcommand{\Q}{\mathbb{Q}}
\newcommand{\Z}{\mathbb{Z}}

\newcommand{\Oo}{\mathcal{O}}

\newcommand{\cM}{\mathcal{M}}
\newcommand{\cH}{H}

\newcommand{\GL}{\mathrm{GL}}

\newcommand{\Sym}{\mathrm{Sym}}

\newcommand{\tc}{\textcolor{Cyan}}

\newcommand{\diag}{\mathrm{Diag}}

\newcommand{\Pden}{\mathrm{Pden}}

\newcommand{\den}{\mathrm{Den}}

\newcommand{\rep}{\textup{Rep}}
\newcommand{\rrep}{\textup{Rep}^{r}}
\newcommand{\gr}{\boldsymbol{\textup{G}}_n(\mathbb{A})}

\newtheorem{theorem}{Theorem}[subsection]
\newtheorem{corollary}[theorem]{Corollary}
\newtheorem{proposition}[theorem]{Proposition}
\newtheorem{lemma}[theorem]{Lemma}
\newtheorem{remark}[theorem]{Remark}

\theoremstyle{definition}
\newtheorem{definition}[theorem]{Definition}
\newtheorem{example}[theorem]{Example}

\numberwithin{equation}{subsection}

\date{\today}
\title{Functional equations for local density polynomials, intertwining operators and local gamma factors}

\author{Qiao He}
\address{Zhizhen School of Interdisciplinary Mathematical Sciences,
  The Chinese University of Hong Kong,
  Shatin, New Territories, Hong Kong SAR, China \newline 
  \& \newline
  Hetao Institute of Mathematics and Interdisciplinary Sciences, Shenzhen-Hong Kong International Science Park 3 Binlang Road, Futian District, Shenzhen, Guangdong Province, China}
\email{qiaohe@cuhk.edu.hk}

\author{Chao Li}
\address{Department of Mathematics, Columbia University,
  2990 Broadway, New York, NY 10027, USA}
\email{chaoli@math.columbia.edu}

\author{Yousheng Shi}
\address{School of Mathematical Sciences, Zhejiang University,
  866 Yuhangtang Road, Hangzhou 310058, China}
\email{0023140@zju.edu.cn}

\author{Tonghai Yang}
\address{Department of Mathematics, University of Wisconsin--Madison,
  480 Lincoln Drive, Madison, WI 53706, USA}
\email{thyang@math.wisc.edu}

\author{Baiqing Zhu}
\address{Department of Mathematics, Princeton University,
  Fine Hall, Washington Road, Princeton, NJ 08540, USA}
\email{bz6439@princeton.edu}

\begin{document}
	\begin{abstract}
	We extend the classical functional equation for local density polynomials
    from self-dual lattices to vertex lattices in both the orthogonal
    and unitary cases. Along the way, we establish explicit formulas for the intertwining operator acting on the corresponding Siegel--Weil sections (including the non-spherical ones), the local $\gamma$-factors in the functional equations of Whittaker functions and obtain an explicit functional equation for the associated Eisenstein series. In contrast with the previous methods, all the computation uses only the theory of local quadratic/Hermitian forms, hence answering a question of Kitaoka. In particular, we totally avoid the Gindikin--Karpelevich method and the functional equation of zeta integrals attached to prehomogeneous spaces.
	\end{abstract}
	
	\maketitle
	\tableofcontents

	\section{Introduction}
	\subsection{Background}
	Assume $E/F$ is a quadratic extension of $p$-adic fields. Let $M$ and $L$ be two quadratic (resp. Hermitian) lattices over $\Oo_F$ (resp. $\Oo_E$) of rank $m$ and $n$. Then the local density $\den(M,L)$ (see Definitions \ref{local-density-full-def}, \ref{her-loc-density}) measures how easily we can embed $L$ into $M$ preserving the quadratic/Hermitian forms. 
	It turns out that there exists a natural polynomial $\Den(M,L,X)$ such that $\Den(M,L)=\Den(M,L,X)|_{X=1}$. Moreover, if $T$ denotes a moment matrix of $M$, then this local density polynomial is essentially a value of the $T$-th Whittaker function of the Siegel-Weil section associated to $M$ (see Corollary \ref{intertwining-cal}), hence related with the local Fourier coefficient of the corresponding Eisenstein series. 
    
	Therefore, such local density polynomials are of great importance since Siegel Eisenstein series play  important roles in many important topics. For example, the celebrated Siegel-Weil formula relates theta integral with special values of Siegel Eisenstein series. A related important result is the Rallis inner product formula that relates inner product of theta liftings  with  special values   of certain doubling $L$-functions. Kudla \cite{Kudla97,Kudla2004}
	initiated an influential program to establish the arithmetic versions of the Siegel-Weil and inner product formulas that replace theta series/liftings by the arithmetic analogues using geometry of Shimura varieties, and relate these arithmetic objects with derivatives of Eisenstein series/doubling $L$-functions.   The study of local density polynomials often provides key local inputs for these important topics.

	\subsection{Functional equations of local density polynomials and a question of Kitaoka}
	In order to prove the above mentioned formulas, one needs to  study various properties of the local density polynomials, which have played crucial roles in many recent breakthroughs in the Kudla program. Among many nice properties of the local density polynomials, the functional equations are particularly important and useful. Let  $M$ be a  self-dual lattice (see \eqref{eq: dual lattice})  and set $V=M\otimes_{\Oo_F}F$. Consider $\Den^M(L,X)$, a normalized version of $\Den(M,L,X)$ (see \ref{nor-local-den-intro}). If the residue characteristic is odd, both $M$ and $L$ are nondegenerate integral lattices such that $\mathrm{rank}_{\mathcal{O}_F}M-\mathrm{rank}_{\mathcal{O}_F}L=1$, the functional equation of  $\Den^M(L,X)$  has a very elegant formulation: 
	\begin{align}\label{eq: FE sefldual intro}
		X^{\val(L)}\Den^M(L,X^{-1})=\epsilon(L,V) \Den^M(L,X),
	\end{align}
	where $\operatorname{val}(L)=\operatorname{length}_{\mathcal O_F}(L^\vee/L)$ and $\epsilon(L,V) $ is $1$ if $L$ can be embedded into $V$ isometrically and $-1 $ otherwise.

	People have discovered several proofs of \eqref{eq: FE sefldual intro}. For example, Ikeda \cite{IkedaJNT,IkedaHermitian} proved this via combining the functional equation of Whittaker functional established by \cite{KudlaRallis1992ramified,Sweet:1990:MetaplecticWeilSiegel,kudla1997degenerate} with a computation of intertwining operators acting on the Siegel-Weil section via Gindikin-Karpelevich method. Hironaka \cite{HironakaFEHerm} proved  the functional equation of certain spherical functions on some prehomogeneous space, and related the local density polynomials with the spherical functions. Katsurada proved this by the global functional equation of Eisenstein series and the relation between local density polynomials and Eisenstein series.
	
	However, all the known proofs are essentially representation theoretic and complicated. Since the definition of $\Den(M,L,X)$ is only about the local quadratic/Hermtian forms, Kitaoka \cite{Kitaoka_1993} (see also the remark  after Proposition 3.1 and Theorem 4.2 of \cite{katsurada1999explicit}) raised the following question:
	\begin{center}
		``Can we prove the functional equation \eqref{eq: FE sefldual intro} directly from the local theory of quadratic/Hermitian forms?"
	\end{center}

	The goals of the current work are twofold. First, we  establish \eqref{eq: FE sefldual intro} in a way that \emph{essentially only uses the local theory of quadratic/Hermitian forms}, hence answering the question of Kitaoka positively. Along the way, we use our method to give new proofs of the formulas of the intertwining operator on the Siegel-Weil sections as in \cite{IkedaJNT,IkedaHermitian,Sweet:1990:MetaplecticWeilSiegel}, and the formulas of the $\gamma$-factors in the functional equations of the Whittaker functionals as in   \cite{KudlaRallis1992ramified,Sweet:1990:MetaplecticWeilSiegel,kudla1997degenerate,IkedaJNT}. 
	
	Secondly, our new method makes it possible to generalize \eqref{eq: FE sefldual intro} to the case where $M$ is a general vertex lattice (we refer to $\S$\ref{ssec: vertex lattice} for our notion on vertex lattice) that is \emph{not necessarily self-dual}. Moreover, we also obtained the explicit formulas for the intertwining operator acting on the corresponding  \emph{non-spherical Siegel-Weil sections}. Previously, there were even no conjectures or special examples of such formulas. With the explicit formulas of intertwining operators, we also obtain explicit functional equations of the corresponding Siegel Eisenstein series.
	
	We remark that our method of computing the corresponding intertwining operators, $\gamma$-factors, and functional equations of local density polynomials is uniform in some sense. All the computations are based on the theory of local density, and are eventually reduced to finite geometry, hence are \emph{uniform and completely explicit}.

	\subsection{Main results on local density polynomials}
	\label{sect1.3}

	Now we describe our results in detail. For simplicity, we will assume the residue characteristic $p$ is odd in the introduction.

	Let $M,L$ be two quadratic (case 1) or Hermitian (case 2) lattices over $\mathcal{O}$ where $\Oo=\Oo_F$ (case 1) or $\Oo_E$ (case 2) such that 
	\begin{equation}\label{rank-relation intro}
		\textup{rank}_\mathcal{O}M-\textup{rank}_\mathcal{O}L=\begin{cases}
			1, &\textup{case 1;}\\
			0, &\textup{case 2.}
		\end{cases}
	\end{equation} 
   In the case 2, we allow $E/F$ to be split (case 2a$^+$), inert (case 2a$^-$), and ramified (case 2b).

    Let $V=M\otimes_{\mathcal{O}_F}F$ be the underlying vector space.  
	We define the dual lattice of $M$ to be
	\begin{align}\label{eq: dual lattice}
		M^{\vee}\coloneqq
		\begin{cases}
			\{x\in V:(x,M)\subset \mathcal{O}_{F}\} & \text{case 1},\\
			\{x\in V :\textup{tr}_{E/F}(x,y)\in\mathcal{O}_F\,\,\textup{for all}\,\,y\in M\}  & \text{case 2}.
		\end{cases}
	\end{align}
	 We call $M$ self-dual if $M=M^\vee$. Notice that in case 2, self-dual means  orthogonal self-dual.  We say $M$ is a vertex lattice of type $t(M)$ if $\varpi M^\vee \subset M \stackrel{t(M)}{\subset}M^\vee$. Here $\varpi=\pi$ in case 1 and 2a, and a uniformizer in case 2b. The notation $\stackrel{t(M)}{\subset}$ means the $\Oo_F$-length in case 1 (resp. $\Oo_E$-length in case 2).
	
	We  can always write a vertex lattice $M$ as $M_0\obot M_1$ where $M_0=M_0^\vee$ is of type $0$ and  rank $m_0(M)$, and $M_1=\varpi M_1^\vee$ is of type $m_1(M)$ and rank $m_1(M)$. We define the following normalization function,  
	\begin{equation}
		\textup{Nor}(M,X)=\begin{cases}
			\Den(M_0,M_0',X), &\textup{case 1,}\\
			\Den(M_0,M_0,X), &\textup{case 2,}
		\end{cases}
	\end{equation}
    where in case 1, $M_0'$ is a rank $m_0(M)-1$ self-dual sub-lattice of $M_0$\footnote{If $m_0(M)=0$, no such lattice $M_0'$ exists, then we just set $\Nor(M,X)=(1+X)^{-1}$.}. We refer to \eqref{eq: normalizing factor} for an explicit formula.
	Define the normalized local density function:
	\begin{equation}\label{nor-local-den-intro}
		\den^M(L,X)=\frac{\den(M,L,X)}{\textup{Nor}(M,X)}.
	\end{equation}

Now one may wonder whether the naive analogue of \eqref{eq: FE sefldual intro} still holds when $M$ is no longer self-dual. Unfortunately, this is not true in general. For example, let $H_2^{+}$ (resp. $H_2^{-}$) denote a rank 2 self-dual quadratic lattice that is isotropic (resp. anisotropic). Let $H_2^{\pm}[\pi]$ denote the quadratic lattice of quadratic form $q_{H_2^{\pm}[\pi]} =\pi \cdot q_{H_2^{\pm}}$.
  Let $M= H_2^+[\pi]\obot H_2^+$ and $L= H_2^-[\pi]\obot H_1$ where $H_1$ is a rank 1 self-dual quadratic lattice. Note $\epsilon(L,V)=-1$. Then 
    \begin{equation*}
   \Den^M(L,X)=     \frac{ \Den( H_2^+[\pi]\obot H_2^+, H_2^-[\pi]\obot H_1,X)}{\Den(H_2^+,H_1,X)}=\left(1-X^2\right)^2,
    \end{equation*}
    and
    \begin{equation*}
        X^4 (1-X^{-2})^2  \neq -\left(1-X^2\right)^2.
    \end{equation*}
However, there is still a remarkable identity after adding certain precise correction terms from lower types as follows.

	   Let $M'\supset M$ be another vertex lattice. We use $l(M'/M)$ to denote the $\Oo_F$-length in case $1$ (resp. $\Oo_E$-length in case $2$). Moreover,  in the split case,     we further define $a(M'/M)$ and $b(M'/M)$ via the isomorphism  $M^\prime/M \cong \mathbb{F}_q^{a(M^\prime/M)}\times\mathbb{F}_q^{b(M^\prime/M)}$ as $\mathcal{O}_E/\pi\simeq\mathbb{F}_q\times\mathbb{F}_q$-module. Now we can define the following compensation polynomial,
	\begin{equation}
		p_{M}^{M^\prime}(X)=\begin{cases}
			\prod\limits_{i=0}^{l(M^\prime/M)-1}(X^2-q^{i}), &\textup{case 1;}\\
			\prod\limits_{i=0}^{l(M^\prime/M)-1}(X^2-q^{2i}), &\textup{case 2a$^-$;}\\
			\prod\limits_{i=0}^{a(M^\prime/M)-1}(X-q^{i})\prod\limits_{i=0}^{b(M^\prime/M)-1}(X-q^{i}), &\textup{case 2a$^+$;}\\
			\prod\limits_{i=0}^{l(M^\prime/M)-1}(X^2-q^{i}), &\textup{case 2b.}
		\end{cases}
	\end{equation}

    For a non-degenerate integral lattice $L$, define $\operatorname{val}(L)$ to be the unique integer such that
    \begin{equation*}
        \#(L^\vee/L)=\bigl(\#(\mathcal O/\varpi\mathcal O)\bigr)^{\operatorname{val}(L)}.
    \end{equation*}
	
	\begin{theorem}[Theorem \ref{thm: fe local density}, residue characteristic is odd]\label{thm: fe local density intro}
		Let $M,L$ be two quadratic (case 1) or Hermitian (case 2) lattices over $\mathcal{O}$ such that $M$ is a vertex lattice and (\ref{rank-relation intro}) holds, then $\den^M(L,X)$ is a polynomial of the degree 
		\begin{equation}\label{eq: degree formula- intro}
        d_{M,L}\coloneqq m_1(M)+\textup{val}(L).
    \end{equation}
    The leading and constant coefficients of $\den^M(L,X)$ are $\epsilon(L,V)c_M$ and $1$ respectively, where $c_M$ is an explicit constant associated to the lattice $M$ (see \eqref{cl-o} and \eqref{con-uc}), and $\epsilon(L,V)$ is defined in \eqref{eq: FE sefldual intro}.
		Moreover, it satisfies the following functional equation
		\begin{align}\label{eq: formulation 1 introduction}
			 \den^M\left(L,X\right)=\epsilon(L,V)\cdot X^{d_{M,L}}\sum\limits_{M\subset M^\prime\subset M^{\prime\vee}}p_{M}^{M^\prime}(X^{-1})\cdot\den^{M^\prime}(L,X^{-1}).
		\end{align}
		In particular, when $M$ is self-dual, then we recover \eqref{eq: FE sefldual intro}.
	\end{theorem}
\begin{example}\label{example: intro}
    Assume $M$ is a vertex lattice in $V=H_4^+\otimes_{\Oo_F}F$  and $\epsilon(L,V)=-1$.
    \begin{enumerate}
        \item Let $M=H_4^+$, then $m_1(M)=0$ and $c_M=1$.
        \begin{enumerate}
            \item 
       If $L=H_2^-[\pi]\obot H_1$, then we have
        \begin{align*}
            \Den^M(L,X)=1-X^2.
        \end{align*}

\item If $L=H_2^-[\pi]\obot\pi H_1$, then 
 \begin{align*}
            \Den^M(L,X)=(1-X^2)(1+qX+X^2).
        \end{align*}
\end{enumerate}

In both cases, $\deg\Den^M(L,X)=\val(L)$, the leading and the constant coefficients of $\den^M(L,X)$ are $-1$ and $1$ respectively. One can directly check that the following functional equation of $\Den^M(L,X)$ holds:
        \begin{align*}
     -X^{\val(L)} \Den^M(L,X^{-1})=\Den^M(L,X),
        \end{align*}
which is a special case of the previously mentioned functional equation for self-dual lattices \eqref{eq: FE sefldual intro}.

\item Let $M=H_4^+[\pi]$, then $m_1(M)=4$ and $c_M=q^2$. Every vertex lattice strictly containing $M$ is isometric to either $H_2^+[\pi]\obot H_2^+$ (type $2$) or $H_4^+$ (type $0$). By \eqref{m0l}, there are exactly $(1+q)^2$ vertex lattices of type $2$ and $2(1+q)$ of type $0$ containing $M$. Let $M'$ and $M''$ be vertex lattices containing $M$ of types $2$ and $0$, respectively. Then $m_1(M')=2$, $m_1(M'')=0$, $c_{M'}=-1$ and $c_{M''}=1$. Moreover,
         \begin{align*}
          p_M^{M'}(X)=(X^2-1),\quad
              p_M^{M''}(X)=(X^{2}-1)(X^{2}-q).
         \end{align*}
\begin{enumerate}
    \item If $L=H_2^-[\pi]\obot H_1$,
we have
\begin{align*}
             \Den^{M}(L,X)&=(1-X^2)
\left(1+
q\left(-1-2 q+q^2\right) X^2
+q^2 X^4\right),\\
             \Den^{M'}(L,X)&=(1-X^2)^2 ,\quad
             \Den^{M''}(L,X)=(1-X^2).
         \end{align*}

\item If $L=H_2^-[\pi]\obot\pi H_1$,
we have
\begin{align*}
             \Den^{M}(L,X)=&(1-X^2)
\big(1+
q^3X + (-q-q^2+q^5) X^2
+(-q^2-q^3-q^5+q^6)X^3\\
&\quad\quad\quad\quad-q^4 X^4+(q^2+q^3-q^4)X^5+q^2X^6\big),\\
             \Den^{M'}(L,X)=&(1-X^2)\left(1+q^2 X+(-1+q-q^2+q^3)X^2+(-2q+q^2)X^3 -X^4\right) ,\\
             \Den^{M''}(L,X)=&(1-X^2)(1+qX+X^2).
         \end{align*}
\end{enumerate}

In both cases, $\deg\Den^M(L,X)=\val(L)+4$. Although $\Den^M(L,X)$, $\Den^{M'}(L,X)$, and $\Den^{M''}(L,X)$ are fairly complicated, the leading coefficients satisfy the prediction in Theorem \ref{thm: fe local density intro}. One can also check that the following functional equation of $\Den^M(L,X)$ is satisfied:
\begin{equation}\label{eq: example fe intro}
    \begin{aligned}
\operatorname{Den}^{M}(L,X)
={}&-X^{\operatorname{val}(L)+4}\Bigl(
    \operatorname{Den}^{M}(L,X^{-1})
    +(1+q)^2 p_M^{M'}(X^{-1})
      \operatorname{Den}^{M'}(L,X^{-1}) \\
 &\qquad\qquad\qquad
    +2(1+q)p_M^{M''}(X^{-1})
      \operatorname{Den}^{M''}(L,X^{-1})
    \Bigr),
\end{aligned}
\end{equation}
which is a special case of \eqref{eq: formulation 1 introduction}.

    \end{enumerate}
\end{example}

    There is actually an equivalent but more symmetric formulation as follows. 
	\begin{theorem}[Corollary \ref{cor: alternative formulation}]
		Under the hypotheses of Theorem \ref{thm: fe local density intro}. Define the symmetrized local density polynomial to be:
		\begin{align*}
			\mathrm{SDen}^M(L,X)\coloneqq  \sum\limits_{M\subsetneq M^\prime\subset M^{\prime\vee}}p_{M}^{M^\prime}(X)\cdot\den^{M^\prime}(L,X).
		\end{align*}
		Then
		\begin{align}\label{eq: formulation 3-intro}
			\epsilon(L,V)\cdot X^{d_{M,L}}  \mathrm{SDen}^M(L, X^{-1}) =  -\mathrm{SDen}^M(L,X).
		\end{align}
	\end{theorem}

	\subsection{Intertwining operators and generalized Whittaker functions}
	Let $F$ be a non-archimedean local field with odd residue characteristic in case $1$a. Set
\begin{equation}
    \boldsymbol{\textup{G}}_n(F)=\begin{cases}
        \textup{Mp}_{2n,F}, &\textup{case 1a};\\
        \textup{Sp}_{2n}(F), &\textup{case 1b};\\
        \textup{U}(n,n)(F), &\textup{case 2.}
    \end{cases}
\end{equation}
    Here $\textup{Mp}_{2n,F}$ be the metaplectic double cover of $\textup{Sp}_{2n}(F)$, 

    Denote by $P_n(F)$ the standard Siegel parabolic of $\boldsymbol{\textup{G}}_n(F)$; then $P_n(F) = M_n(F)N_n(F)$ where $M_n(F)$ and $N_n(F)$ are the Levi and unipotent subgroups. Given a quadratic/Hermitian space $V$ over $F$, we can naturally define a character $\chi_{V}$ of $P_n(F)$, and the corresponding degenerate principal series
	\begin{equation*}   I_{n}(V,s)=\textup{Ind}_{P_n(F)}^{\boldsymbol{\textup{G}}_n(F)}\left(\chi_{V}\vert\cdot\vert^{s}\right).
	\end{equation*}
	
	Assume $T$ is a symmetric (case $1$) or Hermitian (case $2$) $n\times n$ matrix and fix an unramified additive character $\psi$  of $F$, then the  generalized \emph{Whittaker function}  associated to a standard section $\Phi\in I_n(V,s)$ is defined by
	\begin{equation}\label{local-whittaker-intro}
		W_{T}(g,s,\Phi)=\int\limits_{N_n(F)}\Phi(\underline{w}_n^{-1}\underline{n}(b)g,s)\psi\left(-\textup{tr}(Tb)\right)\textup{d}\underline{n}(b),
	\end{equation}
	and has meromorphic continuation to $s\in\mathbb{C}$.   It turns out that the generalized Whittaker function is closely related to the local density polynomial as follows. We refer the reader to \S \ref{sec: Eisenstein series} for more details on these constructions.

	We say that a section $\Phi(\cdot,s)\in I_n(V,s)$ is standard if its restriction to the standard maximal compact subgroup $K_{n}$ of $\mathrm{G}_n(F)$ is $K_{n}$-finite and independent of $s$.
	We are particularly interested in the \emph{Siegel--Weil section}:
	\begin{align*}
		\lambda : \mathscr{S}(V(F)^n)\rightarrow I_n(V, s_0),\quad
		\phi \mapsto \lambda(\phi): g\mapsto\omega(g)\phi(0),
	\end{align*}
	where  
	$\omega=\omega_{\psi,V}$ is the Weil representation of $\mathrm{G}_n(F)\times \textup{O}(V(F))$ (case $1$) or $\gr\times \textup{U}(V(F))$ (case $2$) on   $\mathscr{S}(V^{n})$ (see \S \ref{weil-rep} for more details).  We use $\lambda_s(\phi)$ to denote the associated standard section. 
    If $\phi=\boldsymbol{1}_{M^n}$ for a lattice $M\subset V$, denote by $\Phi_{M^n}$ the section $\lambda_s(\boldsymbol{1}_{M^n})$.
    Denote by $T$ the moment matrix of $L$, then   
    \begin{align}\label{eq: whittaker local den}
    W_T(e,k+s_0,\Phi_{M^n}) = (*)\cdot \Den(M,L,X)|_{X=\vert\mathcal{O}/\varpi\vert^{-k}}
    \end{align} where $(*)$ is an explicit constant (see Corollary \ref{intertwining-cal}), and $s_0=(m-n-1)/2$ in case 1 and $(m-n)/2$ in case 2.

The key feature of $W_T(g,s,\Phi)$ is that it has a natural functional equation in terms of intertwining operator. Assume $T$ is non-degenerate, the uniqueness of Whittaker functional implies that there exists  a meromorphic function $\gamma_n(s,\chi_V,T)$ such that for all $\Phi\in I_{n}(V,s)$,
	\begin{equation}\label{eq: FE for Whittaker}
		W_{T}\left(g,-s,\mathcal{M}_{n}(s)\Phi\right)=\gamma_{n}(s,\chi_V,T)\cdot W_{T}(g,s,\Phi),
	\end{equation}
	where the standard \emph{intertwining operator} 
	\begin{equation*}
		\cM_{n}(s): I_{n}(V,s)\rightarrow I_{n}(V,-s)
	\end{equation*}
	is defined for $s$ with $\textup{Re}(s)$ sufficiently large by the integral
	\begin{equation}\label{intertwining-operator-intro}
		(\cM_{n}(s)\Phi)(g,-s)=\int\limits_{N_n(F)}\Phi_v(\underline{w}_n^{-1}\underline{n}(b)g,s)\textup{d}\underline{n}(b),\,\,\, \Phi\in I_{n}(V,s),
	\end{equation}
	which can be continued  to a meromorphic function on $\mathbb{C}$.

	Now one can hope to prove \eqref{eq: FE sefldual intro}, or more generally, Theorem \ref{thm: fe local density intro} via \eqref{eq: FE for Whittaker} since the local density polynomial $\Den(M,L,X)$ is essentially the Whittaker function $W_T(e,s,\boldsymbol{1}_{M^n})$ as we have already mentioned. To implement this strategy, there are \emph{two major challenges}:
	\begin{enumerate}
		\item find an explicit formula for $\cM_{n}(s)\Phi_{M^n}$;
		\item find an explicit formula for $\gamma_{n}(s,\chi_V,T)$.
	\end{enumerate}
We use the theory of local density to overcome these two challenges to obtain Theorems \ref{thm: local-conj intro} and \ref{thm: gamma factor intro}. Once we have these results, Theorem \ref{thm: fe local density intro} follows from a combination of \eqref{eq: whittaker local den}, \eqref{eq: FE for Whittaker}, Theorem \ref{thm: local-conj intro} and Theorem \ref{thm: gamma factor intro}.

	\begin{theorem}[Theorem \ref{local-conj}]\label{thm: local-conj intro}
		Let $M\subset V$ be a vertex lattice of rank $m$. For positive integers $n$,
		\begin{equation}\label{local-conj-identity intro}
			\left(\mathcal{M}_{n}(s)\Phi_{M^{n}}\right)(g,-s)=\sum\limits_{\substack{M\subset M^\prime\subset M^{\prime\vee}\\M'\textup{ simple vertex}}}c_n^{M}(s,M^\prime)\cdot\Phi_{M^{\prime n}}(g,-s),
		\end{equation}
		where $c_n^{M}(s,M^\prime)$ is essentially a product of local $L$-factors defined in \eqref{eq: c_n ortho} (case 1) and \eqref{eq: c_n unitary} (case 2).
	\end{theorem}

    Here, similar to the local density polynomial,
		if $M'$ is isometric to $M''$, then
		$\Phi_{M^{\prime n}}(g,s)=\Phi_{M^{\prime\prime n}}(g,s)$. So we can write the right-hand side of \eqref{local-conj-identity intro} and \eqref{eq: formulation 1 introduction} as a finite sum indexed by the type of $M'$.

Previously, such a result was only known for self-dual $M$  and special $n$. In this case, $\Phi_{M^n}$ is a spherical section, and one can apply the Gindikin-Karpelevich method. See \cite{Casselman,Sweet:1990:MetaplecticWeilSiegel,IkedaJNT,Chi}. Such   explicit formulas are crucial in the automorphic representation theory so that one can correctly normalize the intertwining operator. When $M$ is not self-dual, it is not clear how to modify the Gindikin-Karpelevich method and it is also not clear what one should expect a priori. Our method using the theory of local density is completely different from the Gindikin-Karpelevich method and can be naturally used to treat the non-self-dual case.
	
\begin{example}\label{exm: c_n intro}
In this example, we give explicit formulas of $c_n^M(s,M')$ in the orthogonal case. To explain it, we need to fix some notations first.

Assume $M$ is a quadratic vertex lattice of rank $m$. We can always write $M=H_{m_1}^{\varepsilon_1}[\pi]\obot H_{m_0}^{\varepsilon_0}$ with $\varepsilon_i \in \{\pm\}$, where $H_{m_i}^{\varepsilon_i}$ is a self-dual lattice of rank $m_i$ with $\chi_F(\disc\, H_{m_i}^{\varepsilon_i})=\varepsilon_i$ (cf. $\S$\ref{sec: quad lat}). We set $H_{m_1}^{\varepsilon_1}[\pi]$ to be the quadratic lattice $(H_{m_1}^{\varepsilon_1},q_{H_{m_1}^{\varepsilon_1}[\pi]}=\pi  q_{H_{m_1}^{\varepsilon_1}})$. Let $V=M\otimes_{\mathcal{O}_F}F$. Let $\chi_V$ (resp. $\chi_0$) be the character $x\mapsto(x, \disc\, V)$ (resp. $x\mapsto(x, \disc\, H_{m_0}^{\varepsilon_0})$) on $F^\times$.

For another vertex lattice $M'\supset M$, the function $c_n^M(s,M')$ is defined by the following formula in \S\ref{coe-fuctioms-summart}:
\begin{align*}
c_n^M(s,M^\prime)=\gamma(V)^{-n}\textup{vol}(M)^nc_{M^\prime}\cdot Z_n^M(s,M^\prime).
\end{align*}
Here $\gamma(V)$ is a constant depending on the quadratic space $V$ \eqref{eq: weil index explicit}, and for $m_1(M')\geq1$,
\begin{align*} 
    c_{M'}=(-1)^{[m_1(M')/2]}\cdot\varepsilon_1^{m_1(M')-1}\cdot q^{\left[\left(\frac{m_1(M')-1}{2}\right)^2\right]},
\end{align*}
with $c_{M'}=1$ if $m_1(M')=0$. The term $Z_n^M(s,M^\prime)$ is given by the following formula:
\begin{itemize}
    \item [(1).] The dimension $m$ is even.
\begin{align*} 
    Z_n^M(s,M^\prime)=&\frac{L_q\left(s-\frac{n-1}{2},\chi_V\right)}{L_q\left(s-\frac{n+1}{2},\chi_V\right)}\cdot\frac{\prod\limits_{i=1}^{[n/2]}\zeta_q(2s-n+2i)}{\prod\limits_{i=1}^{[m_1(M^\prime)/2]}\zeta_q(2s-n-1+2i)\cdot\prod\limits_{i=0}^{l(M^\prime/M)-1}\zeta_q(2s-i)}\\
    &\times\begin{cases}
        \prod\limits_{i=1}^{[n/2]-[m_1/2]}\frac{1}{\zeta_q(2s+n+2-m_1-2i)}, &\textup{if $m_1$ is odd;}\\
        \frac{L_q\left(s-\frac{n+1-m_1(M^\prime)}{2},\chi_0\right)}{L_q\left(s+\frac{n+1-m_1}{2},\chi_0\right)}\cdot\prod\limits_{i=1}^{[n/2]-[m_1/2]}\frac{1}{\zeta_q(2s+n+1-m_1-2i)}, &\textup{if $m_1$ is even.}
    \end{cases}\notag
\end{align*}
\item[(2).] The dimension $m$ is odd.
\begin{align*} 
    Z_n^M(s,M^\prime)=&\frac{\prod\limits_{i=1}^{[(n+1)/2]}\zeta_q(2s-n-1+2i)}{\prod\limits_{i=1}^{[\left(m_1(M^\prime)+1\right)/2]}\zeta_q(2s-n-2+2i)\cdot\prod\limits_{i=0}^{l(M^\prime/M)-1}\zeta_q(2s-i)}\\
    &\times\begin{cases}
        \prod\limits_{i=1}^{[\left(n+1\right)/2]-[\left(m_1+1\right)/2]}\frac{1}{\zeta_q(2s+n+2-m_1-2i)}, &\textup{if $m_1$ is even;}\\
        \frac{L_q\left(s-\frac{n+1-m_1(M^\prime)}{2},\chi_0\right)}{L_q\left(s+\frac{n+1-m_1}{2},\chi_0\right)}\cdot\prod\limits_{i=1}^{[(n+1)/2]-[(m_1+1)/2]}\frac{1}{\zeta_q(2s+n+1-m_1-2i)}, &\textup{if $m_1$ is odd.}
    \end{cases}\notag
\end{align*}
\end{itemize}

\end{example}

\begin{remark}
        Theorem \ref{thm: local-conj intro} also enables us to obtain an explicit functional equation for certain Siegel-Weil Eisenstein series. See \S \ref{sec:s8-fe} for the details. 
    \end{remark}

	\begin{theorem}[Theorem \ref{gamma factor}]\label{thm: gamma factor intro}
		Assume $T$ is non-degenerate and $\Phi(\cdot,s)\in I_n(V,s)$ a section, then the function  $\gamma_{n}(s,\chi_V,T)$ in
		\begin{equation}\label{eq: fq whittaker intro} 
			W_{T}\left(g,-s,\mathcal{M}_{n}(s)\Phi\right)=\gamma_{n}(s,\chi_V,T)\cdot W_{T}(g,s,\Phi)
		\end{equation}
		can be computed explicitly by Theorem \ref{thm: local-conj intro}.
	\end{theorem} 
\begin{example}\label{example: gamma intro}
Let  $V$ be a non-degenerate quadratic space of  rank $m$. 
Let $(\, , \,)_F$ denote the Hilbert symbol, and $\epsilon_F(T)$ denote the Hasse invariant of the quadratic space represented by a non-degenerate $T$ of rank $n$. 
Assume $m$ is even and 
$n$ is odd. Then (Theorem \ref{gamma factor})
        \begin{equation}
\begin{aligned}
\gamma_{n,v}(s,\chi_V,T)={}&|\det T|_F^{-s}
\gamma_F(\operatorname{disc}V,\psi_v)\chi_V(\det T)\epsilon_F(T)\chi_T(-1)^{(n-1)/2}\\
&\times\frac{L_q\!\left(s-\frac{n-1}{2},\chi_V\right)}{L_q\!\left(-s+\frac{n+1}{2},\chi_V\right)}\prod_{i=1}^{(n-1)/2}\frac{\zeta_q(2s-n+2i)}{\zeta_q(-2s+n+1-2i)}\begin{cases}
1, &\text{$\chi_V$ is unramified;}\\
q^{s-n/2}, &\text{$\chi_V$ is ramified.}
\end{cases}
\end{aligned}
\end{equation}
\end{example}
	As we have already mentioned, the existence of the functional equation as in \eqref{eq: fq whittaker intro}  can be argued abstractly as in \cite{Karel}. In order to apply it, it is vital to have an explicit formula of $\gamma_{n}(s,\chi_V,T)$ like the one in Example \ref{example: gamma intro}. Previously, such a formula was obtained by 
	reducing it to functional equations of certain zeta integrals on prehomogeneous spaces. See \cite{PiatetskiShapiroRallis1987RankinTriple,Sweet:1990:MetaplecticWeilSiegel,kudla1997degenerate,IkedaJNT} for various different cases. 
    
    Our new method combines Theorem \ref{thm: local-conj intro} and a computation of primitive local density, which is completely different from the previous method. The key idea is that $\gamma_n(s,\chi_V,T)$  is independent of the choice of $\Phi$. Therefore, we can choose $\Phi=\Phi_{M^n}$ for a very simple $M$ so that $\cM_n(s)\Phi$ has a simple formula. Moreover, a key observation is that if $T$ and $T'$ are conjugate to each other, then $W_T(g,s,\Phi)$ and $W_{T'}(g,s,\Phi)$ are related via a simple relation. In particular, we can choose $T$ to be very simple so that $W_T(g,s,\Phi)$ and  $W_{T}\left(g,-s,\mathcal{M}_{n}(s)\Phi\right)$ are easy to compute.

	\subsection{Functional equation of Siegel Eisenstein series}
	If $V$ is a global quadratic/Hermitian space, we can similarly define  $I_n(V,s)$ on $\gr$. 
	We say that a section $\Phi(\cdot,s)\in I_n(V,s)$ is standard if its restriction to the standard maximal compact subgroup $K_{n,\mathbb{A}}$ of $\gr$ is $K_{n,\mathbb{A}}$-finite and independent of $s$. Given a standard section $\Phi(\cdot,s) \in I_n(V, s)$ and $g\in\gr$, the Siegel Eisenstein series
	\begin{equation*}
		E(g,s,\Phi)=\sum\limits_{\gamma\in P_n\backslash\boldsymbol{\textup{G}}_n(F)}\Phi(\gamma g,s).
	\end{equation*}
	converges absolutely for $\textup{Re}(s)\gg0$,   admits meromorphic continuation to $s\in\mathbb{C}$ with finitely many possible poles, and satisfies  the following functional equation (\cite{Langlands:EulerProducts1971}, \cite{MoeglinWaldspurger1995})
	\begin{align}
		E(g,s,\Phi)=E(g,-s,\cM_{n}(s)\Phi).
	\end{align}

	\subsection{Proof strategy and novelty}
    To prove Theorem \ref{thm: local-conj intro}, we consider the Siegel--Weil section $\Phi_{M^n}$ associated to a vertex lattice \(M\). A key observation is that the right translation by any element of the parahoric subgroup $\Gamma_0^n\subset \mathrm{G}_n(\Oo_F)$ multiplies the section \(\Phi_{M^n}\) by a scalar. In particular, 
 $(\cM_n(s)\Phi_{M^n})(g)$  is determined by  $\{(\cM_n(s)\Phi_{M^n})(\eta_r^n(\underline{w}_r^{-1})\}_{0\le r\le n}$ (Lemma \ref{chiv-coset}). Here,  \begin{equation*}
    \underline{w}_r=\begin{cases}
        (w_r,1), &\textup{case 1a;}\\
        w_r, &\textup{case 1b or case 2.}
    \end{cases}
\end{equation*}
where $w_r=\left(\begin{smallmatrix}
     & 1_r\\
     -1_r &
\end{smallmatrix}\right)$, and we denote $\eta_{r}^{n}:\boldsymbol{\textup{G}}_{r}(\mathbb{A})\rightarrow\boldsymbol{\textup{G}}_{n}(\mathbb{A})$ the natural embedding (\cite[(5.38), (5.39)]{GS}) induced by the following embedding of $\textup{M}_{2r}(\mathbb{A})\rightarrow\textup{M}_{2n}(\mathbb{A})$:
\begin{equation}
    \begin{pmatrix}
        A & B\\
        C & D
    \end{pmatrix}\mapsto\begin{pmatrix}
        1_{n-r} & & 0_{n-r}& \\
         & A & & B\\
         0_{n-r} & & 1_{n-r} & \\
          & C& & D
    \end{pmatrix},
\end{equation}
with $\eta_{r}^n\left((1,\epsilon)\right)=(1,\epsilon)$ in case 1a.

Next, we regard $(\cM_n(s)\Phi_{M^n})(\eta_r^n(\underline{w}_r^{-1}))$ as the $0$-th Whittaker function:
\begin{align*}
    (\cM_n(s)\Phi_{M^n})(\eta_r^n(\underline{w}_r^{-1})) = \lim_{T\to 0}W_T(\eta_r^n(\underline{w}_r^{-1}),s,\Phi_{M^n}),
\end{align*}
and the theory of local density enters the proof via the following generalization of \eqref{eq: whittaker local den}:
\begin{align}
    W_T(\eta_r^n(\underline{w}_r^{-1}),s,\Phi_{M^n})=(*)\cdot \Den^r(M,L,X)|_{X=\vert\mathcal{O}/\varpi\vert^{-s}},
\end{align}
where $\Den^r(M,L,X)$ is the so called weighted local density (See Definition \ref{r-weighted}). In particular, when $r=0$, $\Den^0(M,L,X)=\Den(M,L,X)$.    

 Now, a major technical input is a difference formula that relates $\Den^0\left(M,\left(\begin{smallmatrix}
            \pi^{a} & \\
             & T'
        \end{smallmatrix}\right),X\right)$ with $\Den^0\left(M,\left(\begin{smallmatrix}
            \pi^{a-2} & \\
             & T'
        \end{smallmatrix}\right),X\right)$. For example, when $M=H_2^+\obot M'$ is a self-dual quadratic lattice, then
 \begin{align} \label{eq: diff formula intro}
 \begin{split}
&\Den^{0}\left(M,\left(\begin{smallmatrix}
            \pi^{a} & \\
             & T'
        \end{smallmatrix}\right),X\right)-q^{n+1-m}X\cdot\Den^{0}\left(M,\left(\begin{smallmatrix}
            \pi^{a-2} & \\
             & T'
        \end{smallmatrix}\right),X\right) \\
&=\Pden\left(M,\langle\pi^{a}\rangle,X\right)\cdot\Den^{0}\left(\langle -\pi^a \rangle \obot M',T',X)\right).
\end{split}
\end{align}
When $a$ is sufficiently large, $\Den^{0}\left(\langle -\pi^a \rangle \obot M',T',X)\right)=\Den^{0}\left( M',T',X)\right)$. So if $a$ goes to infinity, we obtain
\begin{align*} 
&
\lim\limits_{a\rightarrow\infty}\Den^{0}\left(M,\left(\begin{smallmatrix}
            \pi^{a} & \\
             & T'
        \end{smallmatrix}\right),X\right)=\frac{\Pden\left(M,\langle\pi\rangle,X\right)\cdot\Den^{0}\left( M',T',X)\right)}{1-q^{n+2-m}X},
\end{align*}
and $\Pden\left(M,\langle\pi^{a}\rangle,X\right)$ can be easily computed. Now we can repeat the argument for $\Den^0\left( M',T',X\right) $ to further reduce the rank of $T'$ and compute $\Den^{0}\left(M,0_{n},X\right)$ inductively.

When $M$ is non-self-dual, \eqref{eq: diff formula intro} will involve more terms. Also, we have to study $\Den^r(M,L,X)$ for $r\neq 0$, and such a formula was previously not known. We refer the reader to Theorem \ref{diff-loc-density} for the generalization of \eqref{eq: diff formula intro} to $\Den^r(M,L,X)$ for a vertex lattice $M$.


The induction process will also be much more complicated when $M$ is non-self-dual, since the right-hand side of \eqref{local-conj-identity intro} has many terms. However, a remarkable pattern we observed that makes the induction possible is that the coefficient functions $c_n^{M}(s,M^\prime)$ themselves admit a nice inductive structure (Proposition \ref{ind-c-coe}). For example, in case 1, denote by $\tilde{c}_n^M(s,l)$ the following modified coefficient function
\begin{align}\label{modi-coeff-intro}
    \tilde{c}_n^M(s,l)&=\gamma(V)^{n}\textup{vol}(M)^{-n}\cdot\sum\limits_{\substack{M': M\subset M'\subset M'^{\vee}\\ \mathrm{length}_{\mathcal{O}}M'/M=l}} c_n^{M}(s,M')
\end{align}
then the key is the following inductive relation for 
 $\tilde{c}_n^M(s,l)$:
        \begin{align*} 
            (1-q^{-2s})\cdot\tilde{c}_n^M(s,l)=&q^{m_1-1-2s}P(m_1,\varepsilon_1)\cdot\tilde{c}_{n-1}^{M^\circ}\left(s-\frac{1}{2},l-1\right)\\
            &+P(2s+n+1-m_1,\varepsilon_0)\cdot\tilde{c}_{n-1}^{M}\left(s-\frac{1}{2},l\right),
            \end{align*} 
where $M^{\circ}= 
            H_{m_1-2}^{\varepsilon_1}[\pi]\obot H_{m_0}^{\varepsilon_0}$ if $M=H_{m_1}^{\varepsilon_1}[\pi]\obot H_{m_0}^{\varepsilon_0}$ and $P(\cdot, \varepsilon_i)$ is the extended primitive density function (see \S\ref{ssec: inductive relations}).
Here the induction is on $n$ so that eventually we can reduce to the following identity (see Theorem \ref{thecasen=0}):
\begin{equation*} \sum\limits_{l=0}^{m(M)}\tilde{c}_0^M(s,l)=1
    \end{equation*}
which establishes the base case of the induction. We refer the reader to \S \ref{sec: proof of local main theorem} for more details about the proof.

To prove Theorem \ref{thm: gamma factor intro}, first we note that $\gamma_n(s,\chi_V,T)$ is independent of the choice of $\Phi$, so we can choose $\Phi=\Phi_{M^n}$ for a self-dual or almost self-dual $M$ to test $\gamma_n(s,\chi_V,T)$. In particular, $(\cM_n(s)\Phi_{M^n})=c_n^M(s,M)\Phi_{M^n}(g,-s)$. Moreover, we note that $\gamma_n(s,\chi_V,T)$  for different $T$ can be related via \eqref{eq: gamma ind}. Therefore, we may assume $T$ is the moment matrix of a simple lattice to test $\gamma_n(s,\chi_V,T)$. So in order to find $\gamma_n(s,\chi_V,T)$, we can assume both $\Phi$ and $T$ are special so that $W_T(g,s,\Phi)$ and $W_T(g,-s,c_n^M(s,M)\Phi_{M^n}(g,-s))$ can be easily computed via local density theory, and hence we obtain $\gamma_n(s,\chi_V,T)$.

Finally, once Theorem \ref{thm: local-conj intro} and Theorem \ref{thm: gamma factor intro} are proved, one can obtain Theorem \ref{thm: fe local density intro} immediately through the relation between $W_T(e,s,\Phi_{M^n})$ and $ \Den(M,L,X)|_{X=q^{-s}}$ we mentioned (see Theorem \ref{thm: fe local density}).

\begin{example}
We revisit Example \ref{example: intro} (2) and prove \eqref{eq: example fe intro} using the method sketched above.
Recall that $M= H_4^+[\pi]$, $M'=H_2^+[\pi]\obot H_2^+$,  $M''=H_4^+$, and $L$ has rank $n=3$. Specializing Example \ref{exm: c_n intro} to the current case, we have 
			\begin{align}\label{eq: T2 intro}
				&(\cM_3(s)\Phi_{M^3})(g)\\ 
                &=c_M(s,M)  \Phi_{M^3}(g,-s)
				 + 
				(1+q)^2 c_M(s,M')
				\Phi_{M^{\prime 3}}(g,-s) +2(1+q)  c_M(s,M'')
				\Phi_{M^{\prime\prime  3}}(g,-s),  \notag
			\end{align} 
            where $(1+q)^2$ and $2(1+q)$ are the counting of vertex lattices that contain $M$ and isometric to $M'$ and $M''$ respectively, and
            \begin{align*}
                c_M(s,M)&= q^{-4}\frac{(1-q^{2-s})(1+q^{q-s})}{(1-q^{1-2s})(1-q^{-2s})},\quad c_M(s,M'')=  q^{-6}\frac{\left(1-q^{-s}\right)  }{(1-q^{1-s})}
                ,\\ \notag
                c_M(s,M')&=- 
				 q^{-6}\frac{\left(1-q^{2- s}\right)\left(1+q^{1-s}\right)(1-q^{-s})}{\left(1-q^{1-s}\right)\left(1-q^{1-2s}\right)} .
            \end{align*}

 Also, by specializing Example \ref{example: gamma intro}, we have
\begin{align*}
    \gamma_n(s,\chi_V,T)&=|\det T|^{-s}(-1,\det T)_F \cdot \epsilon(T) \cdot \frac{(1- q^{-2+s})(1-q^{-2+2s})}{(1- q^{1-s})(1-q^{1-2s})}.
    \end{align*}
    Moreover, \begin{align*}
W_T(e,s,\Phi_{M^n})=q^{-6}\Den(M,L,X)\mid_{X=q^{-s}},\qquad W_T(e,s,\Phi_{M'^n})=q^{-3}\Den(M',L,X)\mid_{X=q^{-s}}.
\end{align*}
Therefore, if we set $X=q^{-s}$, then \eqref{eq: T2 intro} specializes to
    \begin{align*}
				&X^{4+\val(L)}\Big( q^{-4}X^{-4}\frac{(1-q^{2}X)(1+q X)}{(1-q X^2)(1-X^2)}   \Den(M,L,X^{-1})\\
                &\quad\qquad\qquad-(1+q)^2q^{-3}X^{-4}\frac{\left(1-q^{2}X\right)\left(1+q X\right)(1-X)}{\left(1-q X\right)\left(1-qX^2\right)}
			\Den(M',L,X^{-1})\\
            &\quad\qquad\qquad +2(1+q) q^{-6}X^{-4}\frac{\left(1-X\right)  }{(1-q X)}\Den(M'',L,X^{-1})\Big)\\
            &= (-1,\det T)_F \cdot \epsilon(T) \cdot \frac{(1- q^{-2}X^{-1})(1-q^{-2}X^{-2})}{(1- qX)(1-qX^2)} \Den(M,L,X).
			\end{align*} 
Since 
\begin{align*}
   \Nor(M,X)=(1+X)^{-1},\quad
   \Nor(M',X)=1-q^{-1}X,\quad
   \Nor(M'',X)=(1-q^{-2}X)(1-q^{-2}X^2).
\end{align*}
we have
  \begin{align*}
				&X^{4+\val(L)}\Big(  q^{-4}X^{-4}\frac{(1-q^{2}X)(1+q X)}{(1-q X^2)(1-X^2)(1+X^{-1})}   \Den^M(L,X^{-1})\\
                &\quad\qquad\qquad-(1+q)^2q^{-3}X^{-4}\frac{\left(1-q^{2}X\right)\left(1+q X\right)(1-X)(1-q^{-1}X^{-1})}{\left(1-q X\right)\left(1-qX^2\right)}
			\Den^{M'}(L,X^{-1})\\
            &\quad\qquad\qquad+2(1+q) X^{-4}\frac{\left(1-X\right) (1-q^{-2}X^{-1})(1-q^{-2}X^{-2}) }{(1-q X)}\Den^{M''}(L,X^{-1})\Big)\\
            &= (-1,\det T)_F \cdot \epsilon(T)\cdot \frac{(1- q^{-2}X^{-1})(1-q^{-2}X^{-2})}{(1- qX)(1-qX^2)(1+X)} \Den^M(L,X).
			\end{align*} 
\end{example}
Factoring $\frac{(1- q^{-2}X^{-1})(1-q^{-2}X^{-2})}{(1- qX)(1-qX^2)(1+X)} $ out, and using the fact $(-1,\det T)_F \cdot \epsilon_T =\epsilon(L,V)=-1$, we obtain
\begin{align*}
    &\Den^M(L,X)=-X^{4+\val(L)}\Big(  \Den^M(L,X^{-1})+(1+q)^2 p_M^{M'}(X^{-1})\Den^{M'}(L,X^{-1}) \\
    &\quad\quad\qquad\qquad\qquad\qquad\qquad+2(1+q)p_M^{M''}(X^{-1})\Den^{M''}(L,X^{-1})\Big),
\end{align*}
Note that this is exactly the example given in \eqref{eq: FE sefldual intro}.

	\subsection{The structure of the paper}
	We introduce the basic notion of local density, weighted local density, Eisenstein series, Whittaker functions and intertwining operator in \S 2 and \S 3. Then we formulate the precise formula of intertwining operator in \S 4. In \S 5, we establish the difference formulas of weighted local densities which are the major tools that will be used to prove the Theorem \ref{thm: local-conj intro}  in \S 6. Using the results established, we prove Theorem \ref{thm: gamma factor intro} and Theorem \ref{thm: fe local density intro} in \S 7. Finally, we apply the local results to obtain a functional equation of Siegel Eisenstein series in \S 8.

\subsection{Acknowledgement}
We thank Zhuoni Chi, Xuhua He, Ben Howard, A. Raghuram, Michael Rapoport,  Hang Xue, Wei Zhang, and Jialiang Zou for helpful discussion. We obtained the results presented in this article around March 2026 and wrote the original manuscript ourselves. During revision, we used ChatGPT 6.1 to proofread the manuscript, polish the exposition.

\section{Weighted local density}
Let $p$ be a prime. Let $F$ be a $p$-adic local field with ring of integers $\of$, uniformizer $\pi\in\of$ and residue field $\of/(\pi)\simeq \mathbb{F}_{q}$ of size $q$. Let $\nu_F: F\rightarrow\mathbb{Z}\cup\{\infty\}$ be the normalized valuation on $F$ determined by $\pi$. Let $\psi:F\rightarrow\mathbb{C}^\times$ be a character with conductor $\of$.

\subsection{Notations on quadratic and Hermitian lattices}\label{not-ql}
\subsubsection{Quadratic lattices}\label{sec: quad lat}
A quadratic lattice $(M,q)$ is a finite free $\mathcal{O}_{F}$-module equipped with a quadratic form $q: M\rightarrow F$. Let $M_F\coloneqq M\otimes_{\of}F$ be the $F$-vector space associated to $M$. The quadratic form $q$ induces a symmetric bilinear form $M_F\times M_F\stackrel{(\cdot,\cdot)}\longrightarrow F$ by $(x,y)=q(x+y)-q(x)-q(y)$. We say the quadratic lattice is non-degenerate if the induced symmetric bilinear form $(\cdot,\cdot)$ on $M_F$ is non-degenerate. For a nonzero number $s\in F$, denote by $\langle s\rangle$ the rank $1$ $\mathcal{O}_F$- quadratic lattice with a generator $x$ such that $q(x)=s$.

For a non-degenerate quadratic lattice $M$, define $M^{\vee}=\{x\in M\otimes_{\mathcal{O}_{F}}F:(x,M)\subset \mathcal{O}_{F}\}$. We say a quadratic lattice $M$ is integral if $q(x)\in\mathcal{O}_{F}$ for all $x\in M$, is self-dual if it is integral and $M$ = $M^{\vee}$.
\par
Let $M$ be a non-degenerate quadratic lattice over $\mathcal{O}_F$ of rank $m$. Let $\{x_{i}\}_{i=1}^{m}$ be an $\of$ basis of $M$, and $t_{ij}=\frac{1}{2}(x_{i},x_{j})$, the discriminant of the quadratic lattice $M$ is
\begin{equation}\label{eq: disc}
    \textup{disc}(M) = (-1)^{m(m-1)/2}\textup{det}\left((t_{ij})\right)\in F^{\times}/(\mathcal{O}_F^{\times})^{2}.
\end{equation}
Let $\chi_F: F^{\times}/(F^{\times})^{2}\rightarrow\{\pm1,0\}$ be the following quadratic residue symbol, 
\begin{equation}\label{eq: chi of a lattice}
    \chi_F(x)=\begin{cases}
        1, &\textup{if $x\in \left(F^{\times}\right)^{2}$;}\\
        -1, &\textup{if $\nu_F(x)$ is even but $x\notin \left(F^{\times}\right)^{2}$;}\\
        0, &\textup{if $\nu_F(x)$ is odd.}
    \end{cases}
\end{equation}
Define $\chi_F(M)=\chi_F(\textup{disc}(M))$. Then $\chi_F(M) = 0$ if and only if $\nu_F(M):=\nu_F(\disc(M))$ is odd. A self-dual lattice is of the form $H_{n}^{\varepsilon}$ for some positive integer $n$ and $\varepsilon\in\{\pm\}$ so that $\chi_F\left(H_n^{\varepsilon}\right)=\varepsilon$ (cf. \cite[$\S$2.1]{LZ2}, see also $\S$\ref{ssec: self-dual at 2} for a discussion about the case $p=2$).
\par
We may choose $\{x_{i}\}_{i=1}^{m}$ to be an orthogonal basis of the quadratic space $M_F$, i.e. $t_{ij}=0$ if $i\neq j$ and $t_{ii}\neq 0$. Let $\mathrm{Hilb}(\cdot,\cdot)_{F}$ be the Hilbert symbol on the local field $F$. The Hasse invariant of the quadratic space $M_F$ is
\begin{equation*}
    \epsilon(M_F) = \prod\limits_{1 \leq i<j \leq m} \mathrm{Hilb}(t_{ii},t_{jj})_{F}\in\{\pm1\}.
\end{equation*}

\subsubsection{Hermitian lattices}\label{sec: herm lat}
Let $E$ be a finite étale algebra of degree $2$ over $F$, write $\eta:F^\times\rightarrow\{\pm1\}$ for the quadratic character associated to $E/F$, and $a\rightarrow\overline{a}$ for the nontrivial involution of $E$ over $F$. Define the residue field of $E$ as the residue field of $F$ if $E$ splits as $ F\times F$, and as the usual residue field of a non-archimedean local field if the extension $E/F$ doesn't split. 

Let $\Delta_{E/F}$ be the discriminant of the extension $E/F$. Write $u\in \mathcal{O}_E$ for a generator of the different ideal $\mathfrak{d}_{E/F}$ of $\mathcal{O}_E$ over $\mathcal{O}_F$ such that $\overline{u}=-u$. Then $(N_{E/F}u)=(\Delta_{E/F})$ as ideals of $\mathcal{O}_F$.

If $E/F$ is not split, let $\varpi$ be the uniformizer of $E$. If $E/F$ is unramified, we take $\varpi=\pi$.  If the extension $E/F$ is ramified, we take the base uniformizer $\pi=N_{E/F}(\varpi)$ and $u=\varpi-\overline{\varpi}$. If $E/F$ splits, let $\varpi=(\pi,\pi)$ under the isomorphism $E\simeq F\times F$.

A Hermitian lattice $M$ is a finite free $\mathcal{O}_E$-lattice equipped with a Hermitian pairing, i.e., an $\mathcal{O}_F$-bilinear map $M\times M\rightarrow E$ satisfying
\begin{equation*}
    \left(ax,y\right)=\left(x,\overline{a}y\right)=\overline{a}(x,y),\quad\quad(y,x)=\overline{(x,y)}
\end{equation*}
for all $x,y\in M$ and $a\in\mathcal{O}_E$. We call the map $x\in M\mapsto(x,x)\in F$ the quadratic normal form of the Hermitian form on $M$.

We say the Hermitian lattice $M$ is non-degenerate if the induced Hermitian pairing on $M_E\coloneqq M\otimes_{\mathcal{O}_E}E$ is non-degenerate. For a non-degenerate lattice $M$, let $\{x_i\}_{i=1}^m$ be an $\mathcal{O}_E$-basis of $M$ and $t_{ij}=(x_i,x_j)$. Define the discriminant $\mathrm{disc}(M)=(-1)^{m(m-1)/2}\det((t_{ij}))\in F^\times/N_{E/F}(\mathcal{O}_E^\times)$ and the number $\eta(M)=\eta(\mathrm{disc}(M))$ for the lattice $M$. For a nonzero number $s\in F$, denote by $\langle s\rangle$ the rank $1$ $\mathcal{O}_E$-Hermitian lattice with a generator $x$ such that $(x,x)=s$. 

Let $M$ be a non-degenerate Hermitian $\mathcal{O}_E$-lattice,  its (orthogonal) dual lattice is
\begin{equation}
   M^\vee\coloneqq\{x\in M_E:\textup{tr}_{E/F}(x,y)\in\mathcal{O}_F\,\,\textup{for all}\,\,y\in M\}.
\end{equation}
We say a Hermitian lattice is integral if $(x,x)\in\mathcal{O}_F$ for all $x\in M$, is self-dual if it is integral and $M=M^\vee$. If $E/F$ is unramified, a self-dual lattice is of the form $\langle1\rangle^{n}\coloneqq\langle1\rangle^{\obot n}$ for a positive integer $n$ (cf. \cite[$\S$3.2]{LZ}). If $E/F$ is ramified, a self-dual lattice is of the form $H^{n}\coloneqq H^{\obot n}$ where $H$ is an $\mathcal{O}_E$-lattice with fundamental matrix $\left(\begin{smallmatrix}
    0 & u^{-1}\\
    -u^{-1} & 0
\end{smallmatrix}\right)$ (cf. \cite[Remark 2.13]{LL2}). In the ramified case, we are also interested in Hermitian lattices of the form $I_{n}^{\varepsilon}=\obot_{i=1}^n\langle\varepsilon_i\rangle$ where $\varepsilon_i\in\mathcal{O}_F^{\times}$ and $\eta(I_{n}^\varepsilon)=\varepsilon$.

\subsection{Local densities}
\subsubsection{The quadratic case}
\begin{definition}\label{local-density-full-def}
Let $M,L$ be two non-degenerate integral quadratic $\mathcal{O}_{F}$-lattices of rank $m$ and $n$ respectively. Let $\textup{Rep}_{M,L}$ be the scheme of integral representations, an $\mathcal{O}_{F}$-scheme such that for any $\mathcal{O}_{F}$-algebra $R$,
\begin{equation*}
    \textup{Rep}_{M,L}(R)=\textup{QHom}(L\otimes_{\mathcal{O}_{F}}R, M\otimes_{\mathcal{O}_{F}}R),
\end{equation*}
where \textup{QHom} denotes the set of module homomorphisms which preserve the quadratic forms. The local density is defined to be
\begin{equation*}
    \textup{Den}(M,L)=\lim\limits_{d\rightarrow\infty}\frac{\#\textup{Rep}_{M,L}(\mathcal{O}_{F}/\pi^{d})}{q^{d\cdot \textup{dim}(\textup{Rep}_{M,L})_{F}}}.
\end{equation*}
 If $L$ and $M$ are not necessarily integral, let $a\geq0$ be an integer such that $L[\pi^{a}]$ and $M[\pi^{a}]$ are both integral. The local density is defined to be
\begin{equation*}
    \textup{Den}(M,L)=q^{-a\cdot n(n+1)/2}\lim\limits_{d\rightarrow\infty}\frac{\#\textup{Rep}_{M[\pi^{a}],L[\pi^{a}]}(\mathcal{O}_{F}/\pi^{d})}{q^{d\cdot \textup{dim}(\textup{Rep}_{M,L})_{F}}}.
\end{equation*}
This number is independent of the choice of $a$ by \cite[Proposition 5.6.1]{kitaoka1999arithmetic}.
\end{definition}
\begin{remark}\label{dim-rep}
If $M,L$ have rank $m,n$ respectively and the generic fiber $(\textup{Rep}_{M,L})_{F}\neq\varnothing$, then $n\leq m$ and $\textup{dim}(\textup{Rep}_{M,L})_{F}=mn-\frac{n(n+1)}{2}$.
\end{remark}
\begin{definition}\label{def: pri-local-density}
Let $M,L$ be two integral quadratic $\mathcal{O}_{F}$-lattices. Let $\textup{PRep}_{M,L}$ be the $\mathcal{O}_{F}$-scheme of primitive integral representations such that for any $\mathcal{O}_{F}$-algebra $R$,
\begin{equation*}
    \textup{PRep}_{M,L}(R)=\{\phi\in\textup{Rep}_{M,L}(R):\textup{$\phi$ is an isomorphism between $L_{R}$ and a direct summand of $M_{R}$}\}.
\end{equation*}
where $L_{R}$ (resp. $M_{R}$) is $L\otimes_{\mathcal{O}_{F}}R$ (resp. $M\otimes_{\mathcal{O}_{F}}R$). The primitive local density is defined to be
\begin{equation*}
    \textup{Pden}(M,L)=\lim\limits_{d\rightarrow\infty}\frac{\#\textup{PRep}_{M,L}(\mathcal{O}_{F}/\pi^{d})}{q^{d\cdot \textup{dim}(\textup{Rep}_{M,L})_{F}}}.
\end{equation*}
\end{definition}
\begin{remark}\label{rem: pri-local-quad}
For a positive integer $d$, a homomorphism $\phi\in\textup{Rep}_{M,L}(\mathcal{O}_{F}/\pi^{d})$ or $\textup{Rep}_{M,L}(\mathcal{O}_{F})$ is primitive if and only if $\overline{\phi} \coloneqq \phi\,\,\textup{mod}\,\pi$ defines an injective homomorphism $\overline{\phi}:\overline{L}\rightarrow\overline{M}$, which is equivalent to $\textup{dim}_{\mathbb{F}_{q}}(\phi(L)+\pi\cdot M)/\pi\cdot M = \textup{rank}_{\mathcal{O}_{F}}(L)$. 
\end{remark}
\begin{example}
    Let $n$ be a positive integer. Let $\varepsilon\in\{\pm\}$. Let $s\in\mathcal{O}_{F}$ be a nonzero number. It has been calculated explicitly that (\cite[(3.3.2.1)]{LZ2})
    \begin{equation}\label{pden-1}
    \textup{Pden}(H_{n}^{\varepsilon}, \langle s\rangle) = \begin{cases}
    1-q^{1-n}, & \textup{when $n$ is odd and $\pi\,\vert\, s$;}\\
    1+\varepsilon\chi_F(s)q^{(1-n)/2}, &\textup{when $n$ is odd and $\pi\nmid s$;}\\
    (1-\varepsilon q^{-n/2})(1+\varepsilon q^{1-n/2}), & \textup{when $n$ is even and $\pi\,\vert\, s$;}\\
    1-\varepsilon q^{-n/2}, & \textup{when $n$ is even and $\pi\nmid s$.}
    \end{cases}
\end{equation}
The formula also holds in residue characteristic $2$, where our convention in \S\ref{ssec: self-dual at 2} requires the rank $n$ to be even. For either characteristic, the formula follows from combining the finite-field count in \cite[Theorem~6.32]{LidlNiederreiter} and \cite[$\S$3.3]{CY}, since every nonzero solution modulo $\pi$ is a smooth point of the variety $q_{H_{n}^\varepsilon}(x)=s$.
\end{example}

\subsubsection{The Hermitian case}
\begin{definition}\label{her-loc-density}
    Let $M,L$ be two non-degenerate integral Hermitian lattices. Let $\textup{Rep}_{M,L}$ be the scheme of integral representations, an $\mathcal{O}_{F}$-scheme such that for any $\mathcal{O}_{F}$-algebra $R$,
\begin{equation*}
    \textup{Rep}_{M,L}(R)=\textup{HHom}(L\otimes_{\mathcal{O}_{F}}R, M\otimes_{\mathcal{O}_{F}}R),
\end{equation*}
where \textup{HHom} denotes the set of $\mathcal{O}_E\otimes_{\mathcal{O}_F}R$-linear module homomorphisms which preserve the quadratic normal forms of the Hermitian forms on $M$ and $L$. The local density is defined to be
\begin{equation}
        \den(M,L)\coloneqq\lim\limits_{d\rightarrow\infty}\frac{\#\mathrm{Rep}_{M,L}(\mathcal{O}_{F}/\pi^{d})}{q^{d\cdot\dim(\mathrm{Rep}_{M,L})_{F}}}
    \end{equation}
 If $L$ and $M$ are not necessarily integral, let $a\geq0$ be an integer such that $L[\pi^{a}]$ and $M[\pi^{a}]$ are both integral. The local density is defined to be
\begin{equation*}
    \textup{Den}(M,L)=q^{-a\cdot n^2}\lim\limits_{d\rightarrow\infty}\frac{\#\textup{Rep}_{M[\pi^{a}],L[\pi^{a}]}(\mathcal{O}_{F}/\pi^{d})}{q^{d\cdot \textup{dim}(\textup{Rep}_{M,L})_{F}}}.
\end{equation*}
This number is independent of the choice of $a$ by \cite[§3, (3.1)]{Hironaka1999}.

Define the primitive representation scheme $\textup{PRep}_{M,L}$ the same way as in Definition \ref{def: pri-local-density}. Define the primitive local density to be
\begin{equation*}
    \textup{Pden}(M,L)=\lim\limits_{d\rightarrow\infty}\frac{\#\textup{PRep}_{M,L}(\mathcal{O}_{F}/\pi^{d})}{q^{d\cdot \textup{dim}(\textup{Rep}_{M,L})_{F}}}.
\end{equation*}
\end{definition}
\begin{remark}
    There is another way to define the Hermitian local density, parallel to the quadratic case in Definition \ref{local-density-full-def}, here we follow the approach of \cite[$\S$15.4]{Chen2024}. 
    
    Recall that $u$ is the generator of the different ideal $\mathfrak{d}_{E/F}$ of $\mathcal{O}_E$ over $\mathcal{O}_F$. For positive integers $n\geq1$, define
\begin{equation}\label{dual-of-herm}
    \Herm_n\left(\mathcal{O}_F\right)^\ast\coloneqq\{b\in\Herm_n(F):b_{ii}\in\mathcal{O}_F\,\,\textup{for all}\,\,i\,\,\textup{and}\,\,b_{ij}\in u^{-1}\mathcal{O}_E\,\,\textup{for}\,\,i\neq j\}.
\end{equation}
It is the dual of $\Herm_n\left(\mathcal{O}_F\right)$ under the pairing $\Herm_n(F)\times\Herm_n(F)\rightarrow \mathbb{C}^\times$, $(a,b)\mapsto\psi(\mathrm{tr}(ab))$ if the conductor of $\psi$ is $\mathcal{O}_F$.

    Suppose $M,L$ have rank $m,n$ respectively. Let $S,T$ be the fundamental matrices of $M,L$ under some $\mathcal{O}_E$-basis. The local density is defined to be 
    \begin{equation}
        \den(M,L)\coloneqq\lim\limits_{d\rightarrow\infty}\frac{\vol\left(\{x\in\textup{M}_{m\times n}(\mathcal{O}_E):{^t\overline{x} Sx-T\in\pi^{d}\Herm_{n}(\mathcal{O}_F)^\ast}\}\right)}{q^{-dn^{2}}}
    \end{equation}
    where $\textup{M}_{m\times n}(\mathcal{O}_E)$ is given the Haar measure of total volume $1$.
\end{remark}
\begin{remark}
    As in Remark \ref{rem: pri-local-quad}, a homomorphism $\phi\in\textup{Rep}_{M,L}(\mathcal{O}_{F}/\pi^{d})$ or $\textup{Rep}_{M,L}(\mathcal{O}_{F})$ is primitive if and only if $\overline{\phi} \coloneqq \phi\,\,\textup{mod}\,\pi$ defines an injective homomorphism $\overline{\phi}:\overline{L}\rightarrow\overline{M}$.

    Notice that in the split case, fix an isomorphism $E\simeq F\times F$, then $M\simeq M_1\times M_2$ and $L\simeq L_1\times L_2$. The homomorphism $\overline{\phi}:\overline{L}\rightarrow\overline{M}$ gives two homomorphisms $\overline{\phi_i}:\overline{L_i}\rightarrow\overline{M_i}$, where $i=1,2$. The injectivity of $\overline{\phi}$ is equivalent to the injectivity of $\overline{\phi_1}$ and $\overline{\phi_2}$. 
\end{remark}
\begin{example}
    Let $s\in\mathcal{O}_F$ be a nonzero number. If $E/F$ is unramified, let $I_n=\langle1\rangle^{\obot n}$. It has been calculated explicitly that (\cite[Theorem 2.3]{FengYunZhang2024}, \cite[Theorem 3.5.1]{LZ}) for $n\geq1$,
    \begin{equation}\label{pri-her-a}
        \Pden\left(I_{n},\langle s\rangle\right)=\begin{cases}
            1-(\eta(\pi)q)^{-n}, &\textup{if $\pi\nmid s$;}\\
            \left(1-(\eta(\pi)q)^{-n}\right)\left(1-(\eta(\pi)q)^{1-n}\right), &\textup{if $\pi\vert s$.}
        \end{cases}
    \end{equation}
    
    If $E/F$ is ramified, it has also been calculated explicitly that (\cite[Lemma 2.15]{LL2}) for $n\geq1$,
    \begin{equation}\label{pri-her-b1}
        \Pden\left(H^n,\langle s\rangle\right)=1-q^{-2n}.
    \end{equation}
    Although the cited lemma assumes odd residue characteristic, the same argument yields the formula in residue characteristic $2$.
    Moreover, if the residue characteristic is odd, for the lattice $I_{n}^{\varepsilon}$ where $n\geq1$ and $\varepsilon\in\{\pm\}$ (\cite[Lemma A.11]{HSY3}), 
    \begin{equation}\label{pri-her-b2}
        \operatorname{Pden}(I_n^\varepsilon,\langle s\rangle)
=
\begin{cases}
1-q^{1-n},
  & n \text{ odd},\ \pi\mid s,\\[2pt]
1+\varepsilon\eta(s)q^{(1-n)/2},
  & n \text{ odd},\ \pi\nmid s,\\[2pt]
(1-\varepsilon q^{-n/2})(1+\varepsilon q^{1-n/2}),
  & n \text{ even},\ \pi\mid s,\\[2pt]
1-\varepsilon q^{-n/2},
  & n \text{ even},\ \pi\nmid s.
\end{cases}
    \end{equation}
\end{example}

\subsection{Measure on the unipotent group}
For a positive integer $n\geq1$, define $N_n(F)$ to be the group $\Sym_n(F)$ in case 1, or the group $\Herm_n(F)$ in case 2. There is a pairing on $N_n(F)$ defined in the following way:
\begin{equation}\label{pairing N_n}
        N_n(F)\times N_n(F)\rightarrow \mathbb{C}^\times,\,\,(a,b)\mapsto\psi(\textup{tr}(ab)).
    \end{equation} Moreover, define
\begin{equation}
    N_n(\mathcal{O}_F)\coloneqq\begin{cases}
        \Sym_n(\mathcal{O}_F), &\textup{case 1;}\\
        \Herm_n(\of), &\textup{case 2.}
    \end{cases}
\end{equation}

    With respect to the pairing (\ref{pairing N_n}) on the group $N_n(F)$, the dual $N_n(\mathcal{O}_F)^\ast$ takes the following form:
    Assume that the conductor of $\psi$ is $(\pi^{c(\psi)})$,
\begin{equation}\label{dual-of-N_n}
    N_n(\mathcal{O}_{F})^\ast=\begin{cases}
        \left\{b=(b_{ij})\in\textup{Sym}_n(F): b_{ii},2b_{ij}\in(\pi^{c(\psi)})\,\,\textup{for all}\,\,i\leq j\right\}, &\textup{case 1;}\\
        \pi^{c(\psi)}\cdot\textup{Herm}_n(\mathcal{O}_F)^\ast\,\,\textup{in}\,\,(\ref{dual-of-herm}), &\textup{case 2.}
    \end{cases}
\end{equation}
Therefore under the self-dual Haar measure on the group $N_n(F)$, the volume of $N_n(\mathcal{O}_{F})$ is given by (see \cite[pg. 131]{KR2} for the case $c(\psi)=0$):
    \begin{equation}\label{measure-on-N_n}
        \vol\left(N_n(\mathcal{O}_{F})\right)=\begin{cases}
            q^{c(\psi)n(n+1)/4}\vert 2\vert_F^{n(n-1)/4}, &\textup{case 1;}\\
            q^{c(\psi)n^2/2}\vert \Delta_{E/F}\vert_F^{n(n-1)/4}, &\textup{case 2.}
        \end{cases}
    \end{equation}

\subsection{Self-dual lattices}\label{ssec: self-dual at 2}
Recall that a non-degenerate quadratic (resp. Hermitian) lattice $M$ is self-dual if $M$ is integral and $M=M^\vee$.

If the residue characteristic is odd, a self-dual lattice $M$ takes the following form:
\begin{equation*}
    M\simeq\begin{cases}
        H_{n}^\varepsilon, &\textup{case 1;}\\
        I_n, &\textup{case 2a;}\\
        H^{n}, &\textup{case 2b,}
    \end{cases}
\end{equation*}
where $n\geq1$ is an integer and $\varepsilon\in\{\pm\}$.

The situation is a little bit different in case 1 if the residue characteristic is $2$. In case 1, there are (up to isometry) two rank 2 self-dual lattices,
\begin{equation}
    H_2^{+}\coloneqq\left(\mathcal{O}_{F}^2, q(x,y)=xy\right),\quad\quad H_2^-\coloneqq(\mathcal{O}_K, N_{K/F})
\end{equation}
where $K/F$ is the unique degree 2 unramified extension of $F$.  Generally, a self-dual lattice $M$ takes the following form:
\begin{equation}\label{self-dual: case 1}
    M\simeq H_{2n}^{+}\coloneqq \left(H_2^{+}\right)^{\obot n}\,\,\,\textup{or}\,\,\,H_{2n}^{-}\coloneqq \left(H_2^{+}\right)^{\obot n-1}\obot H_{2}^{-},
\end{equation}
where $n\geq1$ is an integer. This follows from \cite[Corollary 3.8]{Kirschmer2019}. Hence there doesn't exist an odd rank self-dual quadratic lattice.

\subsection{Simple vertex lattices}\label{ssec: vertex lattice}
Historically, an integral quadratic (resp. Hermitian) lattice $M\subset V$ over a finite place with odd residue characteristic is said to be ``vertex'' if $M\subset M^\vee\subset\pi^{-1}M$ (resp. $M\subset M^\vee\subset\varpi^{-1}M$). 

For our purposes, we modify the lattice conditions in residue characteristic $2$ and incorporate the conductor of the additive character.
Fix a nontrivial additive character $\psi: F\rightarrow\mathbb{C}^\times$, and introduce the notion of ``$\psi$-simple vertex" lattices.
Assume that the conductor of $\psi$ is $(\pi^{c(\psi)})$.
Define another quadratic/Hermitian space by
\begin{equation}\label{eq: twisted V}
    (V[\psi],q[\psi]) = (V, \pi^{-c(\psi)}q),\quad\quad(V[\psi],(\cdot,\cdot)[\psi])=(V,\pi^{-c(\psi)}(\cdot,\cdot)).
\end{equation}
For every lattice $M$ in $V$, denote by $M[\psi]$ the same lattice in $V[\psi]$. Notice that if $c(\psi)=0$, the quadratic/Hermitian space $V[\psi]\simeq V$ and the quadratic/Hermitian lattice $M[\psi]\simeq M$.
\begin{itemize}
    \item In case 1 and the residue characteristic is 2, a lattice $M\subset V$ is a $\psi$-simple vertex if there exists an isomorphism of quadratic lattices,
\begin{equation*}
    M[\psi]\simeq H_{m_1}^{\varepsilon_1}[\pi]\obot H_{m_0}^{\varepsilon_0},
\end{equation*}
for some even integers $m_0$ and $m_1$ according to (\ref{self-dual: case 1}), hence the dimension of $V$ is even. Notice that the summands are unique to isometry because the quadratic space $\left(M[\psi]^\vee/M[\psi],\overline{x}\mapsto\overline{\pi q[\psi](x)}\right)$ totally determines $m_1$ and $\varepsilon_1$, hence $m_0$ and $\varepsilon_0$.
    \item In case 2b and the residue characteristic is 2, a lattice $M\subset V$ is a $\psi$-simple vertex if $M[\psi]$ is self-dual, i.e., there exists an integer $n\geq1$ such that
\begin{equation*}
    M[\psi]\simeq H^n.
\end{equation*}
    \item In all other cases, a lattice $M\subset V$ is a $\psi$-simple vertex if $M[\psi]$ is a vertex lattice.
\end{itemize}

With the above modification, a $\psi$-simple vertex lattice $M$ can be described in the following way by the uniqueness of the Jordan decomposition \cite[Corollary 5.21]{schulzepillot2021lecture}: There exist two integers $m_0$, $m_1\geq0$ such that
\begin{itemize}
    \item [Case 1.] There exists an isomorphism of quadratic lattices,
    \begin{equation}\label{decom-J-I}
        M\simeq H_{m_1}^{\varepsilon_1}[\pi^{1+c(\psi)}]\obot H_{m_0}^{\varepsilon_0}[\pi^{c(\psi)}].
    \end{equation}
    \item [Case 2.] There exists an isomorphism of Hermitian lattices,
    \begin{equation}\label{decom-J-I-her}
        M\simeq \begin{cases}
            I_{m_1}[\pi^{1+c(\psi)}]\obot I_{m_0}[\pi^{c(\psi)}], &\textup{case 2a;}\\
            I_{m_1}^{\varepsilon}[\pi^{c(\psi)}]\obot H^{m_0}[\pi^{c(\psi)}], &\textup{case 2b.}
        \end{cases}
    \end{equation}
\end{itemize}
We say a $\psi$-simple vertex lattice $M$ is $\psi$-self dual if the lattice $M[\psi]$
is self dual, i.e., $m_1=0$ in \eqref{decom-J-I} and \eqref{decom-J-I-her}.
Moreover, if $c(\psi)=0$, we will simply call $\psi$-simple vertex (resp. $\psi$-self dual) lattice by simple vertex lattice (self-dual lattice).

\subsection{$r$-weighted local density}
Let $(V,q)$ (resp. $\left(V,(\cdot,\cdot)\right)$) be a quadratic space (resp. Hermitian space) such that $m=\textup{dim}_{F}V$ (resp. $m=\dim_E V$). Let $(\cdot,\cdot)$ be the associated bilinear form on $V$ in case 1. We say a pair of sub-lattices $(M_1,M_2)$ of $V$ is admissible if
\begin{itemize}
    \item [(a).]$\textup{rank}_{\of} M_1=\textup{rank}_{\of} M_2=m$ (resp. $\textup{rank}_{\mathcal{O}_E} M_1=\textup{rank}_{\mathcal{O}_E} M_2=m$).
    \item[(b).] $M_1\subset M_2\subset M_1^{\vee}$.
    \item[(c).] $\pi q(x)\in\of$ (resp. $\pi (x,x)\in\of$) for all elements $x\in M_2$.
\end{itemize}
\begin{example}\label{what-is-vertex}
    For a simple vertex lattice $M\subset V$, the pair $(M,M^{\vee})$ is admissible.
\end{example}

Assume that the conductor of $\psi_v$ is $\mathcal{O}_{F}$. Let $(M_1,M_2)$ be an admissible pair. Let $T\in\textup{Sym}_n(F)$ (resp. $T\in\Herm_n(F)$) be a matrix. For integers $d\geq1$ and $0\leq r\leq n$, define
\begin{align}\label{rrep-def}
    \rrep_{M_1,M_2}&(T,d)\coloneqq\\&\left\{\boldsymbol{x}=(x_1,\cdots,x_n)\in\left(M_1/\pi^{d}M_1\right)^{n-r}\times\left(M_2/\pi^{d+1}M_2\right)^{r}:q(\boldsymbol{x})\equiv T\,\textup{mod}\,\pi^{d}N_n(\of)^\ast\right\},\notag
\end{align}
where $q(\boldsymbol{x})$ is the inner product matrix 
\begin{equation}\label{inner product matrix}
    q(\boldsymbol{x})=\begin{cases}
        \left(\frac{1}{2}(x_i,x_j)\right), &\textup{case 1;}\\
        \left((x_i,x_j)\right), &\textup{case 2.}
    \end{cases}
\end{equation}
We point out that with our assumptions on the admissibility of the pair $(M_1,M_2)$, the matrix $q(\boldsymbol{x})$ is well-defined modulo $\pi^{d}N_n(\of)^\ast$, so that the statement $q(\boldsymbol{x})\equiv T\,\textup{mod}\,\pi^{d}N_n(\of)^\ast$ makes sense.
\begin{definition}\label{r-weighted}
    Let $(M_1,M_2)$ be an admissible pair in the $m$-dimensional quadratic (resp. Hermitian) space $V$. Let $T\in N_n(F)$ be a matrix. If the following limit exists, we define the $r$-weighted local density by
    \begin{equation}\label{eq: r-weighted local density}
        \Den^{r}\left((M_1,M_2),T\right)=\lim\limits_{d\rightarrow\infty}\#\rrep_{M_1,M_2}(T,d)\cdot\begin{cases}
            q^{-dn(m-(n+1)/2)}, &\textup{case 1;}\\
            q^{-dn(2m-n)}, &\textup{case 2.}
        \end{cases}
    \end{equation}
    If we take the admissible pair to be $(M,M^{\vee})$ where $M$ is a simple vertex lattice, we write the $r$-weighted local density as $\Den^{r}(M,T)$ for simplicity.
\end{definition}
\begin{remark}
    If the self dual part of a simple vertex lattice $M_1$ is sufficiently large, the limit \eqref{eq: r-weighted local density} exists for all matrices $T$ by the absolute convergence of the integral defining the intertwining operator \eqref{intertwining-operator} and Corollary \ref{intertwining-cal}.
\end{remark}
The two extreme cases, $r=0$ or $n$, are surely related to the local densities.

\begin{lemma}\label{extreme case}
    Let $(M_1,M_2)$ be an admissible pair in the $m$-dimensional quadratic (resp. Hermitian) space $V$. Let $M$ be a non-degenerate integral quadratic $\mathcal{O}_F$-lattice (resp. Hermitian $\mathcal{O}_E$-lattice) of rank $n$ with inner product matrix $T\in N_n(F)$ under an $\mathcal{O}_F$ (resp. $\mathcal{O}_E$)-basis of $M$. Then
    \begin{align*}
        \Den^{0}\left((M_1,M_2),T\right)&=\den(M_1,M),\,\,\,\,\\
        \Den^{n}\left((M_1,M_2),T\right)&=\den(M_2[\pi],M[\pi])\cdot\begin{cases}
            q^{n(m-(n+1)/2)}, &\textup{case 1;}\\
            q^{n(2m-n)}, &\textup{case 2.}
        \end{cases}
    \end{align*}
\end{lemma}
\begin{proof}
    For $r=0$, it's easy to verify that $\textup{Rep}^0_{M_1,M_2}(T,d)=\textup{Rep}(M_1,M)(\of/\pi^{d})$ for $d\geq1$. Therefore $\Den^{0}\left((M_1,M_2),T\right)=\den(M_1,M)$ by Definition \ref{local-density-full-def}, Definition \ref{r-weighted} and Remark \ref{dim-rep}.\par
    For $r=n$, it's easy to verify that $\textup{Rep}^{n}_{M_1,M_2}(T,d)=\textup{Rep}(M_2[\pi],M[\pi])(\of/\pi^{d+1})$ for $d\geq1$ in case 1, then the second identity follows from Definition \ref{local-density-full-def}, Definition \ref{r-weighted} and Remark \ref{dim-rep}. In case 2, let $S$ be the inner product matrix of an $\mathcal{O}_E$-basis of $M_2$,
    \begin{align*}
        \#\textup{Rep}^{n}_{M_1,M_2}(T,d)
        &=\vol\left(\{\boldsymbol{x}\in M_2^n:q(\boldsymbol{x})-T\in\pi^{d}N_{n}(\mathcal{O}_F)^\ast\}\right)\cdot\vol\left(\pi^{d+1}M_2\right)^{-n}
        \\
        &=\#\left(M_2/\pi^{d+1}M_2\right)^n\cdot\vol\left(\{x\in\textup{M}_{m\times n}(\mathcal{O}_E):{^t\overline{x} \pi Sx-\pi T\in\pi^{d+1}N_{n}(\mathcal{O}_F)^\ast}\}\right)
    \end{align*}
    Therefore the second identity follows from Definition \ref{her-loc-density}, Definition \ref{r-weighted}.
\end{proof}

\section{Eisenstein series and Whittaker functions}
\subsection{Eisenstein series}\label{sec: Eisenstein series}
Let $F$ denote a totally real field of degree $d$ and let $E$ be a CM extension of $F$. Denote by $\mathbb{A}$ (resp. $\mathbb{A}_E$) the ring of adèles over $F$ (resp. $E$). For a positive integer $n$, let $\textup{Mp}_{2n,\mathbb{A}}$ be the metaplectic double cover of $\textup{Sp}_{2n}(\mathbb{A})$, set
\begin{equation}
    \boldsymbol{\textup{G}}_n(\mathbb{A})=\begin{cases}
        \textup{Mp}_{2n,\mathbb{A}}, &\textup{case 1a};\\
        \textup{Sp}_{2n}(\mathbb{A}), &\textup{case 1b};\\
        \textup{U}(n,n)(\mathbb{A}), &\textup{case 2.}
    \end{cases}
\end{equation}
Denote by $P_n(\mathbb{A})$ the standard Siegel parabolic of $\gr$; then $P_n(\mathbb{A}) = M_n(\mathbb{A})N_n(\mathbb{A})$, where
\begin{align*}
    M_n(\mathbb{A}) &=\begin{cases}
        \{(m(a), \epsilon):\,a \in \textup{GL}_n(\mathbb{A}), \epsilon= \pm1\}, &\textup{in case 1a;}\\
        \{m(a):\,a \in \textup{GL}_n(\mathbb{A})\}, &\textup{in case 1b.}\\
    \end{cases} \\
    N_n(\mathbb{A}) &=\begin{cases}
        \{(n(b),1):\,b \in \textup{Sym}_n(\mathbb{A})\}, &\textup{in case 1a;}\\
        \{n(b):\,b \in \textup{Sym}_n(\mathbb{A})\}, &\textup{in case 1b.}
    \end{cases} 
\end{align*}
in case 1 and
\begin{align*}
    M_n(\mathbb{A}) &= \{m(a):\,a \in \textup{GL}_n(\mathbb{A}_E)\},\\
    N_n(\mathbb{A}) &= \{n(b):\,b \in \textup{Herm}_n(\mathbb{A})\}
\end{align*}
in case 2. We also write
\begin{equation*}
    \underline{m}(a)=\begin{cases}
        (m(a),1), &\textup{for $a\in\GL_n(\mathbb{A})$ in case 1a;}\\
        m(a), &\textup{for $a\in\GL_n(\mathbb{A})$ in case 1b or $a\in\GL_n(\mathbb{A}_E)$ in case 2.}
    \end{cases}
\end{equation*}
\begin{equation*}
    \underline{n}(b)=\begin{cases}
        (n(b),1), &\textup{for $b\in\Sym_n(\mathbb{A})$ in case 1a;}\\
        n(b), &\textup{for $b\in\Sym_n(\mathbb{A})$ in case 1b or $b\in\Herm_n(\mathbb{A})$ in case 2.}
    \end{cases}
\end{equation*}
\begin{equation*}
    \underline{w}_n=\begin{cases}
        (w_n,1), &\textup{case 1a;}\\
        w_n, &\textup{case 1b or case 2.}
    \end{cases}
\end{equation*}
where $w_n=\left(\begin{smallmatrix}
     & 1_n\\
     -1_n &
\end{smallmatrix}\right)$. For a place $v$ of $F$, we use $\boldsymbol{\textup{G}}_n(F_v)$, $P_n(F_v)$, $M_n(F_v)$ and $N_n(F_v)$ to denote the corresponding local group.
\par
Define $\mathrm{G}_0$ to be the trivial group $\{e\}$. For nonnegative integer $n^{\prime}\leq n$, denote $\eta_{n^{\prime}}^{n}:\boldsymbol{\textup{G}}_{n^{\prime}}\rightarrow\boldsymbol{\textup{G}}_{n}$ the natural embedding (\cite[(5.38), (5.39)]{GS}) induced by the following embedding of $\textup{M}_{2n^\prime}\rightarrow\textup{M}_{2n}$:
\begin{equation}
    \begin{pmatrix}
        A & B\\
        C & D
    \end{pmatrix}\mapsto\begin{pmatrix}
        1_{n-n^\prime} & & 0_{n-n^\prime}& \\
         & A & & B\\
         0_{n-n^\prime} & & 1_{n-n^\prime} & \\
          & C& & D
    \end{pmatrix},
\end{equation}
with $\eta_{n^\prime}^n\left((1,\epsilon)\right)=(1,\epsilon)$ in case 1a.
\par
Let $(V,q)$ be a non-degenerate quadratic space over $F$ of dimension $m$. Define a character $\chi_V$ of $M_n(\mathbb{A})$ in case 1 as follows: in case 1a,
\begin{equation}\label{chi-V-odd}
    \chi_V\left((m(a),\epsilon)\right)=\left(\det a,\disc(V)\right)_{\mathbb{A}}\cdot\begin{cases}
        \epsilon\cdot\gamma_\mathbb{A}(\det a,\psi)^{-1}, &\textup{if $m$ is odd;}\\
        1, &\textup{if $m$ is even.}
    \end{cases}      
\end{equation}
where $\gamma_\mathbb{A}$ denotes the Weil index. In case 1b,
\begin{equation}\label{chi-v-even}
    \chi_V(m(a))=\left(\det a,\disc(V)\right)_{\mathbb{A}}.
\end{equation}
Notice that a similar character of $M_n(F_v)$ can also be defined for a local quadratic space $V$ over $F_v$.
\par
Let $V$ be a Hermitian $E$-vector space of dimension $m$. Let $\eta:F^{\times}\backslash\mathbb{A}^{\times}\rightarrow\{\pm1\}$ be the quadratic character corresponding to the extension $E$ and fix a unitary character $\chi:E^{\times}\backslash\mathbb{A}_E^{\times}\rightarrow\mathbb{C}^{\times}$ such that $\chi\vert_{\mathbb{A}^{\times}}=\eta^{m}$. Define a character $\chi_V$ of $M_n(\mathbb{A})$ in case 2 as follows:
\begin{equation}\label{chi-v-her}
    \chi_V(m(a)) = \chi(\det a).
\end{equation}
Notice that a similar character of $M_n(F_v)$ can also be defined for a local Hermitian space $V$ over $E_v$. 

We may extend $\chi_V$ to a character of $P_n(\mathbb{A})$ by declaring it trivial on $N_n(\mathbb{A})$, and define the smooth induction
\begin{equation*}
    I_n(V,s)=\textup{Ind}_{P_n(\mathbb{A})}^{\gr}\left(\chi_V\vert\cdot\vert^{s}\right),
\end{equation*}
where the induction is normalized so that $s = 0$ belongs to the unitary axis. Concretely, elements of $I_n(V,s)$ are smooth functions $\Phi(\cdot, s) :\gr \rightarrow \mathbb{C}$ satisfying
\begin{equation*}
    \Phi((m(a), \epsilon)(n(b), 1)g, s)=\vert\det a\vert_\mathbb{A}^{s+\rho}\cdot\chi_V(m(a),\epsilon)\cdot\Phi(g,s),\,\,\rho=\frac{n+1}{2}
\end{equation*}
in case 1a, 
\begin{equation*}
    \Phi(m(a)n(b)g, s)=\vert\det a\vert_\mathbb{A}^{s+\rho}\cdot\chi_V(m(a))\cdot\Phi(g,s),\,\,\rho=\frac{n+1}{2}
\end{equation*}
in case 1b and
\begin{equation*}
    \Phi(m(a)n(b)g, s) = \vert \det a\vert^{s+\rho}_{\mathbb{A}_E}\cdot\chi_{V}(m(a))\cdot\Phi(g,s),\,\,\rho=\frac{n}{2}
\end{equation*}
in case 2. We say that a section $\Phi(\cdot,s)\in I_n(V,s)$ is standard if its restriction to the standard maximal compact subgroup $K_{n,\mathbb{A}}$ of $\gr$ is $K_{n,\mathbb{A}}$-finite and independent of $s$. For a place $v$ of $F$, denote by $I_{n,v}(V_v,s)$ and $K_{n,v}$ the corresponding local representation and maximal compact subgroup, it's easy to see that $I_n(V,s)\simeq\otimes'_v I_{n,v}(V_v,s)$. 
\par
Let
\begin{equation*}
    \boldsymbol{\textup{G}}_n(F)=\begin{cases}
        \textup{Sp}_{2n}(F), &\textup{case 1;}\\
        \textup{U}(n,n)(F), &\textup{case 2.}
    \end{cases}
\end{equation*}
then there is a canonical embedding $\boldsymbol{\textup{G}}_n(F)\rightarrow\gr$; the embedding is obvious in case 1b and case 2, and is given by the canonical splitting of the metaplectic cover $\textup{Mp}_{2n,\mathbb{A}} \rightarrow \textup{Sp}_{2n}(\mathbb{A})$ over $\textup{Sp}_{2n}(F)$ in case 1a. In the sequel we will tacitly identify $\boldsymbol{\textup{G}}_n(F)$ with its image under this embedding.
\par
Given a standard section $\Phi(\cdot,s) \in I_n(V, s)$ and $g\in\gr$, the Siegel Eisenstein series
\begin{equation*}
    E(g,s,\Phi)=\sum\limits_{\gamma\in P_n(F)\backslash\boldsymbol{\textup{G}}_n(F)}\Phi(\gamma g,s).
\end{equation*}
converges for $\textup{Re}(s)>\rho$, and admits meromorphic continuation to $s\in\mathbb{C}$.

\subsection{Fourier coefficients and Whittaker functions}\label{fourier-coe-def}
Fix a nontrivial additive character $\psi=\otimes_v\psi_v: F\backslash\mathbb{A}\rightarrow\mathbb{C}^\times$, we have a Fourier expansion
\begin{equation*}
    E(g,s,\Phi)=\sum\limits_{T}E_{T}(g,s,\Phi),
\end{equation*}
where $T$ ranges over $N_n(F)$, and
\begin{equation*}
    E_T^\psi (g, s,\Phi) =\int\limits_{N_n(F)\backslash N_n(\mathbb{A})}E(\underline{n}(b)g,s,\Phi)\psi\left(-\textup{tr}(Tb)\right)\textup{d}\underline{n}(b),
\end{equation*}
where $\textup{d}\underline{n}(b)$ denotes the Haar measure on $N_n(\mathbb{A})$ that is self-dual with respect to the pairing $(b, b^{\prime})\rightarrow\psi\left(\textup{tr}(bb^{\prime})\right)$. When $T$ is nonsingular, for factorizable $\Phi=\otimes_{v}\Phi_v$ we have a factorization of the Fourier coefficient into a product
\begin{equation*}
    E_T^\psi(g,s,\Phi)=\prod\limits_{v}W_{T,v}^{\psi_v}(g_v,s,\Phi_v),
\end{equation*}
where the local (generalized) Whittaker function is defined by
\begin{equation}\label{local-whittaker}
    W_{T,v}^{\psi_v}(g_v,s,\Phi_v)=\int\limits_{N_n(F_v)}\Phi_v(\underline{w}_n^{-1}\underline{n}(b)g_v,s)\psi_v\left(-\textup{tr}(Tb)\right)\textup{d}\underline{n}(b),
\end{equation}
and has meromorphic continuation to $s\in\mathbb{C}$. Although the factorization of the Fourier coefficient $E_T$ requires $T$ to be nonsingular, the integral (\ref{local-whittaker}) converges absolutely for all $T\in N_n(F_v)$ when $\textup{Re}(s)$ is sufficiently large (see the next section). 

When the conductor of the local additive character $\psi_v$ is $\mathcal{O}_{F_v}$,
we suppress it from the notation and simply use $W_{T,v}(g_v,s,\Phi_v)$ to denote
the local Whittaker function \eqref{local-whittaker}.
Throughout, omission of the additive character from the notation indicates this conductor assumption.

\subsection{Intertwining operators}
Let $\cM_n^\psi(s) = \otimes_v\cM_{n,v}^{\psi_v}(s)$ denote the standard intertwining operator, where the local intertwining operator,
\begin{equation*}
    \cM_{n,v}^{\psi_v}(s): I_{n,v}(V_v,s)\rightarrow I_{n,v}(V_v,-s)
\end{equation*}
is defined for $\textup{Re}(s)$ sufficiently large by the integral
\begin{equation}\label{intertwining-operator}
    \cM_{n,v}^{\psi_v}(s)\Phi_v(g_v)=\int\limits_{N_n(F_v)}\Phi_v(\underline{w}_n^{-1}\underline{n}(b)g_v,s)\textup{d}\underline{n}(b),\,\,\,\Phi_v\in I_{n,v}(V_v,s).
\end{equation}
Both $\cM_{n,v}^\psi(s)$ and $\cM_n^{\psi}(s)$ admit meromorphic continuation to $\mathbb{C}$. Notice that although the formula \eqref{intertwining-operator} doesn't involve the additive character $\psi_v$, the character still plays a role because the self-dual Haar measure on $N_n(F_v)$ is defined with respect to it, see \eqref{pairing N_n} and \eqref{measure-on-N_n}.

Like our convention for the local Whittaker functions, when the conductor of the local additive 
character $\psi_v$ is $\mathcal{O}_{F_v}$,
we suppress it from the notation and simply use $\cM_{n,v}(s)$ to denote
the local intertwining operator \eqref{intertwining-operator}.
Throughout, omission of the additive character from the notation indicates this conductor assumption.

\subsection{Weil representation and Schwartz functions}\label{weil-rep}
Let $\omega=\omega_{V,\psi}$ (resp. $\omega_v=\omega_{V_v,\psi_v}$) 
be the Weil representation of $\gr\times \textup{O}(V(\mathbb{A}))$ in case 1 and $\gr\times \textup{U}(V(\mathbb{A}))$ in case 2 (resp. $\boldsymbol{\textup{G}}_n(F_v)\times\textup{O}(V(F_v))$ in case 1 and $\boldsymbol{\textup{G}}_n(F_v)\times\textup{U}(V(F_v))$ in case 2) on the Schwartz space $\mathscr{S}(V(\mathbb{A})^{n})$ (resp. $\mathscr{S}(V_v^{n})$). For a place $v$, the Weil representation is given in the following way (\cite[$\S$2.8]{GanQiuTakeda2014RegularizedSiegelWeil}): for $\boldsymbol{x}\in V_v^n$,
\begin{align}
    \omega_v\left(\underline{m}(a)\right)\varphi(\boldsymbol{x})&=\chi_V(\underline{m}(a))\vert\det a\vert_v^{m/2}\varphi(\boldsymbol{x}\cdot a),\label{weil-formula-1}\\
    \omega_v\left(\underline{n}(b)\right)\varphi(\boldsymbol{x})&=\psi_v\left(\textup{tr}\left(bq(\boldsymbol{x})\right)\right)\varphi(\boldsymbol{x}),\label{weil-formula-2}\\
    \omega_v\left(\underline{w}_n^{-1}\right)\varphi(\boldsymbol{x})&=\gamma(V_v)^{-n}\int_{V_v^n}\varphi(\boldsymbol{y})\psi_v\left(-\textup{tr}\langle\boldsymbol{x},\boldsymbol{y}\rangle\right)\textup{d}\boldsymbol{y},\label{weil-formula-3}\\
    \omega_v\left(1,\epsilon\right)\varphi(\boldsymbol{x})&=\epsilon^m\varphi(\boldsymbol{x}),\,\,\textup{in case 1a.}\label{weil-formula-4}
\end{align}
Here the function $\textup{tr}\langle\cdot,\cdot\rangle$ is given by
 \begin{equation}
     \textup{tr}\langle\boldsymbol{x},\boldsymbol{y}\rangle=\begin{cases}
         \textup{tr}\left(\boldsymbol{x},\boldsymbol{y}\right), &\textup{case 1;}\\
         \textup{tr}_{E_v/F_v}\left(\textup{tr}\left(\boldsymbol{x},\boldsymbol{y}\right)\right), &\textup{case 2.}
     \end{cases}
 \end{equation}
 The measure on $V_v^n$ in \eqref{weil-formula-3} is the self-dual Haar measure with respect to the pairing $\mathrm{tr}\langle\cdot,\cdot\rangle$.
 
 The number $\gamma(V_v)$ is an eighth root of unity given in the following way (\cite[$\S$4.2]{Ichino2005Pullbacks} for case 1, \cite[(10.3)]{KR2} for case 2): let $\{x_{i}\}_{i=1}^m$ be a basis for the quadratic (resp. Hermitian) space $V_v$ and $t_{ij}=(x_i,x_j)$. Define $\det V_v=\det((t_{ij}/2))$ (resp. $\det V_v = \det((t_{ij}))$),
\begin{equation}\label{eq: weil index explicit}
    \gamma(V_v)=\begin{cases}
        \gamma_v(\det V_v,\psi_{v})\epsilon(V_v)\gamma_v(\psi_{v})^{m}, &\textup{case 1;}\\
         (\Delta, \det V_v)_v \gamma_v(-\Delta, \psi_{v})^{m}\gamma_v(-1, \psi_{v})^{-m}, &\textup{case 2,}
    \end{cases}
\end{equation}
here $\epsilon(V_v)$ is the Hasse invariant of the quadratic space $V_v$ and $\Delta$ is the discriminant of the extension $E_v/F_v$.

Fix a section $\Phi_{\infty}(\cdot,s)\in \otimes_{v\vert \infty}I_{n,v}(V_v,s)$. Let $\phi \in \mathscr{S}(V(\mathbb{A}_f)^{n})$ (resp. $\phi_v \in \mathscr{S}(V_v^{n})$) be a $K$-finite function, the function $\Phi_f(g) = \omega(g)\phi(0)$ (resp. $\Phi_v(g_v) = \omega_v(g_v)\phi_v(0)$) belongs to $\otimes_{v\nmid \infty}'I_{n,v}(V_v,s)$ (resp. $I_{n,v}(V_v, s_0)$), where
\begin{equation*}
    s_0=\begin{cases}
        \frac{m-n-1}{2}, &\textup{case 1;}\\
        \frac{m-n}{2}, &\textup{case 2.}
    \end{cases}
\end{equation*}
Let $\Phi_f(\cdot,s)\in \otimes_{v\nmid \infty}'I_{n,v}(V_v,s)$ (resp. $\Phi_v(\cdot,s)\in I_{n,v}(V_v,s)$) be the associated standard section, known as the standard Siegel--Weil section associated to $\phi$ (resp. $\phi_v$). This construction defines a map $\lambda_{f,s} : \mathscr{S}(V(\mathbb{A}_f)^n)\rightarrow \otimes_{v\nmid \infty}'I_{n,v}(V_v,s)$ ($\lambda _{v,s}: \mathscr{S}(V_v^n)\rightarrow I_{n,v}(V_v, s)$) which is $\boldsymbol{\textup{G}}_{n}(\mathbb{A}_f)$ (resp. $\boldsymbol{\textup{G}}_{n}(F_v)$)-intertwining only when $s=s_0$. 

For $\phi \in \mathscr{S} (V(\mathbb{A})^{n})$, we write
\begin{equation*}
    E(g,s,\phi)\coloneqq E(g,s,\Phi_{\infty}\otimes\lambda_{f,s}(\phi)),\,\,E_T(g,s,\phi)\coloneqq E_T(g,s,\Phi_{\infty}\otimes\lambda_{f,s}(\phi))
\end{equation*}
and similarly for $W_{T,v}(g_v, s, \phi_v)$.

\subsection{Scaling}\label{ssec: scaling}
Let $v$ be a finite place of $F$. Suppose that the conductor of the local additive character $\psi_v: F_v\rightarrow\mathbb{C}^\times$ is $(\pi_v^{c(\psi_v)})$ where $\pi_v$ is a uniformizer of the non-archimedean local field $F_v$. Define $\psi^\circ_v: F_v\rightarrow\mathbb{C}^\times$ by $\psi_v^\circ(x)=\psi_v(\pi_v^{c(\psi_v)}x)$, then the conductor of $\psi_v^\circ$ is $\mathcal{O}_{F_v}$.

Let $V_v$ be a non-degenerate quadratic (resp. Hermitian) space over $F_v$ (resp. $E_v$). Recall that we defined another quadratic (resp. Hermitian) space $V_v[\psi_v]$ in \eqref{eq: twisted V}.
\begin{lemma}\label{lem:principal-series-scaling}
For all $s\in\mathbb{C}$, we have $I_{n,v}(V_v,s)=I_{n,v}(V_v[\psi_v],s)$.
\end{lemma}

\begin{proof}
It suffices to prove that $\chi_{V_v}=\chi_{V_v[\psi_v]}$ on $P_n(F_v)$. We only give the detailed proof in case 1.
Notice that
$\operatorname{disc}(V_v[\psi])=(\pi_v^{-c(\psi_v)})^{\dim V_v}\operatorname{disc}(V_v)$ mod $(F_v^{\times})^2$,
therefore when $\dim V_v$ is even,
\begin{equation*}
    \chi_{V_v[\psi_v]}(m(a))=(\det a,\operatorname{disc}(V_v[\psi_v]))=(\det a,\operatorname{disc}(V_v))=\chi_{V_v}(m(a)),\quad m(a)\in P_n(F_v).
\end{equation*}

When $\dim V_v$ is odd, we have $\gamma_{v}(t,\psi_v)=(t,\pi_v^{c(\psi_v)})_v\gamma_{v}(t,\psi_v^\circ)$ for all $t\in F_v^\times$ by \cite[Corollary A.5(1)]{Rao1993}.
Therefore for $(m(a),\epsilon)\in P_n(F_v)$,
\begin{align*}
    \chi_{V_v[\psi_v]}((m(a),\epsilon))&=(\det a,(\pi_v^{-c(\psi_v)})^{\dim V_v}\operatorname{disc}(V_v))\cdot\epsilon\cdot\gamma_v(\det a, \psi_v^\circ)^{-1}\\
    &=(\det a,\pi_v^{-c(\psi_v)})\cdot(\det a,\operatorname{disc}(V_v))\cdot\epsilon\cdot(\det a,\pi_v^{-c(\psi_v)})\gamma_v(\det a, \psi_v)^{-1}\\
    &=(\det a,\operatorname{disc}(V_v))\cdot\epsilon\cdot\gamma_v(\det a, \psi_v)^{-1}=\chi_{V_v}((m(a),\epsilon)).
\end{align*}
Therefore $I_{n,v}(V_v,s)=I_{n,v}(V_v[\psi_v],s)$ by \eqref{chi-V-odd}.
\end{proof}

By the explicit formulas \eqref{weil-formula-1}-\eqref{weil-formula-4}, the two Weil representations $\omega_{V_v,\psi_v}$ and $\omega_{V_v[\psi_v],\psi_v^\circ}$ are the same, i.e., for all $\varphi\in\mathscr{S}(V_v^n)$,
\begin{equation}\label{eq: weil identity}
    \omega_{V_v,\psi_v}(g)\varphi = \omega_{V_v[\psi_v],\psi_v^\circ}(g)\varphi,\quad\quad g\in\mathrm{G}_n(F_v).
\end{equation}
We also refer to \cite[Chapter II, Corollary 6.1]{Kud96} (case 1) and \cite[$\S$2.5]{Gan23} (case 2) for the above identity. 
By \eqref{eq: weil identity}, for a Schwartz function $\varphi\in\mathscr{S}(V_v^n)$,
the two (identical!) representations $\omega_{V_v,\psi_v}$ and $\omega_{V_v[\psi_v],\psi_v^\circ}$
induce the same Siegel--Weil section in $I_{n,v}(V_v,s)=I_{n,v}(V_v[\psi_v],s)$.

\begin{lemma}\label{lem: intertwining two characters}
Let $\Phi_{v}$ be a section of $I_{n,v}(V_v,s)=I_{n,v}(V_v[\psi_v],s)$.
Then we have the following identity of two meromorphic families in \(s\),
\begin{equation}
    \cM_{n,v}^{\psi_v}(s)\Phi_v=\cM_{n,v}(s)\Phi_v\cdot\begin{cases}
        q^{c(\psi_v)n(n+1)/4}, &\textup{case 1;}\\
        q^{c(\psi_v)n^2/2}, &\textup{case 2.}
    \end{cases}
\end{equation}
\end{lemma}
\begin{proof}
    By \eqref{measure-on-N_n}, the two self-dual Haar measures $\mathrm{d}_{\psi_v}\underline{n}(b)$ and $\mathrm{d}_{\psi_v^\circ}\underline{n}(b)$ on $N_n(F_v)$ with respect to the character $\psi_v$ and $\psi_v^\circ$ are related by $\mathrm{d}_{\psi_v}\underline{n}(b) = q^{c(\psi_v)n(n+1)/4}\mathrm{d}_{\psi_v^\circ}\underline{n}(b)$ in case 1 and $\mathrm{d}_{\psi_v}\underline{n}(b) = q^{c(\psi_v)n^2/2}\mathrm{d}_{\psi_v^\circ}\underline{n}(b)$ in case 2.
\end{proof}

\subsection{Intertwining operator and weighted local density}
In the following paragraphs, we refer to the unitary case with $E_v/F_v$ unramified as case 2a, in which the split case as 2a$^{+}$, the inert case as 2a$^-$, with $E_v/F_v$ ramified as case 2b.

For a finite place, we fix an additive character $\psi_v$ with conductor $\mathcal{O}_{F_v}$. Let $H$ be the following rank $2$ lattices,
\begin{equation}
    H=\begin{cases}
        H_2^{+}, &\textup{case 1;}\\
        \langle1\rangle^{2}, &\textup{case 2a;}\\
        H, &\textup{case 2b.}
    \end{cases}
\end{equation}
 For integers $k\geq0$, let $H^k=H^{\obot k}$, it is a self-dual quadratic $\mathcal{O}_{F_v}$-lattice (resp. Hermitian $\mathcal{O}_{E_v}$-lattice) contained in the quadratic (resp. Hermitian) space $H_{F_v}^k\coloneqq H^k\otimes_{\mathcal{O}_{F_v}} F_v$.
\begin{lemma}
    Let $v$ be a finite place of $F$. Let $T\in N_n(F_v)$. Let $\phi_v\in\mathscr{S}(V_v^{n})$ be a Schwartz function. For sufficiently large integers $k$,
    \begin{align}\label{T-coefficient}
        &W_{T,v}\left(g_v,k+s_0,\phi_v\right)\\&=\gamma(V_v)^{-n}\int\limits_{N_n(F_v)}\int\limits_{\left(V_v\obot H_{F_v}^k\right)^{n}}\left(\omega_v^{[k]}(g_v)\left(\phi_v\otimes\boldsymbol{1}_{\left(H^k\right)^{n}}\right)(\boldsymbol{x})\right)\,\psi_v\left(\textup{tr}\,b(q(\boldsymbol{x})-T)\right)\textup{d}\boldsymbol{x}\,\textup{d}\underline{n}(b),\notag
    \end{align}
    where $\omega_v^{[k]}$ denotes the Weil representation associated to the space $V_v^{[k]}\coloneqq V_v\obot H_{F_v}^k$ and $\psi_v$.
    Moreover, let $\Phi_v=\lambda_{v,s}(\phi_v)\in I_{n,v}(V_v,s)$, we have
    \begin{align}\label{int-limit-T}
        &\left(\cM_{n,v}\left(k+s_0\right)\Phi_v\right)(g_v)\\&=\gamma(V_v)^{-n}\cdot\lim\limits_{T\rightarrow 0}\int\limits_{N_n(F_v)}\int\limits_{\left(V_v\obot H_{F_v}^k\right)^{n}}\left(\omega_v^{[k]}(g_v)\left(\phi_v\otimes\boldsymbol{1}_{\left(H^k\right)^{n}}\right)(\boldsymbol{x})\right)\,\psi_v\left(\textup{tr}\,b(q(\boldsymbol{x})-T)\right)\textup{d}\boldsymbol{x}\,\textup{d}\underline{n}(b).\notag
    \end{align}
\end{lemma}
\begin{proof}
We use Rallis’s interpolation trick. Let $\phi_v^{[k]}=\phi_v\otimes\boldsymbol{1}_{\left(H^k\right)^{n}}\in\mathscr{S}\left(\left(V_v^{[k]}\right)^n\right)$.
Since the conductor of $\psi_v$ is $\mathcal{O}_{F_v}$, as in \cite[(A.7), Lemma A.3]{Kudla97}, we have
\begin{equation*}
     \Phi_v\left(g_v,k+s_0\right)=\left(\omega_{v}^{[k]}(g_v)\phi_v^{[k]}\right)(0).
\end{equation*}
Then (\ref{T-coefficient}) follows from the formulas of Weil representation (\ref{weil-formula-1})--\eqref{weil-formula-4}. 

The intertwining operator (\ref{intertwining-operator}) converges absolutely if $\mathrm{Re}(s)$ is sufficiently large. By dominated convergence, we have the following identity for sufficiently large integers $k$,
\begin{equation*}
    \left(\cM_{n,v}\left(k+s_0\right)\Phi_v\right)(g_v)=\lim\limits_{T\rightarrow 0}W_{T,v}(g_v,k+s_0,\phi_v).
\end{equation*}
Then (\ref{int-limit-T}) follows from (\ref{T-coefficient}).
\end{proof}
\begin{corollary}\label{intertwining-cal}
    Let $v$ be a finite place of $F$. Let $T\in N_n(F_v)$. Let $M\subset V_v$ be a full rank simple vertex lattice. For integers $0\leq r\leq n$ and a sufficiently large integer $k$, we have
    \begin{align}\label{whitt-rrep}
        W_{T,v}\left(\eta_{r}^{n}\left(\underline{w}_r^{-1}\right),k+s_0,\boldsymbol{1}_{M^{n}}\right)&=\gamma(V_v)^{-n-r}\cdot\vol(M)^{n-r}\cdot\Den^{r}(M\obot H^k, T)\\&\times \begin{cases}
            \vert 2\vert_v^{n(n-1)/4}q^{-r(m+2k)}, &\textup{case 1;}\\
            \vert \Delta_{E_v/F_v}\vert_v^{n(n-1)/4} q^{-2r(m+2k)}, &\textup{case 2.}
        \end{cases}\notag
    \end{align}
    Moreover, let $\Phi_v=\lambda_{v,s}(\boldsymbol{1}_{M^{n}})\in I_{n,v}(V_v,s)$, we have
    \begin{align}\label{alpha-M}
        \cM_{n,v}\left(k+s_0\right)\Phi_v\left(\eta_{r}^{n}\left(\underline{w}_r^{-1}\right)\right)&=\gamma(V_v)^{-n-r}\cdot\vol(M)^{n-r}\cdot\lim\limits_{T\rightarrow0}\Den^{r}(M\obot H^k, T)\\&\times\begin{cases}
            \vert 2\vert_v^{n(n-1)/4}q^{-r(m+2k)}, &\textup{case 1;}\\
            \vert \Delta_{E_v/F_v}\vert_v^{n(n-1)/4} q^{-2r(m+2k)}, &\textup{case 2.}
        \end{cases}\notag
    \end{align}
\end{corollary}
\begin{proof}
    By (\ref{T-coefficient}), we have
    \begin{align}\label{whitt-rep}
        W_{T,v}&\left(\eta_{r}^{n}\left(\underline{w}_r^{-1}\right),k+s_0,\boldsymbol{1}_{M^{n}}\right)=\gamma(V_v)^{-n-r}\cdot\vol\left(M\obot H^k\right)^r\\&\times\lim\limits_{d\rightarrow\infty}\#\textup{Rep}_{M \obot H^k}^{r}(T,d)\cdot\vol\left(\pi^{d}\left(M\obot H^k\right)\right)^{n-r}\cdot\vol\left(\pi^{d+1}\left(M^\vee\obot H^k\right)\right)^{r}\cdot\int\limits_{\pi^{-d}N_n(\mathcal{O}_{F,v})}\textup{d}b.\notag
    \end{align}
    
    The measure of $N_n(\mathcal{O}_{F,v})$ is given by (\ref{measure-on-N_n}). Notice that $\vol\left(M\obot H^k\right)\cdot\vol\left(M^\vee\obot H^k\right)=1$, formula (\ref{whitt-rrep}) follows from (\ref{whitt-rep}). Then (\ref{alpha-M}) follows from (\ref{int-limit-T}) and (\ref{whitt-rrep}).
\end{proof}
\begin{remark}\label{volume-L}
    Let $M$ be a simple vertex lattice such that $M^\vee/M$ has dimension $h$ over the residue field of $F_v$ (resp. $E_v$), then under the self-dual measure on $V$,
    \begin{equation}\label{vol-L-vertex}
        \vol(M)=\begin{cases}
            q^{-h/2}, &\textup{cases 1, 2a$^+$ and 2b;}\\
            q^{-h}, &\textup{case 2a$^-$.}
        \end{cases}
    \end{equation}
\end{remark}

\section{Formulation of the local theorem}\label{sec:formulation-thm}
Throughout this section we fix a finite place $v$ of $F$. Let $\pi=\pi_v$ be a uniformizer of the integer ring $\mathcal{O}_{F_v}$, recall that we define $\varpi$ to be $\pi$ in case 1 and 2a, and a uniformizer in case 2b. 
Throughout this section, we fix a non-degenerate quadratic (resp. Hermitian) space $V=V_v$ over $F_v$ (resp. $E_v$) of dimension $m$, and an additive character $\psi_v:F_v\rightarrow\mathbb{C}^\times$ with conductor $(\pi^{c(\psi_v)})$.

From this section onward, we assume that $v$ has odd residue characteristic in case 1a. In the other cases, we allow arbitrary residue characteristic.
\subsection{Parahoric subgroup $\Gamma_0^n$}
Define the following compact subgroup of $\textup{G}_n(F_v)$:
    \begin{equation}\label{eq: compact subgroup}
        K\coloneqq\begin{cases}
            \tilde{\iota}_{2n}\left(\textup{Sp}_{2n}(\mathcal{O}_{F_v})\right), &\textup{case 1a;}\\
            \textup{Sp}_{2n}(\mathcal{O}_{F_v}), &\textup{case 1b;}\\
            \textup{U}(n,n)(F_v)\cap\mathrm{GL}_{2n}(\mathcal{O}_{E,v}), &\textup{case 2.}
            \end{cases}
    \end{equation}
The reduction modulo $\varpi$ map defines a surjective homomorphism $\rho: K\rightarrow\overline{\mathrm{G}}_n(\mathbb{F}_q)$ where $\overline{\mathrm{G}}_n$ is isomorphic to $\mathrm{Sp}_{2n}$ in case 1 and 2b, $\mathrm{U}(n,n)$ in case 2a$^{-}$ and $\mathrm{GL}_{2n}$ in case 2a$^{+}$. Notice that all three kinds of groups can be embedded into $\mathrm{Res}_{k/\mathbb{F}_q}\mathrm{GL}_{2n}$ where $k$ is the residue field of $E$ at $v$. Let $\overline{P}_n$ be the subgroup of $\overline{\mathrm{G}}_n$ with lower-left block $0_{n\times n}$, then $\overline{P}_n(\mathbb{F}_q)=\rho(K\cap P_n(F_v))$.

Define $\Gamma_0^{n}\coloneqq\rho^{-1}(\overline{P}_n(\mathbb{F}_q))\subset K$. Explicitly, in case 1b and case 2,
\begin{equation*}
    \Gamma_0^{n}=\begin{cases}
        \left\{\left(\begin{smallmatrix}
        a & b\\
        \varpi c & d
    \end{smallmatrix}\right):a,b,c,d\in\textup{M}_n(\mathcal{O}_{F_v})\right\}\bigcap
        \textup{Sp}_{2n}(F_v), &\textup{case 1b;}\\
        \left\{\left(\begin{smallmatrix}
        a & b\\
        \varpi c & d
    \end{smallmatrix}\right):a,b,c,d\in\textup{M}_n(\mathcal{O}_{E,v})\right\}\bigcap
        \textup{U}(n,n)(F_v), &\textup{case 2.}
    \end{cases}
\end{equation*}
In case 1a where $\textup{G}_n(F_v)=\textup{Mp}_{2n,F_v}$, if the residue characteristic of $v$ is odd, the subgroup $\Gamma_0^{n}\subset\textup{Sp}_{2n}(\mathcal{O}_{F_v})$ can be naturally embedded into $\textup{Mp}_{2n,F_v}$ because the cover $\textup{Mp}_{2n,F_v}\rightarrow\textup{Sp}_{2n}(F_v)$ splits over $\textup{Sp}_{2n}(\mathcal{O}_{F_v})$, which we denote by $\tilde{\iota}_{2n}:g\mapsto(g,\iota_{2n}(g))$. Then we embed $\Gamma_0^{n}$ to $\textup{Sp}_{2n}(\mathcal{O}_{F_v})$, and then to $\textup{Mp}_{2n,F_v}$ via this splitting map.

\subsection{A function on generators of $\Gamma_0^n$}
The group $\Gamma_0^{n}$ is generated by elements of the following type:
     \begin{align}
         &\{\underline{m}(a):\,\,a\in\textup{GL}_n(\mathcal{O}_{F_v})\,\,(\textup{case 1})\,/\,\textup{GL}_n(\mathcal{O}_{E_v})\,\,(\textup{case 2})\},\,\,\,\{\underline{n}(b):\,\,b\in N_n(\mathcal{O}_{F_v})\},\label{type1-allcase}\\
        &\left\{\tilde{\iota}_{2n}\left(\begin{smallmatrix}
             1_n & \\
             c & 1_n
         \end{smallmatrix}\right):\,\,c\in N_n(\mathcal{O}_{F_v})\cap\varpi\mathrm{M}_n(\mathcal{O}_{F_v})\right\}\,\,\,\,\textup{case 1a},\label{type2-allcase}\\
         &\left\{\left(\begin{smallmatrix}
             1_n & \\
             c & 1_n
         \end{smallmatrix}\right):\,\,c\in N_n(\mathcal{O}_{F_v})\cap\varpi\mathrm{M}_n(\mathcal{O}_{F_v})\,\,(\textup{case 1b})\,/N_n(\mathcal{O}_{F_v})\cap\varpi\mathrm{M}_n(\mathcal{O}_{E_v})\,\,(\textup{case 2})\right\}.
         \label{type2a-allcase}
     \end{align}
Define a function $\chv$ on these generators in the following way:
\begin{itemize}
    \item For elements of the form $\underline{m}(a)$ where $a\in\textup{GL}_n(\mathcal{O}_{F_v})$ in case 1 or $\textup{GL}_n(\mathcal{O}_{E_v})$ in case 2.
    \begin{equation*}
        \chv(\underline{m}(a))=\begin{cases}
        (\det a,\disc\,V[\psi_v])_v, &\textup{case 1;}\\
        \chi(\det a), &\textup{case 2.}
    \end{cases}
    \end{equation*}
    \item For elements of the form $\underline{n}(b)$ or (\ref{type2a-allcase}), define $\chv$ to be 1.
    \item For elements of the form in (\ref{type2-allcase}), define $\chv$ to be
    \begin{equation*}
        \chv\left(\tilde{\iota}_{2n}\left(\begin{smallmatrix}
             1_n & \\
             c & 1_n
         \end{smallmatrix}\right)\right)=\iota_{2n}\left(\begin{smallmatrix}
             1_n & \\
             c & 1_n
         \end{smallmatrix}\right).
    \end{equation*}
\end{itemize}

\subsection{$\chv$-equivariant sections}\label{sec: Gamma equivariant}
\begin{definition}
    A section $\Phi(\cdot,s)\in I_{n,v}(V,s)$ is $\chv$-equivariant if for $\gamma\in\Gamma_0^{n}$ of the form (\ref{type1-allcase}), (\ref{type2-allcase}) and (\ref{type2a-allcase}),
    \begin{equation}\label{chi-inv}
        \Phi(g\gamma,s)=\chv(\gamma)\cdot\Phi(g,s),\,\,g\in\textup{G}_n(F_v).
    \end{equation}
\end{definition}
\begin{lemma}\label{chiv-coset}
    Let $\Phi(\cdot,s)\in I_{n,v}(V,s)$ be a $\chv$-equivariant section.
    \begin{itemize}
        \item [(i).] The section $\left(\mathcal{M}_{n,v}(s)\Phi\right)(\cdot,-s)$ is also a $\chv$-equivariant section.
        \item[(ii).] Let $\Phi^\prime(\cdot,s)\in I_{n,v}(V,s)$ be another $\chv$-equivariant section. If $\Phi(\eta_r^n(\underline{w}_r^{-1}),s)=\Phi^\prime(\eta_r^n(\underline{w}_r^{-1}),s)$ for $0\leq r\leq n$, then $\Phi(g,s)=\Phi^\prime(g,s)$.
    \end{itemize}
\end{lemma}
\begin{proof}
    Part (i) follows directly from (\ref{intertwining-operator}). For part (ii), we first observe that a $\chv$-equivariant section $\Phi(g,s)$ is totally determined by its values at a set of double coset representatives of $P_n(F_v)\backslash\textup{G}_n(F_v)/\Gamma_0^n$, so we aim to show that the set $\{\eta_{r}^{n}(\underline{w}_r^{-1})\}_{r=0}^{n}$ forms a set of coset representatives of that double coset.
    
    By the Iwasawa decomposition of $\textup{G}_n(F_v)$, we have $\textup{G}_n(F_v)=P_n(F_v)\cdot K$. Therefore by the surjectivity of the morphism $\rho: K\rightarrow\overline{\mathrm{G}}_n(\mathbb{F}_q)$ and the fact that $\overline{P}_n(\mathbb{F}_q)=\rho(K\cap P_n(F_v))$,
    \begin{equation}\label{eq: double coset reduction}
        P_n(F_v)\backslash\textup{G}_n(F_v)/\Gamma_0^n\simeq P_n(F_v)\cap K\backslash K/\Gamma_0^{n}\simeq \overline{P}_n(\mathbb{F}_q)\backslash\overline{\mathrm{G}}_n(\mathbb{F}_q)/\overline{P}_n(\mathbb{F}_q),
    \end{equation}
    We are going to study the last double quotient in \eqref{eq: double coset reduction}.
    
    Let $S\subset\overline{\mathrm{G}}_n$ be the maximal split torus. It is given by
    \begin{equation}
        S=\begin{cases}
            \{\diag\{t_1,\cdots,t_n,t_1',\cdots,t_n'\}:t_i,t_i'\in\mathbb{G}_m\}, &\textup{case 2a$^+$;}\\
            \{\diag\{t_1,\cdots,t_n,t_1^{-1},\cdots,t_n^{-1}\}: t_i\in\mathbb{G}_m\}, &\textup{otherwise.}
        \end{cases}
    \end{equation}
    Then the character group $X^\ast(S)$ is free over $\mathbb{Z}$ generated by the characters $\varepsilon_i$ sending an element in $S$ to $t_i$ except the case 2a$^+$,
    where the character group is generated by $\varepsilon_i$ and $\varepsilon_i'$ by sending an element in $S$ to $t_i$ and $t_i'$.
    
    Let $W=N_{\overline{\mathrm{G}}_n}(S)(\mathbb{F}_q)/Z_{\overline{\mathrm{G}}_n}(S)(\mathbb{F}_q)$ and $W_P=N_{\overline{P}_n}(S)(\mathbb{F}_q)/Z_{\overline{P}_n}(S)(\mathbb{F}_q)$.
    They both act on $X^\ast(S)$.
    By \cite[$\S$15.28, $\S$18.24]{Milne2018RG} and \cite[$\S$2]{Liu2022},
\begin{equation}
    W=\begin{cases}
        S_{2n}, &\textup{case 2a$^+$;}\\
        \{\pm 1\}^n\rtimes S_n, &\textup{otherwise,}
    \end{cases}\quad\quad W_P=\begin{cases}
        S_n\times S_n, &\textup{case 2a$^+$;}\\
        S_n, &\textup{otherwise.}
    \end{cases}
\end{equation}
By the parabolic Bruhat decomposition
\cite[Corollary~5.20]{BorelTits1965}, the last double quotient in \eqref{eq: double coset reduction}
is indexed by the relative Weyl group double quotient $W_P\backslash W/W_P$.

If we are not in the case 2a$^+$, an element $(\delta=\{\delta_i\},\sigma)\in W$ acts on $X^\ast(S)$ by sending $\varepsilon_i$ to $\delta_i\cdot\varepsilon_{\sigma(i)}$. Multiplication on the right by \(W_P\) removes the permutation part, while conjugation by \(W_P\) rearranges the signs. Thus the double cosets are classified by the number of negative signs. On the other hand, the conjugation by $\eta_r^n(\underline{w}_r^{-1})$ sends $\varepsilon_i$ to $-\varepsilon_i$ if $i> n- r$ and keeps other $\varepsilon_i$ unchanged. Hence $\{\eta_{r}^{n}(\underline{w}_r^{-1})\}_{r=0}^{n}$ gives representatives for each double coset in \eqref{eq: double coset reduction}.

In the case 2a$^+$, the group $W$ permutes the set of all characters $\{\varepsilon_i,\varepsilon_i'\}_{i=1}^n$, while $W_P$ permutes the two sets $\{\varepsilon_i\}_{i=1}^n$ and $\{\varepsilon_i'\}_{i=1}^n$ independently. Let \(I=\{1,\ldots,n\}\). The double cosets of \(S_n\times S_n\) in \(S_{2n}\) are classified by the cardinality $|\sigma(I)\cap I^c|$. On the other hand, the conjugation by $\eta_r^n(\underline{w}_r^{-1})$ switches $\varepsilon_i$ and $\varepsilon_i'$ if $i>n- r$ and keeps other characters unchanged. Hence the corresponding permutation $\sigma_r$ satisfies that $|\sigma_r(I)\cap I^c|=r$. Therefore $\{\eta_{r}^{n}(\underline{w}_r^{-1})\}_{r=0}^{n}$ gives representatives for each double coset in \eqref{eq: double coset reduction}.
\end{proof}

\subsection{Simple vertex lattices and $\chv$-equivariant sections}\label{sec: vertex lattice and sections}
Let $M\subset V$ be a lattice of rank $m$. Denote by $\Phi_{M^{n}}(\cdot,s)$ the Siegel--Weil section in $I_n(V,s)$ associated to the Schwartz function $\boldsymbol{1}_{M^{n}}\in\mathscr{S}(V^{n})$ as in $\S$\ref{weil-rep}.
\begin{lemma}\label{invariance-gamma-pi}
     Let $M\subset V$ be a $\psi_v$-simple vertex lattice, the Siegel--Weil section $\Phi_{M^{n}}(\cdot,s)$ is $\chv$-equivariant.
\end{lemma}
\begin{proof}
    By \eqref{eq: weil identity}, we only need to prove the case that the conductor of $\psi_v$ is $\mathcal{O}_{F_v}$ and $M$ is a simple vertex lattice.
    We only give the proof for case 1a where $\textup{G}_n(F_v)=\textup{Mp}_{2n,F_v}$. Using formulas (\ref{weil-formula-1})-\eqref{weil-formula-4}, for elements in (\ref{type1-allcase}),
     \begin{align}
         \left(\omega_v\left(\underline{m}(a)\right)\boldsymbol{1}_{M^{n}}\right)(x)&=\chi_V\left(\underline{m}(a)\right)\cdot\boldsymbol{1}_{M^{n}}(x)=\chv\left(\underline{m}(a)\right)\cdot\boldsymbol{1}_{M^{n}}(x),\label{1-1}\\
         \left(\omega_v\left(\underline{n}(b)\right)\boldsymbol{1}_{M^{n}}\right)(x)&=\psi_v\left(\textup{tr}(bq(x))\right)\cdot\boldsymbol{1}_{M^{n}}(x)=\boldsymbol{1}_{M^{n}}(x)=\chv\left(\underline{n}(b)\right)\cdot\boldsymbol{1}_{M^{n}}(x).\label{1-2}
     \end{align}
     The formula (\ref{1-1}) holds because $a\in\textup{GL}_n(\mathcal{O}_{F_v})$, (\ref{1-2}) holds because $M$ is integral and $b\in\textup{Sym}_n(\mathcal{O}_{F_v})$.
     
     For elements in (\ref{type2-allcase}), notice that 
     \begin{equation*}
         \tilde{\iota}_{2n}\left(\begin{smallmatrix}
             1_n & \\
             \pi c & 1_n
         \end{smallmatrix}\right)=\left(1,\iota_{2n}\left(\begin{smallmatrix}
             1_n & \\
             \pi c & 1_n
         \end{smallmatrix}\right)\right)\cdot \underline{w}_n\cdot\underline{n}(-\pi c)\cdot\underline{w}_n^{-1}
     \end{equation*}
     By (\ref{weil-formula-3}), $\omega_v(\underline{w}_n^{-1})\boldsymbol{1}_{M^{n}}=\gamma(V)^{-n}\cdot\textup{vol}(M)^{n}\cdot\boldsymbol{1}_{\left(M^{\vee}\right)^n}$ and $\omega_v(\underline{n}(-\pi c))\boldsymbol{1}_{\left(M^{\vee}\right)^n}=\boldsymbol{1}_{\left(M^{\vee}\right)^n}$ since $q(M^{\vee})\subset\pi^{-1}\mathcal{O}_{F_v}$. Hence
     \begin{equation}\label{action-1}
         \omega_v\left(\underline{w}_n\cdot\underline{n}(-\pi c)\cdot\underline{w}_n^{-1}\right)\boldsymbol{1}_{M^{n}}=\omega_v\left(\underline{w}_n\right)\left(\omega_v\left(\underline{w}_n^{-1}\right)\boldsymbol{1}_{M^{n}}\right)=\boldsymbol{1}_{M^{n}}.
     \end{equation}
     Hence
     \begin{equation}\label{action-2}
         \omega_v\left(\tilde{\iota}_{2n}\left(\begin{smallmatrix}
             1_n & \\
             \pi c & 1_n
         \end{smallmatrix}\right)\right)\boldsymbol{1}_{M^{n}}=\iota_{2n}\left(\begin{smallmatrix}
             1_n & \\
             \pi c & 1_n
         \end{smallmatrix}\right)\boldsymbol{1}_{M^{n}}=\chv\left(\tilde{\iota}_{2n}\left(\begin{smallmatrix}
             1_n & \\
             \pi c & 1_n
         \end{smallmatrix}\right)\right)\boldsymbol{1}_{M^{n}}.
     \end{equation}
\end{proof}

\subsection{Self-dual lattices and spherical sections}\label{ssec: self-dual}
Let $K\subset \textup{G}_n(F_v)$ be the subgroup defined in \eqref{eq: compact subgroup}.
We say a section $\Phi\in I_{n,v}(V,s)$ is spherical if $\Phi(gk,s)=\Phi(g,s)$ for all $k\in K$ and $s\in\mathbb{C}$. 

\begin{lemma}\label{sph-self-dual}
    Let $M\subset V$ be a $\psi_v$-self-dual lattice. Assume that the fixed unitary character $\chi$ of $\mathbb{A}_{E}^\times$ is unramified at the places above $v$ in case 2, then the section $\Phi_{M^n}$ is spherical and $\Phi_{M^n}(e,s)=1$.
\end{lemma}
\begin{proof}
    By \eqref{eq: weil identity}, we only need to prove the case that the conductor of $\psi_v$ is $\mathcal{O}_{F_v}$ and $M$ is a self-dual lattice. We give the proof for the orthogonal case, the unitary case is similar. Since the quadratic space $V$ contains a self-dual lattice, the character $\chi_V$ is unramified and $\gamma(V)=1$. 
    
    By (\ref{1-1}) and (\ref{1-2}),  $\omega_v\left(\underline{m}(a)\right)\boldsymbol{1}_{M^{n}}=\omega_v\left(\underline{n}(b)\right)\boldsymbol{1}_{M^{n}}=\boldsymbol{1}_{M^{n}}$ if $a\in\textup{GL}_n(\mathcal{O}_{F_v})$ and $b\in\textup{Sym}_n(\mathcal{O}_{F_v})$. Here we use the integrality of the lattice $M$.
    
    Moreover, $\omega_v(\underline{w}_n^{-1})\boldsymbol{1}_{M^{n}}=\boldsymbol{1}_{M^{n}}$ since $\gamma(V)=1$. Here we use the fact that $M=M^\vee$. Therefore the function $\boldsymbol{1}_{M^n}$ is $K$-invariant, hence the section $\Phi_{M^n}$ is spherical.
\end{proof}

\subsection{Coefficient functions associated to simple vertex lattices}\label{coe-fuctioms-summart}
We fix some notations first, let
\begin{equation*}
    \mathcal{O}=\begin{cases}
        \mathcal{O}_{F_v}, &\textup{case 1;}\\
        \mathcal{O}_{E_v}, &\textup{case 2.}
    \end{cases}
\end{equation*}
Moreover, we say we are in case 2a$^+$ (resp. 2a$^-$) if the quadratic extension $E_v/F_v$ is split (resp. inert). We will use this notation throughout this article. 

In this subsection, we fix an additive character $\psi_v$ with conductor $\mathcal{O}_{F_v}$. Let $M\subset V$ be a simple vertex lattice over the ring $\mathcal{O}$. 
We have by  $\S$\ref{ssec: vertex lattice},
\begin{equation}\label{L=J-I}
    M\simeq J\obot I,
\end{equation}
where $I$ is a self-dual lattice, and $J^{\vee}=\varpi^{-1}J$. Define $m_1(M)$ the rank of $J$, while $m_0(M)$ the rank of $I$. For another simple vertex lattice $M^{\prime}\supset M$, the quotient $M^\prime/M$ is a finite module over $\mathcal{O}/\varpi$, which is a field except the case 2a$^{+}$. We write $l(M^\prime/M)$ for the $\mathcal{O}$-length of this module.

\subsubsection{Orthogonal case}
In the orthogonal case, $\mathcal{O}=\mathcal{O}_{F_v}$ and $\varpi=\pi$. The lattice $J\simeq H_{m_1}^{\varepsilon_1}[\pi]$ and $I\simeq H_{m_0}^{\varepsilon_0}$ where $\varepsilon_i\in\{\pm\}$ and $m_1+m_0=m$. For $i=0,1$, define $\chi_i$ to be the character $x\mapsto (x,\disc\,H_{m_i}^{\varepsilon_i})$ on $F_v^\times$. If $m_1\geq1$, define
\begin{equation*}
    \textup{sgn}(M)=(-1)^{[m_1(M)/2]}\cdot\varepsilon_1^{m_1(M)-1},
\end{equation*}
otherwise define $\mathrm{sgn}(M)=1$.
Define the following constant
\begin{equation}\label{cl-o}
    c_{M}=\textup{sgn}(M)\cdot q^{\left[\left(\frac{m_1(M)-1}{2}\right)^2\right]}.
\end{equation}
For another simple vertex lattice $M^\prime\supset M$, we define a function
 $Z_n^M(s,M')$ as follows.
 We use the following convention below. For a function $g(i)$ indexed by $i$ and $t\ge 0$, we set
    \begin{equation}\label{eq: product convention}
        \prod\limits_{i=1}^{-t}g(i)\coloneqq\prod\limits_{i=0}^{t-1}g(-i)^{-1}.
    \end{equation}
 In particular, when $t=0$, we simply get $1$.

\begin{itemize}
    \item [(1).] The dimension $m$ is even. Define
\begin{align}\label{even-c}
    Z_n^M(s,M^\prime)=&\frac{L_q\left(s-\frac{n-1}{2},\chi_V\right)}{L_q\left(s-\frac{n+1}{2},\chi_V\right)}\cdot\frac{\prod\limits_{i=1}^{[n/2]}\zeta_q(2s-n+2i)}{\prod\limits_{i=1}^{[m_1(M^\prime)/2]}\zeta_q(2s-n-1+2i)\cdot\prod\limits_{i=0}^{l(M^\prime/M)-1}\zeta_q(2s-i)}\\
    &\times\begin{cases}
        \prod\limits_{i=1}^{[n/2]-[m_1/2]}\frac{1}{\zeta_q(2s+n+2-m_1-2i)}, &\textup{if $m_1$ is odd;}\\
        \frac{L_q\left(s-\frac{n+1-m_1(M^\prime)}{2},\chi_0\right)}{L_q\left(s+\frac{n+1-m_1}{2},\chi_0\right)}\cdot\prod\limits_{i=1}^{[n/2]-[m_1/2]}\frac{1}{\zeta_q(2s+n+1-m_1-2i)}, &\textup{if $m_1$ is even.}
    \end{cases}\notag
\end{align}
\item[(2).] The dimension $m$ is odd. Define
\begin{align}\label{odd-c}
    Z_n^M(s,M^\prime)=&\frac{\prod\limits_{i=1}^{[(n+1)/2]}\zeta_q(2s-n-1+2i)}{\prod\limits_{i=1}^{[\left(m_1(M^\prime)+1\right)/2]}\zeta_q(2s-n-2+2i)\cdot\prod\limits_{i=0}^{l(M^\prime/M)-1}\zeta_q(2s-i)}\\
    &\times\begin{cases}
        \prod\limits_{i=1}^{[\left(n+1\right)/2]-[\left(m_1+1\right)/2]}\frac{1}{\zeta_q(2s+n+2-m_1-2i)}, &\textup{if $m_1$ is even;}\\
        \frac{L_q\left(s-\frac{n+1-m_1(M^\prime)}{2},\chi_0\right)}{L_q\left(s+\frac{n+1-m_1}{2},\chi_0\right)}\cdot\prod\limits_{i=1}^{[(n+1)/2]-[(m_1+1)/2]}\frac{1}{\zeta_q(2s+n+1-m_1-2i)}, &\textup{if $m_1$ is odd.}
    \end{cases}\notag
\end{align}
\end{itemize}

Finally, define \begin{align}\label{eq: c_n ortho}
c_n^M(s,M^\prime)=\gamma(V)^{-n}\textup{vol}(M)^n\vert 2\vert_v^{n(n-1)/4} c_{M^\prime}\cdot Z_n^M(s,M^\prime).
\end{align}

\subsubsection{Unitary case}
In the unitary case, $\mathcal{O}=\mathcal{O}_{E_v}$. Denote by $\eta$ the quadratic character associated to the quadratic extension $E_v/F_v$. If $m_1\geq1$, define
\begin{equation*}
    \textup{sgn}(M)=\begin{cases}
        (-1)^{m_1(M)}, &\textup{case 2a$^{+}$;}\\
        (-1)^{[m_1(M)/2]}, &\textup{case 2a$^{-}$;}\\
        (-1)^{[m_1(M)/2]}\varepsilon^{m-1}, &\textup{case 2b;}
    \end{cases}
\end{equation*}
otherwise define $\mathrm{sgn}(M)=1$.
Define the following constant
\begin{equation}\label{con-uc}
    c_{M}=\textup{sgn}(M)\cdot\begin{cases}
        q^{\frac{m_1(M)\left(m_1(M)-1\right)}{2}}, &\textup{case 2a;}\\
        q^{\left[\left(\frac{m_1(M)-1}{2}\right)^2\right]}, &\textup{case 2b;}
    \end{cases}
\end{equation}

Notice that in the split case, the quotient space $M^\prime/M$ is isomorphic to $\mathbb{F}_q^{a(M^\prime/M)}\times\mathbb{F}_q^{b(M^\prime/M)}$ as $\mathcal{O}/\varpi\simeq\mathbb{F}_q\times\mathbb{F}_q$-module.    
Clearly, the length defined in $\S$\ref{sect1.3} is given by $l(M^\prime/M)=a(M^\prime/M)+b(M^\prime/M)$.

Define the following function:
\begin{equation}\label{uc}
    Z_n^M(s,M^\prime)=\frac{\prod\limits_{i=0}^{n-1}L_q(2s-n+i+1,\eta^{i+m})}{\prod\limits_{i=0}^{m_1(M^\prime)-1}L_q(2s-n+i,\eta^{i+m})\cdot\prod\limits_{i=1}^{n-m_1}L_q(2s+i,\eta^{i+m-n})\cdot f_{M}^{M^\prime}(s)},
\end{equation}
where the function $f_{M}^{M^\prime}(s)$ is
\begin{equation}\label{fllpie}
    f_{M}^{M^\prime}(s)=\begin{cases}
        \prod\limits_{i=0}^{l(M^\prime/M)-1}L_q(2s-i,\eta^{i})L_q(2s-i,\eta^{i+1}), &\textup{case 2a$^-$ and 2b;}\\
        \prod\limits_{i=0}^{a(M^\prime/M)-1}\zeta_q(2s-i)\prod\limits_{i=0}^{b(M^\prime/M)-1}\zeta_q(2s-i), &\textup{case 2a$^+$.}
    \end{cases}
\end{equation}
Finally, define 
\begin{align}\label{eq: c_n unitary}
c_n^M(s,M^\prime)=\gamma(V)^{-n}\textup{vol}(M)^n\vert \Delta_{E_v/F_v}\vert_v^{n(n-1)/4} c_{M^\prime}\cdot Z_n^M(s,M^\prime). \end{align}

\subsection{Main local theorem}
Now we state our main local theorem.
\begin{theorem}\label{local-conj}
    Let $M\subset V$ be a simple vertex lattice. For positive integers $n$,
    \begin{equation}\label{local-conj-identity}
            \left(\mathcal{M}_{n,v}(s)\Phi_{M^{n}}\right)(g,-s)=\sum\limits_{\substack{M\subset M^\prime\\M'\textup{ simple vertex}}}c_n^{M}(s,M^\prime)\cdot\Phi_{M^{\prime n}}(g,-s).
        \end{equation}
\end{theorem}
This theorem will be proved in $\S$\ref{sec:proof}.
\begin{remark}
    Although we fix an additive character with conductor $\mathcal{O}_{F_v}$, Theorem \ref{local-conj-identity} can be easily generalized and proved for $\psi_v$-simple vertex lattice $M$ by results in \S\ref{ssec: scaling}. Here we only give the statement: Let $M\subset V$ be a $\psi_v$-simple vertex lattice. For positive integers $n$,
    \begin{equation}\label{local-conj-psi}
            \left(\mathcal{M}_{n,v}^{\psi_v}(s)\Phi_{M^{n}}\right)(g,-s)=\sum\limits_{\substack{M\subset M^\prime\\M'\textup{ $\psi_v$-simple vertex}}}c_n^{M[\psi_v]}(s,M^\prime[\psi_v])q^{c(\psi_v)\dim N_n/2}\cdot\Phi_{M^{\prime n}}(g,-s)
        \end{equation}
        here $\dim N_n=n(n+1)/2$ in case 1 and $\dim N_n=n^2$ in case 2.
\end{remark}
\subsection{Example: the spherical case}
The purpose of this subsection is to illustrate Theorem \ref{local-conj} in the simplest, and also the most classical setting: the spherical case. Roughly speaking, in this situation the degenerate principal series $I_{n,v}(V,s)$ of $\textup{G}_n(F_v)$ contains a unique spherical section $\Phi_n^\circ(\cdot,s)$ satisfying $\Phi_n^\circ(e,s)=1$ and
\begin{equation}\label{sph-outer}
    \left(\mathcal{M}_{n,v}(s)\Phi_n^\circ\right)(g,-s)=c_n(s)\cdot\Phi_n^\circ(g,-s)
\end{equation}
for some meromorphic function $c_n(s)$.  By the standard Gindikin--Karpelevich type argument \cite{PiatetskiShapiroRallis:1987}, as described by Langlands in \cite{Langlands:EulerProducts1971}, the coefficient function $c_n(s)$ has been computed explicitly in \cite[Theorem 5.1.1]{Sweet:1990:MetaplecticWeilSiegel} (case 1a), \cite[Lemma 4.1]{Kudla1988} (case 1b) and \cite[Theorem 13.6]{Shimura1997}. 
On the other hand, by Theorem \ref{local-conj}, $c_n(s) = c_n^M(s,M)$ for a self-dual lattice $M$. The following lemma verifies that the two formulas coincide. Equivalently, we recover the coefficient $c_n(s)$ via a new approach.

\begin{lemma}\label{sph-case}
    \begin{itemize}
        \item [(i).] For an unramified genuine representation $I_{n,v}(V,s)$ of $\textup{Mp}_{2n,F_v}$ where $v$ is an odd place,
        \begin{equation}\label{mp-c}
            c_n(s)=\prod\limits_{i=1}^{[(n+1)/2]}\frac{\zeta_q\left(2s-(n+1)+2i\right)}{\zeta_q(2s+n+2-2i)}.
        \end{equation}
        \item [(ii).] For an unramified representation $I_{n,v}(V,s)$ of $\textup{Sp}_{2n}(F_v)$,
        \begin{equation}\label{sp-c}
            c_n(s)=\vert 2\vert_v^{n(n-1)/4}\cdot\frac{L_q\left(s-\frac{n-1}{2},\chi_V\right)}{L_q\left(s+\frac{n+1}{2},\chi_V\right)}\cdot\prod\limits_{i=1}^{[n/2]}\frac{\zeta_q\left(2s-n+2i\right)}{\zeta_q(2s+n+1-2i)}.
        \end{equation}
        \item[(iii).] For an unramified representation $I_{n,v}(V,s)$ of $\textup{U}(n,n)(F_v)$,
        \begin{equation}\label{u-c}
            c_n(s)=\vert\Delta_{E_v/F_v}\vert_v^{n(n-1)/4}\prod\limits_{i=0}^{n-1}\frac{L_q\left(2s-n+i+1,\eta^{i}\chi_V\vert_{F_v^\times}\right)}{L_q\left(2s+n-i,\eta^{i}\chi_V\vert_{F_v^\times}\right)}.
        \end{equation}
    \end{itemize}
\end{lemma}
\begin{proof}
    For $(i)$, let $V$ be an odd dimensional quadratic space which contains a self-dual lattice $M$, then $I_{n,v}(V,s)$ is an unramified genuine representation of $\textup{Mp}_{2n,F_v}$ by (\ref{chi-V-odd}). Then $\Phi_{M^n}(g,s)=\Phi_n^\circ(g,s)$ by Lemma \ref{sph-self-dual}. Formula (\ref{mp-c}) follows from (\ref{odd-c}) by letting $m_1(M)=0$.

    For $(ii)$, let $V$ be an even dimensional quadratic space which contains a self-dual lattice $M$, then $I_{n,v}(V,s)$ is an unramified representation of $\textup{Sp}_{2n}(F_v)$ by (\ref{chi-v-even}). Then $\Phi_{M^n}(g,s)=\Phi_n^\circ(g,s)$ by Lemma \ref{sph-self-dual}. Formula (\ref{sp-c}) follows from (\ref{even-c}) by letting $m_1(M)=0$.

    For $(iii)$, let $V$ be an $m$-dimensional Hermitian space which contains a self-dual lattice $M$, take the unitary character $\chi_v$ satisfying $\chi_v\vert_{F_v^\times}=\eta^m$ to be an unramified one, then $I_{n,v}(V,s)$ is an unramified representation of $\textup{U}(n,n)(F_v)$. Then $\Phi_{M^n}(g,s)=\Phi_n^\circ(g,s)$ by Lemma \ref{sph-self-dual}. Formula (\ref{u-c}) follows from (\ref{uc}) by letting $m_1(M)=0$.
\end{proof}
\begin{remark}
    The calculations in Lemma \ref{sph-case} agree with \cite[Theorem 5.1.1]{Sweet:1990:MetaplecticWeilSiegel} (the metaplectic case), \cite[Lemma 4.1]{Kudla1988} (the symplectic case) and \cite[Theorem 13.6]{Shimura1997} (the unitary case).
\end{remark}
\begin{remark}
    In (i), we need to assume that $v$ is odd because to get an unramified genuine representation $I_{n,v}(V,s)$ of $\textup{Mp}_{2n,F_v}$, the quadratic space $V$ should be odd-dimensional and contains a self-dual lattice. However, such a quadratic space doesn't exist if the residue characteristic of $v$ is $2$.

    In (ii), the factor $\vert 2 \vert^{n(n-1)/4}$ arises because we are considering the self-dual measure $\textup{d}\underline{n}(b)$ on $N_n(F_v)$ instead of the standard measure $\textup{d}x$ on $N_n(F_v)\simeq F_v^{n(n+1)/2}$ (see \eqref{measure-on-N_n}).
\end{remark}

\section{Difference formula for weighted local density}
\subsection{Statement of the difference formula}
The main goal of this section is to prove the difference formula for weighted local densities. Such (unweighted) formulae appear in the works of Kudla and Rapoport \cite{KR1} (the unramified Hermitian case), He, Shi and Yang \cite{HSY3} (the ramified Hermitian case), Zhu \cite[Theorem 7.2.1]{Zhu2025ArithmeticSiegelWeil} (the case of self-dual quadratic lattice), He and Zhu \cite[Theorem 3.2.1]{HZ25} (the case of simple vertex quadratic lattice). Throughout this section, we fix a non-degenerate quadratic (resp. Hermitian) space $V=V_v$ over $F_v$ (resp. $E_v$).

We first introduce some pairs associated to a simple vertex lattice $M$. By $\S$\ref{ssec: vertex lattice}, there exist two integers $m_0, m_1\geq0$ and $\varepsilon_0,\varepsilon_1,\varepsilon\in\{\pm\}$, such that
\begin{equation}\label{eq: M}
        M=\begin{cases}
            H_{m_1}^{\varepsilon_1}[\pi]\obot H_{m_0}^{\varepsilon_0}, &\textup{case 1;}\\
            I_{m_1}[\pi]\obot I_{m_0}, &\textup{case 2a;}\\
            I_{m_1}^\varepsilon\obot H^{m_0}, &\textup{case 2b.}
        \end{cases}
    \end{equation}
For integers $m$, define the following lattices:
    \begin{align}
        M_{1}&=\begin{cases}
            H_{m_1-2}^{\varepsilon_1}[\pi]\obot H_{m_0}^{\varepsilon_0}\obot \langle -\pi^{m}\rangle, &\textup{case 1;}\\
            I_{m_1-2}[\pi]\obot I_{m_0}\obot \langle -\pi^{m}\rangle, &\textup{case 2a;}\\
            I_{m_1-2}^{\varepsilon}\obot H^{m_0}\obot\langle-\pi^m\rangle, &\textup{case 2b.}
        \end{cases}\label{M_100}\\
        M_{1}^{\prime}&=\begin{cases}
            H_{m_1-2}^{\varepsilon_1}[\pi^{-1}]\obot H_{m_0}^{\varepsilon_0}\obot \langle -\pi^{m-2}\rangle, &\textup{case 1;}\\
            I_{m_1-2}[\pi^{-1}]\obot I_{m_0}\obot \langle -\pi^{m-2}\rangle, &\textup{case 2a;}\\
            I_{m_1-2}^{\varepsilon}[\pi^{-1}]\obot H^{m_0}\obot\langle-\pi^{m-1}\rangle, &\textup{case 2b.}\label{L-100p}
        \end{cases}
    \end{align}
    \begin{align}
    M_{2}&=\begin{cases}
            H_{m_1}^{\varepsilon_1}[\pi]\obot H_{m_0-2}^{\varepsilon_0}\obot \langle -\pi^{m}\rangle, &\textup{case 1;}\\
            I_{m_1}[\pi]\obot I_{m_0-2}\obot \langle -\pi^{m}\rangle, &\textup{case 2a;}\\
            I_{m_1}^{\varepsilon}\obot H^{m_0-1}\obot\langle-\pi^m\rangle, &\textup{case 2b.}
        \end{cases}\label{M_200}\\
        M_{2}^{\prime}&=\begin{cases}
            H_{m_1}^{\varepsilon_1}[\pi^{-1}]\obot H_{m_0-2}^{\varepsilon_0}\obot \langle -\pi^{m}\rangle, &\textup{case 1;}\\
            I_{m_1}[\pi^{-1}]\obot I_{m_0-2}\obot \langle -\pi^{m}\rangle, &\textup{case 2a;}\\
            I_{m_1}^{\varepsilon}[\pi^{-1}]\obot H^{m_0-1}\obot\langle-\pi^m\rangle, &\textup{case 2b.}\label{L-200p}
        \end{cases}
    \end{align}
    
In case 2a$^+$, let $\pi_1=(\pi,1)$ and $\pi_2=(1,\pi)$. We further define
    \begin{equation}\label{l22a+}
        M_3=I_{m_1-1}[\pi]\obot I_{m_0-1}\obot \langle -\pi^{m}\rangle,\,\,\begin{cases}
            M_{3,+}^\prime=I_{m_1-1}[\pi^{-1}]\obot I_{m_0-1}\obot \pi_2^{-1}\langle -\pi^{m}\rangle,\\
            M_{3,-}^\prime=I_{m_1-1}[\pi^{-1}]\obot I_{m_0-1}\obot \pi_1^{-1}\langle -\pi^{m}\rangle.
        \end{cases}
    \end{equation}

    Except some exceptional cases we list in Remark \ref{imaginary}, define $P_1(m)\coloneqq(M_{1},M_{1}^{\prime})$, $P_2(m)\coloneqq(M_{2},M_{2}^{\prime})$ and $P_{3,+}(m)\coloneqq(M_3,M_{3,+}')$ (resp. $P_{3,-}(m)\coloneqq(M_3,M_{3,-}')$).
    
    For $T\in N_n(F)$ and $i=1$ or $2$, define $\Den^r(P_{i}(m),T)$ (resp. $\Den^r(P_{3,\pm}(m),T)$) to be the weighted local density $\Den^r\left((M_i,M_i'),T\right)$ (resp. $\Den^r\left((M_3,M_{3,\pm}'),T\right)$) if the pair $P_i(m)$ (resp. $P_{3,\pm}(m)$) is admissible, and $0$ otherwise.
    \begin{remark}\label{imaginary}
Notice that some of the lattices in \eqref{L-100p}--\eqref{l22a+} do not exist. We call such
lattices \emph{imaginary}. In \eqref{diff-formula-local-density}--\eqref{diff-formula-local-density-her-sp-2}, there are some exceptional cases in which the pair $P_{i}(0)$ or $P_i(1)$ should be defined separately. Outside these exceptional cases, any term involving an imaginary lattice is taken to be zero.

\begin{enumerate}
\item Case $1$. 
\begin{enumerate}
    \item $m_1=1$ and $\varepsilon_1=+$, set $P_1(1)=\bigl(H_{m_0}^{\varepsilon_0},\,H_{m_0}^{\varepsilon_0}\bigr)$.
    \item $m_0=1$ and $\varepsilon_0=+$, set $P_2(0)=\bigl(H_{m_1}^{\varepsilon_1}[\pi],H_{m_1}^{\varepsilon_1}[\pi^{-1}]\bigr)$.
    \item $m_1=2$ and $\varepsilon_1=-$, set $P_1(1)=\bigl(H_1^{-\chi_{F_v}(-1)}[\pi]\obot H_{m_0}^{\varepsilon_0},H_1^{-\chi_{F_v}(-1)}[\pi^{-1}]\obot H_{m_0}^{\varepsilon_0}\bigr)$.
\end{enumerate}

\item Case 2a.
\begin{enumerate}
    \item $m_1=1$, set $P_1(1)=\bigl(I_{m_0},\,I_{m_0}\bigr)$.
    \item $m_0=1$, set $P_2(0)=\bigl(I_{m_1}[\pi],\,I_{m_1}[\pi^{-1}]\bigr)$.
\end{enumerate}

\item Case 2b.
\begin{enumerate}
    \item $m_1=1$ and $\varepsilon=+$, set $P_1(0)=\bigl(H^{m_0},\,H^{m_0}\bigr)$.
    \item $m_1=2$ and $\varepsilon=-$, set $P_1(0)=\bigl(I_1^{-\eta(-1)}\obot H^{m_0},\varpi^{-1}I_1^{-\eta(-1)}\obot H^{m_0}\bigr)$
\end{enumerate}
\end{enumerate}
\end{remark}
    
\begin{theorem} \label{diff-loc-density}
    Let $M$ be a simple vertex lattice of the form in \eqref{eq: M}.
    Let $T\in N_n(F)$ be a matrix. For integers $m\geq0$, we have the following identities if all the involved weighted local densities exist:
    \begin{itemize}
        \item [(a).] In case 1, 
        \begin{align}\label{diff-formula-local-density}
&\Den^{r}\left(M,\begin{pmatrix}
            \pi^{m} & \\
             & T
        \end{pmatrix}\right)-q^{n+2-m_1-m_0}\cdot\Den^{r}\left(M,\begin{pmatrix}
            \pi^{m-2} & \\
             & T
        \end{pmatrix}\right) \\
&=
\begin{cases}
\begin{aligned}
& q^{n+1-m_0}\cdot\Pden\left(H_{m_1}^{\varepsilon_1},\langle\pi^{m-1}\rangle\right)\cdot\Den^{r}\left(P_1(m),T\right) \\
&\quad
+ q^{r}\cdot\Pden\left(H_{m_0}^{\varepsilon_0},\langle\pi^{m}\rangle\right)\cdot\Den^{r}\left(P_2(m),T\right),
& \textup{if}\,\,0\leq r\leq n,
\end{aligned}\\\\
\begin{aligned}
& q^{m_1+m_0-1}\cdot\Pden\left(H_{m_1}^{\varepsilon_1},\langle\pi^{m+1}\rangle\right)\cdot\Den^{n}\left(P_1(m+2),T\right)\\
&\quad
+ q^{n+m_0}\cdot\Pden\left(H_{m_0}^{\varepsilon_0},\langle\pi^{m}\rangle\right)\cdot\Den^{n}\left(P_2(m),T\right),
& \textup{if}\,\,r=n+1.
\end{aligned}
\end{cases}\notag
\end{align}
        \item [(b).] If $E/F$ is inert,
        \begin{align}\label{diff-formula-local-density-her-un}
&\Den^{r}\left(M,\begin{pmatrix}
            \pi^{m} & \\
             & T
        \end{pmatrix}\right)-q^{2n+2-2m_1-2m_0}\cdot\Den^{r}\left(M,\begin{pmatrix}
            \pi^{m-2} & \\
             & T
        \end{pmatrix}\right) \\
&=
\begin{cases}
\begin{aligned}
& q^{2n+1-2m_0}\cdot\Pden\left(I_{m_1},\langle\pi^{m-1}\rangle\right)\cdot\Den^{r}\left(P_1(m),T\right) \\
&\quad
+ q^{2r}\cdot\Pden\left(I_{m_0},\langle\pi^{m}\rangle\right)\cdot\Den^{r}\left(P_2(m),T\right),
& \textup{if}\,\,0\leq r\leq n,
\end{aligned}\\\\
\begin{aligned}
& q^{2m_1+2m_0-1}\cdot\Pden\left(I_{m_1},\langle\pi^{m+1}\rangle\right)\cdot\Den^{n}\left(P_1(m+2),T\right)\\
&\quad
+ q^{2n+2m_0}\cdot\Pden\left(I_{m_0},\langle\pi^{m}\rangle\right)\cdot\Den^{n}\left(P_2(m),T\right),
& \textup{if}\,\,r=n+1.
\end{aligned}
\end{cases}\notag
\end{align}
    \item [(c).] If $E/F$ is ramified,
    \begin{align}\label{diff-formula-local-density-her-ra}
&\Den^{r}\left(M,\begin{pmatrix}
            \pi^{m} & \\
             & T
        \end{pmatrix}\right)-q^{n+1-m_1-2m_0}\cdot\Den^{r}\left(M,\begin{pmatrix}
            \pi^{m-1} & \\
             & T
        \end{pmatrix}\right) \\
&=
\begin{cases}
\begin{aligned}
& q^{n+r-2m_0}\cdot\Pden\left(I_{m_1}^{\varepsilon},\langle\pi^{m}\rangle\right)\cdot\Den^{r}\left(P_1(m),T\right) \\
&\quad
+ q^{2r}\cdot\Pden\left(H_{m_0},\langle\pi^{m}\rangle\right)\cdot\Den^{r}\left(P_2(m),T\right),
& \textup{if}\,\,0\leq r\leq n,
\end{aligned}\\\\
\begin{aligned}
& q^{n+2m_1+4m_0-1}\cdot\Pden\left(I_{m_1}^\varepsilon,\langle\pi^{m+1}\rangle\right)\cdot\Den^{n}\left(P_1(m+1),T\right)\\
&\quad
+ q^{2n+m_1+4m_0}\cdot\Pden\left(H_{m_0},\langle\pi^{m}\rangle\right)\cdot\Den^{n}\left(P_2(m),T\right),
& \textup{if}\,\,r=n+1.
\end{aligned}
\end{cases}\notag
\end{align}
    \item[(d).] If $E/F$ splits, define $c(t)=2-\delta_0(t)$, i.e., $c(t)=2$ except that $c(0)=1$. For integers $0\leq r\leq n$,
    \begin{align}
        &\Den^{r}\left(M,\begin{pmatrix}
            \pi^{m} & \\
             & T
        \end{pmatrix}\right)-q^{2n+2-2m_1-2m_0}\cdot\Den^{r}\left(M,\begin{pmatrix}
            \pi^{m-2} & \\
             & T
        \end{pmatrix}\right)\label{diff-formula-local-density-her-sp}\\
        =&\sum\limits_{t=0}^{m-1}\,c(t)q^{t(n+1-m_1-m_0)+2n+1-2m_0}\cdot\Pden\left(I_{m_1},\langle\pi^{m-t-1}\rangle\right)\cdot\Den^{r}\left(P_1(m-t),T\right)\notag\\&+\sum\limits_{t=0}^{m}c(t)q^{t(n+1-m_1-m_0)+2r}\cdot\Pden\left(I_{m_0},\langle\pi^{m-t}\rangle\right)\cdot\Den^{r}\left(P_2(m-t),T\right)\notag\\&+\sum\limits_{\substack{0\leq t\leq m\\\ast\in\{\pm\}}}c(t)q^{t(n+1-m_1-m_0)+r+n+1-m_0}(1-q^{-m_1})(1-q^{-m_0})\cdot\Den^{r}\left(P_{3,\ast}(m-t),T\right)\notag.
    \end{align}
    For $r=n+1$,
    \begin{align}
        &\Den^{n+1}\left(M,\begin{pmatrix}
            \pi^{m} & \\
             & T
        \end{pmatrix}\right)-q^{2n+2-2m_1-2m_0}\cdot\Den^{n+1}\left(M,\begin{pmatrix}
            \pi^{m-2} & \\
             & T
        \end{pmatrix}\right)\label{diff-formula-local-density-her-sp-2}\\
        =&\sum\limits_{t=0}^{m+1}\,c(t)q^{t(n+1-m_1-m_0)+2m_1+2m_0-1}\cdot\Pden\left(I_{m_1},\langle\pi^{m+1-t}\rangle\right)\cdot\Den^{n}\left(P_1(m+2-t),T\right)\notag\\&+\sum\limits_{t=0}^{m}c(t)q^{t(n+1-m_1-m_0)+2n+2m_0}\cdot\Pden\left(I_{m_0},\langle\pi^{m-t}\rangle\right)\cdot\Den^{n}\left(P_2(m-t),T\right)\notag\\&+\sum\limits_{\substack{0\leq t\leq m+1\\\ast\in\{\pm\}}}c(t)q^{t(n+1-m_1-m_0)+n+m_1+2m_0}(1-q^{-m_1})(1-q^{-m_0})\cdot\Den^{n}\left(P_{3,\ast}(m+1-t),T\right).\notag
    \end{align}
    \end{itemize}
\end{theorem}

\subsection{Orbits of primitive elements}
Recall the notation we used in $\S$\ref{coe-fuctioms-summart}. A simple vertex lattice $M\subset V$ takes the following form ($\S$\ref{ssec: vertex lattice})
\begin{equation}
    M\simeq J\obot I,
\end{equation}
where $I$ is a self-dual lattice, and $J^{\vee}=\varpi^{-1}J$. 

If we are not in the case 2a$^+$, we say an element $x\in M$ is essentially primitive if $x\notin\varpi M$. For the case 2a$^+$, we say an element $x\in M$ is essentially primitive if $x\notin\pi_i M$ for $i=1,2$, where we recall $\pi_1=(\pi,1)$ and $\pi_2=(1,\pi)$. 

In all the cases, we say an element is not primitive if $x\in\varpi M$. Notice that an element is either essentially primitive or not primitive if we are not in the case 2a$^+$. 

Let $\textup{G}(M)$ be the group of isometries of the lattice $M$.
\begin{lemma}\label{orbit-vertex}
    Let $x=x_J+x_I$ be a primitive element in $M$ where $x_J\in J$ and $x_I\in I$. 
    \begin{itemize}
        \item [(a).] If $x_I$ is essentially primitive in $I$, there exists an element $g\in G(M)$ such that $g\cdot x\in I$.
        \item[(b).] If $x_I$ is not primitive in $I$, there exists an element $g\in G(M)$ such that $g\cdot x\in J$.
    \end{itemize}
\end{lemma}
\begin{proof}
    In case 2, if $E_v/F_v$ is unramified, similar strategy as \cite[Lemma 3.1.1]{HZ25} can be applied. If $E_v/F_v$ is ramified, the lemma is proved by combining \cite[Lemma A.2, Lemma A.4]{HSY3}. The case 1 can be proved similarly, see also \cite{HZ25}. 
\end{proof}

\subsection{Decomposition of some sets}
For simplicity, we write the simple vertex lattice $M=J\obot I$ as in (\ref{L=J-I}). The case 2a$^+$ is different from other cases, which we will study separately later in this subsection. In this subsection, we use the symbol $\textup{PRep}_M(L,d)$ to denote the set $\textup{PRep}_{M,L}(\mathcal{O}_F/\pi^d)$.
\begin{lemma}
    Let $m\geq0$ be an integer. For all sufficiently large integers $d$, we have a decomposition of the set $\textup{Rep}^0_M(\langle\pi^{m}\rangle,d)$ as follows,
    \begin{itemize}
        \item [(a).] In case 1 or case 2a$^-$,
        \begin{align}\label{decom}
        \textup{Rep}^0_M(\langle\pi^{m}\rangle,d)&=\bigsqcup\limits_{i=0}^{[m/2]}\bigsqcup\limits_{t\in\of/(\pi^{i})}\textup{PRep}_{M}\left(\langle \pi^{m-2i}(1+\pi^{d-m}t)\rangle,d-i\right)\\
        &\simeq\bigsqcup\limits_{i=0}^{[m/2]}\bigsqcup\limits_{t\in\of/(\pi^{i})}\textup{PRep}_M\left(\langle \pi^{m-2i}\rangle,d-i\right).\notag
    \end{align}
    \item[(b).] In case 2b, there is a morphism
    \begin{align}\label{decom-ra}
        \textup{Rep}^0_M(\langle\pi^{m}\rangle,d)\rightarrow\bigsqcup\limits_{i=0}^{m}\textup{PRep}_{M}\left(\langle \pi^{m-i}\rangle,d-i\right)
    \end{align}
    such that the fiber of an arbitrary element in the $i$-th term of the set on the right hand side has cardinality $q^{i\cdot\textup{rk}M}$.
    \end{itemize}
\end{lemma}
\begin{proof}
    We prove $(a)$ for case 1. Let $x\in\langle\pi^{m}\rangle$ be a generator of the $\mathcal{O}_F$-lattice $\langle\pi^{m}\rangle$ such that $q(x)=\pi^{m}$. Let $\phi\in\textup{Rep}_{M,\langle\pi^{m}\rangle}(\of/\pi^{d})$. Let $i$ be the largest integer such that $\phi(\overline{x})\in\pi^{i}M/\pi^d M$. Then we must have $0\leq i\leq [\frac{m}{2}]$ because $\nu_\pi(q(x))=m$. Define $\widetilde{\phi}:\langle\pi^{m-2i}\rangle/\pi^{d-i}\langle\pi^{m-2i}\rangle\rightarrow M/\pi^{d-i}M$ to be $\widetilde{\phi}(\overline{\pi^{-i}x})=\pi^{-i}\phi(\overline{x})$. Since we only know that $q\left(\phi(\overline{x})\right)\equiv q(x)\,\textup{mod}\,\pi^{d}$, there exists an element $t\in\of/\pi^{i}$ such that
    \begin{equation*}
        q\left(\pi^{-i}\phi(\overline{x})\right)\equiv\pi^{m-2i}+\pi^{d-2i}t\equiv \pi^{m-2i}\left(1+\pi^{d-m}t\right)\,\textup{mod}\,\,\pi^{d-i}.
    \end{equation*}
    Hence $\widetilde{\phi}\in\textup{PRep}_M\left(\langle \pi^{m-2i}\rangle[1+\pi^{d-m}t],d-i\right)$.
    \par
    When $d$ is large enough, the lattice $\langle \pi^{m-2i}\rangle[1+\pi^{d-m}t]$ is isometric to $ \langle\pi^{m-2i}\rangle$, therefore
    \begin{equation*}
        \bigsqcup\limits_{t\in\of/(\pi^{i})}\textup{PRep}_M\left(\langle \pi^{m-2i}\rangle[1+\pi^{d-m}t],d-i\right)\simeq\bigsqcup\limits_{t\in\of/(\pi^{i})}\textup{PRep}_M\left(\langle \pi^{m-2i}\rangle,d-i\right).
    \end{equation*}
    \par
    For $(b)$, take an element $x\in\textup{Rep}^0_M(\langle\pi^{m}\rangle,d)$, i.e., $x\in M/\pi^d$ and $(x,x)\equiv\pi^m$ mod $\pi^d$. Then there exists an integer $i\geq0$ such that
    \begin{equation*}
        x=\varpi^i\cdot x_i,\,\,x_i\in M/\varpi^{2d-i}\textup{ with }\overline{x_i}\neq0.
    \end{equation*}
    Then $(x_i,x_i)\equiv\pi^{m-i}$ mod $\pi^{d-i}$. The morphism in $(b)$ is given by sending $x$ to the image of $x_i$ in $M/\varpi^{2d-2i}=M/\pi^{d-i}$. Conversely, given an element $\overline{x}_i$ in the $i$-th term of the right hand side of (\ref{decom-ra}), take an arbitrary lift $x_i\in M/\varpi^{2d-i}$ of $\overline{x}_i$, then every element of the following form:
    \begin{equation*}
        \varpi^ix_i+\varpi^{2d-i}\cdot x,\,\,x\in M/\varpi^i
    \end{equation*}
    maps to $\overline{x}_i$ under the morphism and defines an element of the left hand side of (\ref{decom-ra}). Hence the fiber of $\overline{x}_i$ has cardinality $q^{i\cdot\textup{rk}M}$.
\end{proof}
Let $i\geq0$ be an integer, $d$ be a sufficiently large integer. For simplicity, define
\begin{equation*}
    \textup{PRep}_M(i)\coloneqq\begin{cases}
        \textup{PRep}_M\left(\langle \pi^{m-2i}\rangle,d-i\right), &\textup{case 1 or case 2a;}\\
        \textup{PRep}_M\left(\langle \pi^{m-i}\rangle,d-i\right), &\textup{case 2b.}
    \end{cases}
\end{equation*}
For an element $\overline{x}_i\in\textup{PRep}_M(i)$, we have
\begin{equation*}
    \overline{x}_i=\overline{x_1}+\overline{x_2},
\end{equation*}
where $\overline{x_1}\in J/\pi^{d-i}$ and $\overline{x_2}\in I/\pi^{d-i}$. Define
\begin{align*}
    &\textup{PRep}_1(i)\coloneqq\{\overline{x}_i\in\textup{PRep}_M(i):\overline{x_2}\in\varpi I/\pi^{d-i}I\},\\
    &\textup{PRep}_2(i)\coloneqq\{\overline{x}_i\in\textup{PRep}_M(i):\overline{x_2}\notin\varpi I/\pi^{d-i}I\}.
\end{align*}
Then $\textup{PRep}_M(i)=\textup{PRep}_1(i)\bigsqcup\textup{PRep}_2(i)$.
\begin{lemma}\label{prep-size-}
    Let $i\geq0$ be an integer, $d$ be a sufficiently large integer. Then
    \begin{align}
    &\#\textup{PRep}_1(i)=\begin{cases}
            q^{m_0(d-i-1)+1}\cdot\#\textup{PRep}_{H_{m_1}^{\varepsilon_1}}\left(\langle \pi^{m-2i-1}\rangle,d-i\right), &\textup{case 1;}\\
            q^{2m_0(d-i-1)+1}\cdot\#\textup{PRep}_{I_{m_1}}\left(\langle \pi^{m-2i-1}\rangle,d-i\right), &\textup{case 2a$^-$;}\\
            q^{2m_0(2d-2i-1)}\cdot\#\textup{PRep}_{I_{m_1}^\varepsilon}\left(\langle \pi^{m-i}\rangle,d-i\right), &\textup{case 2b.}
        \end{cases}\label{prep-1}\\
    &\#\textup{PRep}_2(i)=\begin{cases}
        q^{m_1(d-i)}\cdot\#\textup{PRep}_{H_{m_0}^{\varepsilon_0}}(\langle \pi^{m-2i}\rangle,d-i), &\textup{case 1;}\\
        q^{2m_1(d-i)}\cdot\#\textup{PRep}_{I_{m_0}}(\langle \pi^{m-2i}\rangle,d-i), &\textup{case 2a$^-$;}\\
        q^{2m_1(d-i)}\cdot\#\textup{PRep}_{H_{m_0}}(\langle \pi^{m-i}\rangle,d-i), &\textup{case 2b.}
    \end{cases}\label{prep-2}
\end{align}
\end{lemma}
\begin{proof}
    Let $\overline{x}_i\in\textup{PRep}_1(i)$ be an element, we have
    \begin{equation*}
        \overline{x}_i=\overline{x_1}+\overline{\varpi x_2^{\prime}}\in M/\pi^{d-i}M,
    \end{equation*}
    where $\overline{x_1}\in J/\pi^{d-i}$ and $\overline{x_1}\notin \varpi J/\pi^{d-i}$, and $\overline{x_2^{\prime}}\in I/\pi^{d-i}\varpi^{-1}$. Therefore we get a map
    \begin{equation*}
        \textup{pr}_2:\textup{PRep}_1(i)\rightarrow I/\pi^{d-i}\varpi^{-1},\,\,\,\,\overline{x}_i\mapsto \overline{x_2^{\prime}}.
    \end{equation*}
    Conversely, given an element $\overline{x_2^{\prime}}\in I/\pi^{d-i}\varpi^{-1}$, the inverse image of $\overline{x_2^{\prime}}$ under the map $\textup{pr}_2$ in case 2 is:
    \begin{align}\label{pre-image-2}
        \textup{pr}_2^{-1}\left(\overline{x_2^{\prime}}\right)=\{\overline{x_1}\in J/\pi^{d-i}:&(\overline{x_1},\overline{x_1})+(\overline{\varpi x_2^{\prime}},\overline{\varpi x_2^{\prime}})\equiv (\overline{x}_i,\overline{x}_i)\,\,\textup{mod}\,\,\pi^{d-i}\\
        &\textup{and}\,\,\overline{x_1}\notin \varpi J/\pi^{d-i}\}.\notag
    \end{align}
    In case 1, the description of the set $\textup{pr}_2^{-1}\left(\overline{x_2^{\prime}}\right)$ is obtained by replacing $(\overline{\cdot},\overline{\cdot})$ by $q(\overline{\cdot})$ in (\ref{pre-image-2}).
    
    For an element $\overline{x_1}\in\textup{pr}_2^{-1}(\overline{x_2^{\prime}})$, in case 1 or case 2a$^-$, we have 
    \begin{equation*}
        \begin{cases}
            \pi q_{J[\pi^{-1}]}(\overline{x_1})+\pi^{2}q(\overline{x_2^{\prime}})\equiv\pi^{m-2i}\,\,\textup{mod}\,\,\pi^{d-i}, &\textup{case 1;}\\
            \pi (\overline{x_1},\overline{x_1})_{J[\pi^{-1}]}+\pi^{2}(\overline{x_2^{\prime}},\overline{x_2^{\prime}})\equiv\pi^{m-2i}\,\,\textup{mod}\,\,\pi^{d-i}, &\textup{case 2.} 
        \end{cases}
    \end{equation*}
    where $J[\pi^{-1}]$ means we are multiplying the form on $J$ by $\pi^{-1}$, i.e.,
    \begin{equation}\label{J-shift-pi}
        J[\pi^{-1}]\simeq\begin{cases}
            H_{m_1}^{\varepsilon_1}, &\textup{case 1;}\\
            I_{m_1}, &\textup{case 2a.}
        \end{cases}
    \end{equation}
    In case 2b, $$(\overline{x_1},\overline{x_1})+\pi(\overline{x_2^{\prime}},\overline{x_2^{\prime}})\equiv\pi^{m-i}\,\,\textup{mod}\,\,\pi^{d-i}.$$ Hence
    \begin{equation*}
        \begin{cases}
            q_{J[\pi^{-1}]}(\overline{x_1})\equiv-\pi q(\overline{x_2^{\prime}})+\pi^{m-2i-1}\,\,\textup{mod}\,\,\pi^{d-i-1}, &\textup{case 1;}\\
            (\overline{x_1},\overline{x_1})_{J[\pi^{-1}]}\equiv-\pi(\overline{x_2^{\prime}},\overline{x_2^{\prime}})+\pi^{m-2i-1}\,\,\textup{mod}\,\,\pi^{d-i-1}, &\textup{case 2a$^-$;}\\
            (\overline{x_1},\overline{x_1})\equiv-\pi(\overline{x_2^{\prime}},\overline{x_2^{\prime}})+\pi^{m-i}\,\,\textup{mod}\,\,\pi^{d-i}, &\textup{case 2b.}
        \end{cases}
    \end{equation*}
    Therefore there exists an element $a\in\mathcal{O}_F/\pi$ such that
    \begin{equation*}
        \begin{cases}
            q_{J[\pi^{-1}]}(\overline{x_1})\equiv-\pi q(\overline{x_2^{\prime}})+\pi^{m-2i-1}+\pi^{d-i-1}a\,\textup{mod}\,\,\pi^{d-i}, &\textup{case 1;}\\
            (\overline{x_1},\overline{x_1})_{J[\pi^{-1}]}\equiv-\pi(\overline{x_2^{\prime}},\overline{x_2^{\prime}})+\pi^{m-2i-1}+\pi^{d-i-1}a\,\textup{mod}\,\,\pi^{d-i}, &\textup{case 2a$^{-}$.}
        \end{cases}
    \end{equation*}
    then we get the following decomposition,
    \begin{align}
&\textup{pr}_2^{-1}(\overline{x_2^{\prime}}) \\
&=
\begin{cases}
\begin{aligned}
& \bigsqcup\limits_{a\in\of/\pi}\{\overline{x_1}\in J[\pi^{-1}]/\pi^{d-i}:\,\,q_{J[\pi^{-1}]}(\overline{x_1})\equiv-\pi q(\overline{x_2^{\prime}})+\pi^{m-2i-1}+\pi^{d-i-1}a\,\textup{mod}\,\,\pi^{d-i},\\
&\quad
\,\,\,\,\,\,\,\,\,\,\,\,\,\,\,\,\,\,\,\,\,\,\,\,\,\,\,\,\,\,\,\,\,\,\,\,\,\,\,\,\,\,\,\,\,\,\,\,\,\,\,\,\,\,\,\,\,\,\,\,\,\,\,\,\,\,\,\,\,\,\,\textup{and}\,\,\overline{x_1}\notin \pi J[\pi^{-1}]/\pi^{d-i}\}.
 \,\,\,\,\,\,\,\,\,\,\, \,\,\,\,\,\,\,\,\,\,\, \,\,\,\,\,\,\,\,\,\,\, \,\,\,\,\,\,\,\,\,\,\, \,\,\,\,\,\,\,\,\,\,\,\,\,\,\textup{case 1;}
\end{aligned}\\\\
\begin{aligned}
& \bigsqcup\limits_{a\in\of/\pi}\{\overline{x_1}\in J[\pi^{-1}]/\pi^{d-i}:\,\,(\overline{x_1},\overline{x_1})_{J[\pi^{-1}]}\equiv-\pi(\overline{x_2^{\prime}},\overline{x_2^{\prime}})+\pi^{m-2i-1}+\pi^{d-i-1}a\,\textup{mod}\,\,\pi^{d-i},\\
&\quad\,\,\,\,\,\,\,\,\,\,\,\,\,\,\,\,\,\,\,\,\,\,\,\,\,\,\,\,\,\,\,\,\,\,\,\,\,\,\,\,\,\,\,\,\,\,\,\,\,\,\,\,\,\,\,\,\,\,\,\,\,\,\,\,\,\,\,\,\,\,\,
\textup{and}\,\,\overline{x_1}\notin \pi J[\pi^{-1}]/\pi^{d-i}\}.
\,\,\,\,\,\,\,\,\,\,\, \,\,\,\,\,\,\,\,\,\,\, \,\,\,\,\,\,\,\,\,\,\, \,\,\,\,\,\,\,\,\,\,\, \,\,\,\,\,\,\,\,\,\,\,\,\,\,\textup{case 2a$^{-}$;}
\end{aligned}\\\\
\begin{aligned}
& \{\overline{x_1}\in J[\pi^{-1}]/\pi^{d-i}:\,\,(\overline{x_1},\overline{x_1})_{J[\pi^{-1}]}\equiv-\pi(\overline{x_2^{\prime}},\overline{x_2^{\prime}})+\pi^{m-i}\,\textup{mod}\,\,\pi^{d-i},\\
&\quad\,\,\,\,\,\,\,\,\,\,\,\,\,\,\,\,\,\,\,\,\,\,\,\,\,\,\,\,\,\,\,\,\,\,\,\,\,\,\,\,\,\,\,\,\,\,\,\,\,\,\,\,\,\,\,\,\,\,\,\,\,\,\,\,\,\,\,\,\,\,\,
\textup{and}\,\,\overline{x_1}\notin \varpi J[\pi^{-1}]/\pi^{d-i}\}.
\,\,\,\,\,\,\,\,\,\,\, \,\,\,\,\,\,\,\,\,\,\, \,\,\,\,\,\,\,\,\,\,\, \,\,\,\,\,\,\,\,\,\,\, \,\,\,\,\,\,\,\,\,\,\,\,\,\, \textup{case 2b.}
\end{aligned}\\\\
\end{cases}\notag
\end{align}
Denote by $L_a$ the $a$-th term on the right hand side of case 1 and 2a$^-$. 
    
    Notice that when $d\gg0$,
    \begin{equation*}
        \begin{cases}
            -\pi q(\overline{x_2^{\prime}})+\pi^{m-2i-1}+\pi^{d-i-1}a\equiv\pi^{m-2i-1}\,\,\textup{mod}\,\,\pi, &\textup{case 1;}\\
            -\pi(\overline{x_2^{\prime}},\overline{x_2^{\prime}})+\pi^{m-2i-1}+\pi^{d-i-1}a\equiv \pi^{m-2i-1}\,\,\textup{mod}\,\,\pi, &\textup{case 2a$^-$;}\\
            -\pi(\overline{x_2^{\prime}},\overline{x_2^{\prime}})+\pi^{m-i}\equiv\pi^{m-i}\,\,\textup{mod}\,\,\pi, &\textup{case 2b.}
        \end{cases}
    \end{equation*}
    By the formulae (\ref{pden-1}), (\ref{pri-her-a})--(\ref{pri-her-b2}) and the definition of primitive local density, the primitive local density of a rank 1 quadratic lattice into a self dual lattice only depends on the mod $\pi$ reduction of the rank 1 lattice, we get
    \begin{align}\label{set1}
        \#L_a=\#\textup{PRep}_{J[\pi^{-1}]}(\langle \pi^{m-2i-1}\rangle,d-i),
    \end{align}
    Therefore we have
    \begin{equation}\label{prx2}
        \#\textup{pr}_2^{-1}(\overline{x_2^{\prime}})=\begin{cases}
            q\cdot\#\textup{PRep}_{J[\pi^{-1}]}(\langle \pi^{m-2i-1}\rangle,d-i), &\textup{case 1 or case 2a$^-$;}\\
            \#\textup{PRep}_{J}(\langle\pi^{m-i}\rangle,d-i), &\textup{case 2b.}
        \end{cases}      
    \end{equation}
    Since $\#\textup{PRep}_1(i)=\#I/\pi^{d-i}\varpi^{-1}\cdot \#\textup{pr}_2^{-1}(\overline{x_2^{\prime}})$, we get the final formula (\ref{prep-1}) by combining (\ref{J-shift-pi}) and (\ref{prx2}).
    \par
    Now we compute $\#\textup{PRep}_2(i)$. The idea is similar to the previous computations. Let $\overline{x(i)}\in\textup{PRep}_2\left(i\right)$. Then
    \begin{equation*}
        \overline{x(i)}=\overline{x_1}+\overline{x_2}\in M/\pi^{d-i}M,
    \end{equation*}
    where $\overline{x_1}\in J/\pi^{d-i}$, $\overline{x_2}\in I/\pi^{d-i}$ and $\overline{x_2}\notin \varpi I/\pi^{d-i}$. Therefore we get a map
    \begin{equation*}
        \textup{pr}_1:\textup{PRep}_2(i)\rightarrow J/\pi^{d-i},\,\,\,\,\overline{x(i)}\mapsto \overline{x_1}.
    \end{equation*}
    Conversely, given an element $\overline{x_1}\in J/\pi^{d-i}$, the inverse image of $\overline{x_1}$ under the map $\textup{pr}_1$ in case 2 is
    \begin{align}\label{pre-image-1}
        \textup{pr}_1^{-1}(\overline{x_1})=\{\overline{x_2}\in I/\pi^{d-i}:\,\,&(\overline{x_2},\overline{x_2})\equiv (\overline{x(i)},\overline{x(i)})- (\overline{x_1},\overline{x_1})\,\textup{mod}\,\,\pi^{d-i},\\
        &\textup{and}\,\,\overline{x_2}\notin \varpi I/\pi^{d-i}\}.\notag
    \end{align}
    Similarly, the description of the set $\textup{pr}_1^{-1}\left(\overline{x_1}\right)$ in case 1 is obtained by replacing $(\overline{\cdot},\overline{\cdot})$ by $q(\overline{\cdot})$ in (\ref{pre-image-1}).
    
    Notice that in case 1 (resp. case 2a$^-$), $q(\overline{x(i)})- q(\overline{x_1})\equiv q(\overline{x(i)})\equiv \pi^{m-2i}\,\,\textup{mod}\,\,\pi$ (resp. $(\overline{x(i)},\overline{x(i)})- (\overline{x_1},\overline{x_1})\equiv (\overline{x(i)},\overline{x(i)})\equiv \pi^{m-2i}\,\,\textup{mod}\,\,\pi$. By the formula (\ref{pden-1}) and (\ref{pri-her-a}), the primitive local density only depends on the mod $\pi$ reduction of the rank $1$ lattice, we get
    \begin{equation}\label{p1x1-1}
        \#\textup{pr}_1^{-1}(\overline{x_1})=\#\textup{PRep}_{I}\left(\langle \pi^{m-2i}\rangle,d-i\right).
    \end{equation}
    In case 2b, the primitive local density doesn't depend on the mod $\pi$ reduction of the rank $1$ lattice by (\ref{pri-her-b1}) and (\ref{pri-her-b2}), hence
    \begin{equation}\label{p1x1-2}
        \#\textup{pr}_1^{-1}(\overline{x_1})=\#\textup{PRep}_{I}\left(\langle \pi^{m-i}\rangle,d-i\right).
    \end{equation}
    Since $\#\textup{PRep}_2(i)=\#J/\pi^{d-i}\cdot \#\textup{pr}_1^{-1}(\overline{x_1})$, we get the final formula (\ref{prep-2}) by combining (\ref{p1x1-1}) and (\ref{p1x1-2}).
\end{proof}

\subsubsection{The case 2a$^+$}
The case 2a$^+$ is more complicated than the previous cases. Recall that we fix an isomorphism $E\simeq F\times F$ and let $\pi_1=(\pi,1)$, $\pi_2=(1,\pi)$. A Hermitian lattice $M$ of rank $l$ can be identified as $\mathcal{O}_F^l\times\mathcal{O}_F^l$ with the following pairing
\begin{align*}
    \left(\left(\Vec{x},\Vec{y}\right),\left(\Vec{x}^\prime,\Vec{y}^\prime\right)\right)= \left(\Vec{x}^\prime S{^{t}\Vec{y}},\Vec{x}S{^{t}\Vec{y}^\prime}\right),\quad\Vec{x},\Vec{x}^\prime,\Vec{y},\Vec{y}^\prime\in\mathcal{O}_F^l,
\end{align*}
for some non-degenerate matrix $S$. For example, if $M=I_{m_1}[\pi]\obot I_{m_0}$, we take $S$ to be the following matrix
\begin{equation*}
    S=\begin{pmatrix}
        \pi\boldsymbol{1}_{m_1} & \boldsymbol{0}\\
        \boldsymbol{0} &\boldsymbol{1}_{m_0}
    \end{pmatrix}.
\end{equation*}
For an element $\left(\Vec{x},\Vec{y}\right)\in M$ where $\Vec{x}=(x_1,\cdots,x_l)$ and $\Vec{y}=(y_1,\cdots,y_l)$, define
\begin{equation*}
    a=\min\limits_{1\leq i\leq l}\{\nu_\pi(x_i)\}, b=\min\limits_{1\leq i\leq l}\{\nu_\pi(y_i)\},
\end{equation*}
then we say the type of the element is $(a,b)$, and we denote the subset of $M$ consisting of elements of type $(a,b)$ by $M^{(a,b)}$. For element $\overline{x}$ in $M/\pi^d$, define the type of $\overline{x}$ as the type of a lifting $x\in M$ of $\overline{x}$ if all the liftings of $\overline{x}$ have the same type. The subset $\left(M/\pi^d\right)^{(a,b)}\subset M/\pi^d$ consists of all elements of type $(a,b)$.

For integers $a,b\geq0$, define
\begin{equation*}
    \textup{Rep}_M^{(a,b)}(\langle\pi^m\rangle,d)\coloneqq\left(M/\pi^d\right)^{(a,b)}\cap\textup{Rep}_{M}(\langle\pi^m\rangle,d).
\end{equation*}
For integers $a,b\geq0$ and $a+b\leq m$, the set $\textup{Rep}_M^{(a,b)}$ can be decomposed as
\begin{align}\label{decom-1-split}
    \textup{Rep}_M^{(a,b)}(\langle\pi^m\rangle,d)&\xrightarrow{\sim}\bigsqcup\limits_{t\in\mathcal{O}_F/\pi^{\min\{a,b\}}}\begin{cases}
        \textup{Rep}_M^{(a-b,0)}\left(\langle\pi^{m-2b}\rangle,d-b\right), &\textup{$a\geq b$;}\\
        \textup{Rep}_M^{(0,b-a)}\left(\langle\pi^{m-2a}\rangle,d-a\right), &\textup{$a< b$.}
    \end{cases}\\
    (\Vec{x},\Vec{y})&\mapsto[t=\pi^{-d}(\Vec{x}S{^{t}\Vec{y}}-\pi^m)\mod{\pi^{\min{(a,b)}}}, (1,1+\pi^{d-m}t)^{-1}\pi^{-\min\{a,b\}}\cdot(\Vec{x},\Vec{y})].\notag
\end{align}
For integers $k\geq0$, there is a surjective map from $\textup{Rep}_M^{(k,0)}\left(\langle\pi^{m}\rangle,d\right)$ (resp. $\textup{Rep}_M^{(0,k)}\left(\langle\pi^{m}\rangle,d\right)$) to $\textup{Rep}_M^{(0,0)}\left(\langle\pi^{m-k}\rangle,d-k\right)$ by sending $(\Vec{x},\Vec{y})$ to $\pi_1^{-k}\cdot(\Vec{x},\Vec{y})$ (resp. $\pi_2^{-k}\cdot(\Vec{x},\Vec{y})$). Composing with (\ref{decom-1-split}), we get a surjective map
\begin{align}\label{decom-2-split}
    \textup{Rep}_M^{(a,b)}(\langle\pi^m\rangle,d)\longrightarrow\bigsqcup\limits_{t\in\mathcal{O}_F/\pi^{\min\{a,b\}}}\textup{Rep}_M^{(0,0)}(\langle\pi^{m-(a+b)}\rangle,d-\max\{a,b\}),
\end{align}
the fiber of this map has size $q^{\textup{rk}M\cdot\vert a-b\vert}$.

For simple vertex lattice $M=J\obot I$ of rank $l$, we study the set $\textup{Rep}_M^{(0,0)}(\langle\pi^m\rangle,d)$ for $m\geq2$. For an element $(\Vec{x},\Vec{y})\in M/\pi^d$, we can write it as $(\Vec{x},\Vec{y})=(\Vec{x}_{J},\Vec{y}_{J})+(\Vec{x}_{I},\Vec{y}_{I})$. The set $\textup{Rep}_M^{(0,0)}(\langle\pi^m\rangle,d)$ has the following decomposition
\begin{align*}
    \textup{Rep}_M^{(0,0)}(\langle\pi^m\rangle,d)=\textup{Rep}_{00}(d)\sqcup\textup{Rep}_{01}(d)\sqcup\textup{Rep}_{10}(d)\sqcup\textup{Rep}_{11}(d),
\end{align*}
where 
\begin{align*}
    \textup{Rep}_{00}(d)&=\{(\Vec{x},\Vec{y}):\overline{\Vec{x}_{I}}=\overline{\Vec{y}_{I}}=0\}\cap\textup{Rep}_M^{(0,0)}(\langle\pi^m\rangle,d),\\
    \textup{Rep}_{01}(d)&=\{(\Vec{x},\Vec{y}):\overline{\Vec{x}_{I}}=0,\overline{\Vec{y}_{I}}\neq0\}\cap\textup{Rep}_M^{(0,0)}(\langle\pi^m\rangle,d),\\
    \textup{Rep}_{10}(d)&=\{(\Vec{x},\Vec{y}):\overline{\Vec{x}_{I}}\neq0,\overline{\Vec{y}_{I}}=0\}\cap\textup{Rep}_M^{(0,0)}(\langle\pi^m\rangle,d),\\
    \textup{Rep}_{11}(d)&=\{(\Vec{x},\Vec{y}):\overline{\Vec{x}_{I}}\neq0,\overline{\Vec{y}_{I}}\neq0\}\cap\textup{Rep}_M^{(0,0)}(\langle\pi^m\rangle,d).
\end{align*}
\begin{lemma}
For sufficiently large integer $d$,
\begin{align*}
    \#\textup{Rep}_{00}(d)&=q^{1+2(d-1)\textup{rk}I}\cdot\#\textup{Rep}^{(0,0)}_{J[\pi^{-1}]}(\langle\pi^{m-1}\rangle,d),\\ \#\textup{Rep}_{11}(d)&=q^{2d\textup{rk}J}\cdot\#\textup{Rep}^{(0,0)}_{I}(\langle\pi^{m}\rangle,d),\\
    \#\textup{Rep}_{01}(d)=\#\textup{Rep}_{10}(d)&=q^{(2l-1)d+1-\textup{rk}I}(1-q^{-\textup{rk}I})(1-q^{-\textup{rk}I}).
\end{align*}
\end{lemma}
\begin{proof}
    The size of the sets $\textup{Rep}_{00}(d)$ and $\textup{Rep}_{11}(d)$ can be computed the same way as Lemma \ref{prep-size-}, so we omit it.

    Now we consider the set $\textup{Rep}_{10}(d)$. For an element $(\Vec{x},\Vec{y})=(\Vec{x}_{J},\Vec{y}_{J})+(\Vec{x}_{I},\Vec{y}_{I})\in\textup{Rep}_{10}(d)$, the vector $\overline{\Vec{y}_J}\neq0$. Moreover,
    \begin{equation}\label{x-ij}
        \pi\Vec{x}_J\cdot\Vec{y}_J+\Vec{x}_I\cdot\Vec{y}_I \equiv\pi^{m}\,\,\textup{mod}\,\,\pi^d.
    \end{equation}
    Since $\overline{\Vec{y}_I}=0$, there are $q^{(d-1)\textup{rk}I}$ possible choices. There are $q^{d\textup{rk}I}(1-q^{-\textup{rk}I})$ choices of $\Vec{x}_I$, and $q^{d\textup{rk}J}(1-q^{-\textup{rk}J})$ choices of $\Vec{y}_J$. Since $\overline{\Vec{y}_J}\neq0$, there are $q^{1+d(\textup{rk}J-1)}$ possible choices for $\Vec{x}_I$ by (\ref{x-ij}). Therefore,
    \begin{equation*}
        \#\textup{Rep}_{10}(d)=q^{(2l-1)d+1-\textup{rk}I}(1-q^{-\textup{rk}I})(1-q^{-\textup{rk}J}).
    \end{equation*}
    By the symmetry of $\Vec{x}$ and $\Vec{y}$, it's easy to see that the sets $\textup{Rep}_{01}(d)$ and $\textup{Rep}_{10}(d)$ have the same size.
\end{proof}

\begin{lemma}\label{orbit-split}
    Let $(\Vec{x},\Vec{y})\in M$ be an element such that $\Vec{x}S{{^t}\Vec{y}}=\pi^{m}$ and its reduction modulo $\pi^d$ lies in the set $\textup{Rep}_{10}(d)$ (resp. $\textup{Rep}_{01}(d)$). There is an element $g\in \textup{G}(M)$ such that $(\Vec{x},\Vec{y})\cdot g$ takes the following form
    \begin{equation}\label{g-x-y}
        (\Vec{x},\Vec{y})\cdot g=\left(\pi^{m-1}\Vec{e}_1+\Vec{e}_{\textup{rk}J+1},\Vec{e}_1\right)\,\,(\textup{resp. }(\Vec{x},\Vec{y})\cdot g=\left(\Vec{e}_1,\pi^{m-1}\Vec{e}_1+\Vec{e}_{\textup{rk}J+1}\right)).
    \end{equation}
    Moreover,
    \begin{align}\label{perp-x-y}
        \left((\Vec{x},\Vec{y})^{\perp}\cap M,(\Vec{x},\Vec{y})^{\perp}\cap M^\vee\right)\simeq P_{3,+}(m)\,\,(\textup{resp.} \left((\Vec{x},\Vec{y})^{\perp}\cap M,(\Vec{x},\Vec{y})^{\perp}\cap M^\vee\right)\simeq P_{3,-}(m)).
    \end{align}
\end{lemma}
\begin{proof}
    We only give the detailed proof for the set $\textup{Rep}_{10}(d)$, the proof for the other set $\textup{Rep}_{01}(d)$ is similar. The unitary group of $\textup{G}(M)$ is isomorphic to the following subgroup of $\textup{GL}_l(\mathcal{O}_F)$,
    \begin{equation}\label{g-l-split}
        \left\{\begin{pmatrix}
            A & \pi B\\
            C & D
        \end{pmatrix}: A\in\textup{M}_{m_1\times m_1}(\mathcal{O}_F), D\in\textup{M}_{m_0\times m_0}(\mathcal{O}_F)\right\}\cap\textup{GL}_l(\mathcal{O}_F).
    \end{equation}
    an element $g\in\textup{G}(M)\subset\textup{GL}_l(F)$ acts in the following way
    \begin{equation*}
        (\Vec{x},\Vec{y})\cdot g=\left(\Vec{x}\cdot g,\Vec{y}\cdot\left(\begin{smallmatrix}
            \pi\boldsymbol{1}_{m_1} & \\
            & \boldsymbol{1}_{m_0}
        \end{smallmatrix}\right){^{t}g^{-1}}\left(\begin{smallmatrix}
            \pi^{-1}\boldsymbol{1}_{m_1} & \\
            & \boldsymbol{1}_{m_0}
        \end{smallmatrix}\right)\right).
    \end{equation*}
    Since $\overline{\Vec{y}_I}=0$, there exists an element $g\in\textup{G}(M)$ such that $\Vec{y}\cdot S {^t}g^{-1} S^{-1}=\Vec{e}_1$. Then by $\Vec{x}S{{^t}\Vec{y}}=\pi^{m}$,
    \begin{equation*}
        (\Vec{x},\Vec{y})\cdot g=\left((\pi^{m-1},x_2,\cdots,x_l),\Vec{e}_1\right).
    \end{equation*}
    Since $\overline{\Vec{x}_I}\neq0$, we can find some element $h\in \mathrm{G}(M)$ of the form $\left(\begin{smallmatrix}
       \boldsymbol{1}_{m_1} & 0\\
       0 & D
    \end{smallmatrix}\right)$ such that 
    \begin{equation*}
        (\Vec{x},\Vec{y})\cdot gh=\left((\pi^{m-1},x_2,\cdots,x_{m_1},1,0,\cdots,0),\Vec{e}_1\right).
    \end{equation*}
    Consider the following element
    \begin{equation*}
        g'=\begin{pmatrix}
\boldsymbol{1}_{m_1} & \boldsymbol{0}_{m_1\times 1} & \boldsymbol{0}_{m_1\times (m_0-1)}\\
(0,-x_2,\ldots,-x_{m_1}) & 1 & \boldsymbol{0}_{1\times (m_0-1)}\\
\boldsymbol{0}_{(m_0-1)\times m_1} & \boldsymbol{0}_{(m_0-1)\times 1} & \boldsymbol{1}_{m_0-1}
\end{pmatrix}.
    \end{equation*}
It's easy to verify that $g'\in\mathrm{G}(M)$ and $(\Vec{x},\Vec{y})\cdot ghg'=\left((\pi^{m-1},0,\cdots,0,1,0,\cdots,0),\Vec{e}_1\right)$ is of the form \eqref{g-x-y}.
The formula (\ref{perp-x-y}) follows from direct computation.
\end{proof}

\subsection{A restriction map}
Let $i\geq0$ be an integer, $d$ be a sufficiently large integer. Let $T\in N_n(F)$ be a matrix. For integers $0\leq r\leq n$ define 
\begin{align*}
    \res: \rrep_M\left(\begin{pmatrix}
    \pi^{m} &\\
    & T
\end{pmatrix},d\right)&\longrightarrow\rep_M^0(\langle\pi^{m}\rangle,d)\\
\boldsymbol{x}=(x_0,x_1,\cdots,x_n)&\longmapsto\res(\boldsymbol{x})= x_0.
\end{align*}
Recall that we defined a map 
\begin{equation}\label{d-map}
    \textup{d}:\rep_M^0(\langle\pi^{m}\rangle,d)\rightarrow\begin{cases}
        \bigsqcup\limits_{i=0}^{[m/2]}\bigsqcup\limits_{t\in\mathcal{O}_F/\pi^{i}}\textup{PRep}_1(i)\sqcup\textup{PRep}_2(i), &\textup{case 1 and 2a$^-$;}\\
        \bigsqcup\limits_{i=0}^{m}\textup{PRep}_1(i)\sqcup\textup{PRep}_2(i), &\textup{case 2b;}\\
        \bigsqcup\limits_{\substack{a,b\geq0\\a+b\leq m}}\bigsqcup\limits_{t\in\mathcal{O}_F/\pi^{\min\{a,b\}}}\textup{Rep}_M^{(0,0)}(\langle\pi^{m-(a+b)}\rangle,d-\max\{a,b\}), &\textup{case 2a$^+$.}
    \end{cases}
\end{equation}

Define the following composite map $r$:  \begin{align}\label{eq: r}
r\coloneqq\textup{d}\circ\textup{res}.
\end{align}
In case 1 or case 2a$^-$, the map $\textup{d}$ is a bijection. In case 2b, the fiber of an element in the $i$-th term of the target set has cardinality $q^{i\cdot\textup{rk}M}$. In case 2a$^+$, the fiber of an element in the $(a,b)$-th term of the target set has cardinality $q^{\vert a-b\vert\cdot\textup{rk}M}$. 
\begin{lemma} \label{size-res-inverse}
    Let $d$ be a sufficiently large integer. For an element $\overline{x}\in\rep_M^0(\langle\pi^{m}\rangle,d)$, define $\overline{\theta}=\mathrm{d}(\overline{x})$.
    \begin{itemize}
        \item [(i).] Let $i\geq0$ be an integer such that $i\leq [m/2]$ in case 1 and 2a$^-$, $i\leq m$ in case 2b.
        \begin{itemize}
        \item [(a)]If $\overline{\theta}\in\textup{PRep}_1(i)$, we have
        \begin{equation*}
            \#\mathrm{res}^{-1}(\overline{x})=\begin{cases}
                \#\rep^{r}_{P_1(m-2i)}(T,d)\cdot q^{n(i+1)}, &\textup{case 1;}\\
                 \#\rep^{r}_{P_1(m-2i)}(T,d)\cdot q^{2n(i+1)}, &\textup{case 2a$^{-}$;}\\
                 \#\rep^{r}_{P_1(m-i)}(T,d)\cdot q^{n(i+1)+r}, &\textup{case 2b.}\\
            \end{cases}
        \end{equation*}
        \item [(b)]If $\overline{\theta}\in\textup{PRep}_2(i)$, we have
        \begin{equation*}
            \#\mathrm{res}^{-1}(\overline{x})=\begin{cases}
                \#\rep^{r}_{P_2(m-2i)}(T,d)\cdot q^{in+r}, &\textup{case 1;}\\
                \#\rep^{r}_{P_2(m-2i)}(T,d)\cdot q^{2in+2r}, &\textup{case 2a$^{-}$;}\\
                \#\rep^{r}_{P_2(m-i)}(T,d)\cdot q^{in+2r}, &\textup{case 2b.}
            \end{cases}
        \end{equation*}
        \end{itemize} 
    \item [(ii).] Let $a,b\geq0$ be two integers such that $a+b\leq m$. If $\overline{\theta}\in\textup{Rep}_M^{(0,0)}(\langle\pi^{m-(a+b)}\rangle,d-\max\{a,b\})$, we have
        \begin{equation*}
            \#\mathrm{res}^{-1}(\overline{x})=\begin{cases}
                \#\rep^{r}_{P_1(m-(a+b))}(T,d)\cdot q^{n(a+b+2)}, &\textup{$\overline{\theta}\in\textup{Rep}_{00}$;}\\
                \#\rep^{r}_{P_2(m-(a+b))}(T,d)\cdot q^{n(a+b)+2r}, &\textup{$\overline{\theta}\in\textup{Rep}_{11}$;}\\
                \#\rep^{r}_{P_{3,+}(m-(a+b))}(T,d)\cdot q^{n(a+b+1)+r}, &\textup{$\overline{\theta}\in\textup{Rep}_{10}$;}\\
                \#\rep^{r}_{P_{3,-}(m-(a+b))}(T,d)\cdot q^{n(a+b+1)+r}, &\textup{$\overline{\theta}\in\textup{Rep}_{01}$.}
            \end{cases}
        \end{equation*}
    \end{itemize}
\end{lemma}
\begin{proof}
     We only give the detailed proof when $m_0,m_1\geq3$, the other cases where $m_0\leq 2$ or $m_1\leq 2$ can be proved by exactly the same strategy. Let $j\in\{1,2\}$ be an element.
    \par
    If $\overline{\theta}=\mathrm{d}(\overline{x})\in\textup{PRep}_j(i)$, we can find an element $\theta\in M$ lifting a unit multiple of $\varpi^{-i}\overline{x}$ with $q(\theta)=\pi^{m-2i}$ in case 1, $(\theta,\theta)=\pi^{m-2i}$ in case 2a, and $(\theta,\theta)=\pi^{m-i}$ in case 2b. 
    
    We first consider all the cases except 2a$^+$. In case 1 and 2a$^-$
    \begin{align*}
        \mathrm{res}^{-1}(\overline{x})=\{\boldsymbol{x}=(\overline{x_1},\cdots,\overline{x_n})\in (M/\pi^{d}M)^{n-r}\times(M^{\vee}/\pi^{d+1}M^{\vee})^{r}:&\,\,q(\boldsymbol{x})\equiv T\,\,\textup{mod}\,\,\pi^{d}N_n(\mathcal{O}_F)^\ast,\\&\,\,(\overline{\pi^{i}\theta},\overline{x_k})\equiv 0\,\,\textup{mod}\,\,\pi^{d}\}.
    \end{align*}
    In case 2b, the last condition is $(\overline{\varpi^{i}\theta},\overline{x_k})\equiv 0$ mod $u^{-1}\pi^{d}$.

    By Lemma \ref{orbit-vertex}, it's easy to verify that 
    \begin{align*}
        \textup{$P_j(m-2i)$ (case 1 and 2a$^-$) or $P_j(m-i)$ (case 2b)}\simeq (\{l\in M:(l,\theta)=0\},\{l\in M^\vee:(l,\theta)=0\}).
    \end{align*}
    
    Write the pair $P_j(m-2i)$ in case 1 and 2a$^-$, or $P_j(m-i)$ in case 2b as $(M_{j,i}, M_{j,i}')$.
    Here we remark that there are some situations in which the above relation is not true (e.g. when $m_0=2$ or $m_1=2$), but in those situations the corresponding element $\overline{\theta}$ do not exist when $d$ is large enough, so those terms do not contribute to the final result. 
    
    For simplicity, we use $M_{j}$ to denote $M_{j,i}$ in the following paragraphs. There are exact sequences,
    \begin{align}
        &0\longrightarrow M_j\obot\langle\theta\rangle\stackrel{i_j}\longrightarrow M\longrightarrow Q_j\longrightarrow 0,\label{exact-sequence-1}\\
        &0\longrightarrow M_j^{\prime}\obot\langle\theta\rangle\stackrel{i_j^{\prime}}\longrightarrow M^{\vee}\longrightarrow Q_j^{\prime}\longrightarrow 0.\label{exact-sequence-2}
    \end{align}
    The quotients $Q_j$ and $Q_j^{\prime}$ are finite group since $M_j\obot\langle\theta\rangle$ (resp. $M_j^{\prime}\obot\langle\theta\rangle$) and $M$ (resp. $M^{\vee}$) have the same rank. Moreover, by Remark \ref{volume-L},
    \begin{align}\label{quotient}
        \#Q_j=\begin{cases}
            q^{m-2i+j-2+\nu_F(2)}, &\textup{case 1;}\\
            q^{2m-4i+2j-4}, &\textup{case 2a$^-$;}\\
            q^{2m-2i+(j-1)\nu_E(u)}, &\textup{case 2b;}
        \end{cases}\,\,\textup{and}\,\,\#Q_j^\prime=\begin{cases}
            q^{m-2i+\nu_F(2)}, &\textup{case 1;}\\
            q^{2m-4i}, &\textup{case 2a$^-$;}\\
            q^{2m-2i+\nu_E(u)}, &\textup{case 2b.}
        \end{cases}
    \end{align}
    Notice that $\nu_E(u)=1$ if the residue characteristic is odd. If the residue characteristic is $2$, we only need the formula for $j=2$ by our restriction on simple vertex lattice in $\S$\ref{ssec: vertex lattice}.
    
    Tensoring (\ref{exact-sequence-1}) and \eqref{exact-sequence-2} by $\of/\pi^{d}$ and $\of/\pi^{d+1}$ respectively for a sufficiently large integer $d$, we get
    \begin{align*}
        0\longrightarrow K_j\longrightarrow M_j/\pi^{d}M_j\obot\langle\theta\rangle/\pi^{d}\langle\theta\rangle&\stackrel{\overline{i_j}}\longrightarrow M/\pi^{d}M\longrightarrow Q_j\longrightarrow 0,\\
        0\longrightarrow K_j^{\prime}\longrightarrow M_j^{\prime}/\pi^{d+1}M_j^{\prime}\obot\langle\theta\rangle/\pi^{d+1}\langle\theta\rangle&\stackrel{\overline{i_j}^{\prime}}\longrightarrow M^{\vee}/\pi^{d+1}M^{\vee}\longrightarrow Q_j^{\prime}\longrightarrow 0,
    \end{align*}
    where $\# K_j=\# Q_j$ and $\# K_j^{\prime}=\# Q_j^{\prime}$. Define $I_j^{r}=\left(\overline{i_j}\right)^{n-r}\times\left(\overline{i_j}^{\prime}\right)^{r}$.
    \par
    Claim: When $d$ is large enough, the map $(I_j^{r})^{-1}(\mathrm{res}^{-1}(\overline{x}))\rightarrow \mathrm{res}^{-1}(\overline{x})$ is surjective.
    \par
    \textit{Proof of the claim}: Let $\boldsymbol{x}=(\overline{x_1},\cdots,\overline{x_n})\in \mathrm{res}^{-1}(\overline{x})$. Let $x_1,\cdots,x_{n-r}\in M$ and $x_{n-r+1},\cdots,x_n\in M^{\vee}$ be lifts of the elements $\overline{x_1},\cdots,\overline{x_n}$. Then for all integers $1\leq i\leq n$,
    \begin{equation*}
        x_i=\frac{(\theta, x_i)}{(\theta,\theta)}\cdot\theta+x_i^{\prime},
    \end{equation*}
    where $(x_i^{\prime},\theta)=0$. When $d$ is large enough, the element $\frac{(\theta,x_i)}{(\theta,\theta)}\in\mathcal{O}$. Therefore $x_i^{\prime}\in M_j$ for $1\leq i\leq n-r$ and $x_i^{\prime}\in M_j^{\prime}$ for $n-r+1\leq i\leq n$. Hence
    \begin{equation*}
        (\overline{x_1},\cdots,\overline{x_n})=\left(\overline{\frac{(\theta,x_1)}{(\theta,\theta)}\cdot\theta},\cdots, \overline{\frac{(\theta,x_n)}{(\theta,\theta)}\cdot\theta}\right)+\left(\overline{x_1^{\prime}},\cdots,\overline{x_n^{\prime}}\right)\in\textup{Im}(I_j^{r}).
    \end{equation*}$\hfill\blacksquare$\par
    Then when $d$ is large enough,
    \begin{align*}
        (I_j^{r})^{-1}&(\mathrm{res}^{-1}(\overline{x}))\simeq\\\{&\boldsymbol{x}^{\prime}=(\overline{x_1^{\prime}},\cdots,\overline{x_n^{\prime}})\in\left(M_j/\pi^{d}\right)^{n-r}\times\left(M_j^{\prime}/\pi^{d+1}\right)^{r},(\overline{a_1},\cdots,\overline{a_n})\in(\mathcal{O}/\pi^{d})^{n-r}\times(\mathcal{O}/\pi^{d+1})^{r}:\\
        &\overline{a_k}\in\varpi^{n(i)}/\pi^{d}\,\,\textup{for}\,1\leq k\leq n-r\,\,\textup{and}\,\
        \overline{a_k}\in\varpi^{n(i)}/\pi^{d+1}\,\,\textup{for}\,n-r+1\leq k\leq n,\\&q(\boldsymbol{x}^{\prime})\equiv T\,\,\textup{mod}\,\,\pi^{d}N_n(\mathcal{O}_F)^\ast\},
    \end{align*}
    where the integer $n(i)$ is given by
    \begin{equation*}
        n(i)=\begin{cases}
            d-m+i-\nu_F(2), &\textup{case 1;}\\
            d-m+i, &\textup{case 2a$^-$;}\\
            2d-2m+i-\nu_E(u), &\textup{case 2b.}
        \end{cases}
    \end{equation*}
    Therefore $(I_j^{r})^{-1}(\mathrm{res}^{-1}(\overline{x}))\simeq\rrep_{M_j,M_j^{\prime}}(T,d)\times(\varpi^{n(i)}/\pi^{d})^{n-r}\times(\varpi^{n(i)}/\pi^{d+1})^{r}$. Hence
    \begin{equation}\label{fiber-cardinality}
        \#\mathrm{res}^{-1}(\overline{x})=\frac{\#(I_j^{r})^{-1}(\mathrm{res}^{-1}(\overline{x}))}{(\# K_j)^{n-r}\cdot(\# K_j^{\prime})^{r}}=\#\rrep_{M_j,M_j^{\prime}}(T,d)\cdot\begin{cases}
            q^{(i+2-j)n+(j-1)r}, &\textup{case 1;}\\
            q^{2(i+2-j)n+2(j-1)r}, &\textup{case 2a$^-$;}\\
            q^{(i+2-j)n+jr}, &\textup{case 2b.}
        \end{cases} 
    \end{equation}
    \par
    Now we consider the case 2a$^+$,
    by Lemma \ref{orbit-vertex} and Lemma \ref{orbit-split}, we have
    \begin{equation}
        P_{j,\pm}(m-(a+b))\simeq(\{l\in M:(l,\theta)=0\}, \{l\in M^\vee:(l,\theta)=0\}),\quad j=1,2,3,
    \end{equation}
    where for $j\neq3$, the $\pm$ symbol can be ignored. Then the same strategy applies without difficulty.
\end{proof}
\noindent\textit{Proof of Theorem \ref{diff-loc-density}}. We first give the proof for $0\leq r\leq n$. Let $d$ be a sufficiently large integer, denote by $S$ the set on the right hand side of (\ref{d-map}).
By the definition of the map $r$ as in \eqref{eq: r},
\begin{align}
&\#\rrep_M\left(\begin{pmatrix}
        \pi^{m} & \\
         &T\end{pmatrix},d\right)=\sum\limits_{\overline{\theta}\in S}\#r^{-1}(\overline{\theta}) \\
&=
\begin{cases}
\begin{aligned}
& \sum\limits_{i=0}^{[m/2]}q^{i}\cdot\left(\#\textup{PRep}_1(i)\cdot\#\mathrm{res}^{-1}(\overline{x}_{1,i})+\#\textup{PRep}_2(i)\cdot\#\mathrm{res}^{-1}(\overline{x}_{2,i})\right), &\textup{case 1 or 2a$^-$},
\end{aligned}\\\\
\begin{aligned}
& \sum\limits_{i=0}^{m}q^{i\cdot\textup{rk}M}\cdot\left(\#\textup{PRep}_1(i)\cdot\#\mathrm{res}^{-1}(\overline{x}_{1,i})+\#\textup{PRep}_2(i)\cdot\#\mathrm{res}^{-1}(\overline{x}_{2,i})\right), &\textup{case 2b},
\end{aligned}\\\\
\begin{aligned}
& \sum\limits_{\substack{a,b\geq0\\a+b\leq m}}q^{\vert a-b\vert\cdot\textup{rk}M+\min\{a,b\}}\big(\#\textup{Rep}_{00}\cdot\# \mathrm{res}^{-1}(\overline{x}_{00})+\#\textup{Rep}_{11}\cdot\# \mathrm{res}^{-1}(\overline{x}_{11})\\
&\quad\quad\quad\quad\quad\quad\quad\quad\quad\quad+\#\textup{Rep}_{10}\cdot\# \mathrm{res}^{-1}(\overline{x}_{10})+ \#\textup{Rep}_{01}\cdot\# \mathrm{res}^{-1}(\overline{x}_{01})\big),
& \textup{case 2a$^{+}$}.
\end{aligned}
\end{cases}\notag
\end{align}
where $\mathrm{d}(\overline{x}_{1,i})\in\textup{PRep}_1(i)$, $\mathrm{d}(\overline{x}_{2,i})\in\textup{PRep}_2(i)$ and $\mathrm{d}(\overline{x}_{st})\in\textup{Rep}_{st}$. Then (\ref{diff-formula-local-density}), (\ref{diff-formula-local-density-her-un}), (\ref{diff-formula-local-density-her-ra}) and (\ref{diff-formula-local-density-her-sp}) follow from Lemma \ref{size-res-inverse}. We give more details for the proof of case 1: By the definitions of $P_1$ and $P_2$,
\begin{align*}
    &\Den^{r}\left(M,\begin{pmatrix}
        \pi^{m} &\\
         & T
    \end{pmatrix}\right)\\&=\sum\limits_{i=0}^{[m/2]}q^{n+1-m_0}\cdot q^{i(n+2-m_1-m_0)}\cdot\Pden(H_{m_1}^{\varepsilon_1},\langle \pi^{m-2i-1}\rangle)\cdot\Den^{r}(P_1(m-2i),T)\\
    &\,\,\,\,\,\,\,\,\,\,\,\,\,\,\,\,\,\,\,\,+q^{r}\cdot q^{i(n+2-m_1-m_0)}\cdot\Pden(H_{m_0}^{\varepsilon_0},\langle \pi^{m-2i}\rangle)\cdot\Den^{r}(P_2(m-2i),T).
\end{align*}
Therefore
\begin{align*}
        &\Den^{r}\left(M,\begin{pmatrix}
            \pi^{m} & \\
             & T
        \end{pmatrix}\right)-q^{n+2-m_1-m_0}\cdot\Den^{r}\left(M,\begin{pmatrix}
            \pi^{m-2} & \\
             & T
        \end{pmatrix}\right)\\
        =&\,q^{n+1-m_0}\cdot\Pden\left(H_{m_1}^{\varepsilon_1},\langle\pi^{m-1}\rangle\right)\cdot\Den^{r}\left(P_1(m),T\right)\\&+q^{r}\cdot\Pden\left(H_{m_0}^{\varepsilon_0},\langle\pi^{m}\rangle\right)\cdot\Den^{r}\left(P_2(m),T\right),
\end{align*}
which is (\ref{diff-formula-local-density}).
\par
Now we consider the case $r=n+1$. Let $\tilde{M}=M^{\vee}[\pi]$, then
\begin{equation*}
    \tilde{M}\simeq\begin{cases}
        H_{m_0}^{\varepsilon_0}[\pi]\obot H_{m_1}^{\varepsilon_1}, &\textup{case 1;}\\
        I_{m_0}[\pi]\obot I_{m_1}, &\textup{case 2a;}\\
        H_{m_0}[\pi]\obot I_{m_1}^\varepsilon, &\textup{case 2b.}
    \end{cases}
\end{equation*}
Notice that it is still a simple vertex lattice in case 1 and 2a. By Lemma \ref{extreme case},
\begin{equation}\label{example-extreme}
    \Den^{n+1}\left(M,\begin{pmatrix}
        \pi^{m} &\\
        & T
    \end{pmatrix}\right)=\den\left(\tilde{M},M[\pi]\obot\langle\pi^{m+1}\rangle\right)\cdot\begin{cases}
        q^{(n+1)(m_1+m_0-1-n/2)}, &\textup{case 1;}\\
        q^{(n+1)(2m_1+2m_0-n-1)}, &\textup{case 2a;}\\
        q^{(n+1)(2m_1+4m_0-n-1)}, &\textup{case 2b.}
    \end{cases}
\end{equation}
where $M$ is an $\mathcal{O}$-lattice of rank $n$ whose inner product matrix under a basis is given by $T$. 

For case $1$, let $r=0$ in (\ref{diff-formula-local-density}),
\begin{align}
    &\den\left(\tilde{M},M[\pi]\obot\langle\pi^{m+1}\rangle\right)-q^{n+2-m_1-m_0}\den\left(\tilde{M},M[\pi]\obot\langle\pi^{m-1}\rangle\right)\label{ref-hz}\\
    &=q^{n+1-m_1}\Pden(H_{m_0}^{\varepsilon_0},\langle\pi^{m}\rangle)\cdot\den(\tilde{M}_2,M[\pi])+\Pden(H_{m_1}^{\varepsilon_1},\langle\pi^{m+1}\rangle)\cdot\den(\tilde{M}_1,M[\pi]),\notag
\end{align}
where $\tilde{M}_1=H_{m_0}^{\varepsilon_0}[\pi]\obot H_{m_1-2}^{\varepsilon_1}\obot\langle-\pi^{m+1}\rangle$ and $\tilde{M}_2=H_{m_0-2}^{\varepsilon_0}[\pi]\obot H_{m_1}^{\varepsilon_1}\obot\langle-\pi^{m+1}\rangle$, therefore $\tilde{M}_1[\pi^{-1}]$ is isometric to the second lattice in the pair $P_1(m+2)$ and $\tilde{M}_2[\pi^{-1}]$ is isometric to the second lattice in the pair $P_2(m)$ by \eqref{L-100p} and \eqref{L-200p}. Then (\ref{diff-formula-local-density}) follows from Lemma \ref{extreme case}, (\ref{example-extreme}) and (\ref{ref-hz}). The cases 2a$^+$ and 2a$^-$ are proved by similar ideas.

For case 2b, the following formula can be proved easily,
\begin{align}
    &\den\left(\tilde{M},M[\pi]\obot\langle\pi^{m+1}\rangle\right)-q^{n+1-m_1-2m_0}\den\left(\tilde{M},M[\pi]\obot\langle\pi^{m}\rangle\right)\label{diff-den-her-ra}\\
    &=q^{2n+1-m_1}\Pden(H_{m_0},\langle\pi^{m}\rangle)\cdot\den(\tilde{M}_2,M[\pi])+q^n\Pden(I_{m_1}^\varepsilon,\langle\pi^{m+1}\rangle)\cdot\den(\tilde{M}_1,M[\pi]),\notag
\end{align}
where $\tilde{M}_1=I_{m_1-2}^\varepsilon\obot H_{m_0}[\pi]\obot\langle-\pi^{m+1}\rangle$ and $\tilde{M}_2=I_{m_1}^\varepsilon\obot H_{m_0-1}[\pi]\obot\langle-\pi^{m+1}\rangle$, therefore $\tilde{M}_1[\pi^{-1}]$ is isometric to the second lattice in the pair $P_1(m+1)$ and $\tilde{M}_2[\pi^{-1}]$ is isometric to the second lattice in the pair $P_2(m)$ by \eqref{L-100p} and \eqref{L-200p}. Then (\ref{diff-formula-local-density-her-ra}) follows from Lemma \ref{extreme case}, (\ref{example-extreme}) and (\ref{diff-den-her-ra}).$\hfill\square$
\begin{corollary}\label{limit-naive}
    Let $m_0, m_1\geq0$ be two integers. Let $\varepsilon,\varepsilon_0,\varepsilon_1\in\{\pm\}$. Let $M$ be a simple vertex lattice as in (\ref{decom-J-I}) and (\ref{decom-J-I-her}). Define
    \begin{equation}\label{lower-rk-induct}
        M^{\circ}=\begin{cases}
            H_{m_1-2}^{\varepsilon_1}[\pi]\obot H_{m_0}^{\varepsilon_0}, &\textup{case 1;}\\
            I_{m_1-2}[\pi]\obot I_{m_0}, &\textup{case 2a;}\\
            I_{m_1-2}^\varepsilon\obot H_{m_0}, &\textup{case 2b.}
        \end{cases}\,\,\,\,\,M^{\bullet}=\begin{cases}
            H_{m_1}^{\varepsilon_1}[\pi]\obot H_{m_0-2}^{\varepsilon_0}, &\textup{case 1;}\\
            I_{m_1}[\pi]\obot I_{m_0-2}, &\textup{case 2a;}\\
            I_{m_1}^\varepsilon\obot H_{m_0-1}, &\textup{case 2b.}
        \end{cases}
    \end{equation}
    In case 2a$^+$, define $M^{\times}=I_{m_1-1}[\pi]\obot I_{m_0-1}$.
    
    Let $T\in N_n(F)$ be a matrix. When $m_0$ is large enough, we have the following identity for integers $0\leq r\leq n+1$, 
    \begin{itemize}
        \item [(1).] In case 1, 
        \begin{align}\label{limit-formula-1}
&(1-q^{n+2-m_1-m_0})\cdot\lim\limits_{m\rightarrow\infty}\Den^{r}\left(M,\begin{pmatrix}
            \pi^{m} & \\
             & T
        \end{pmatrix}\right) \\
&=
\begin{cases}
\begin{aligned}
& q^{r+n+1-m_0}\cdot\Pden(H_{m_1}^{\varepsilon_1},\langle\pi\rangle)\cdot\Den^{r}(M^{\circ},T) \\
&\quad
+ q^{2r}\cdot\Pden(H_{m_0}^{\varepsilon_0},\langle\pi\rangle)\cdot\Den^{r}(M^{\bullet},T),
& \textup{if}\,\,0\leq r\leq n,
\end{aligned}\\\\
\begin{aligned}
& q^{n+m_1+m_0-1}\cdot\Pden(H_{m_1}^{\varepsilon_1},\langle\pi\rangle)\cdot\Den^{n}(M^{\circ},T)\\
&\quad
+ q^{2n+m_0}\cdot\Pden(H_{m_0}^{\varepsilon_0},\langle\pi\rangle)\cdot\Den^{n}(M^{\bullet},T),
& \textup{if}\,\,r=n+1.
\end{aligned}
\end{cases}\notag
\end{align}
        \item [(2).] In case 2a$^-$, 
        \begin{align}\label{limit-formula-her-un}
&(1-q^{2n+2-2m_1-2m_0})\cdot\lim\limits_{m\rightarrow\infty}\Den^{r}\left(M,\begin{pmatrix}
            \pi^{m} & \\
             & T
        \end{pmatrix}\right) \\
&=
\begin{cases}
\begin{aligned}
& q^{2r+2n-2m_0+1}\cdot\Pden(I_{m_1},\langle\pi\rangle)\cdot\Den^{r}(M^{\circ},T) \\
&\quad
+ q^{4r}\cdot\Pden(I_{m_0},\langle\pi\rangle)\cdot\Den^{r}(M^{\bullet},T),
& \textup{if}\,\,0\leq r\leq n,
\end{aligned}\\\\
\begin{aligned}
& q^{2n+2m_1+2m_0-1}\cdot\Pden(I_{m_1},\langle\pi\rangle)\cdot\Den^{n}(M^{\circ},T)\\
&\quad
+ q^{4n+2m_0}\cdot\Pden(I_{m_0},\langle\pi\rangle)\cdot\Den^{n}(M^{\bullet},T),
& \textup{if}\,\,r=n+1.
\end{aligned}
\end{cases}\notag
\end{align}
    In case 2a$^+$,
    \begin{align}
&(1-q^{n+1-m_1-m_0})^2\cdot\lim\limits_{m\rightarrow\infty}\Den^{r}\left(M,\begin{pmatrix}
            \pi^{m} & \\
             & T
        \end{pmatrix}\right) \\
&=
\begin{cases}
\begin{aligned}
& q^{2r+2n-2m_0+1}\Pden(I_{m_1},\langle\pi\rangle)\cdot\Den^{r}(M^{\circ},T) \\
&\quad
+ 2q^{3r+n+1-m_0}\cdot(1-q^{-m_1})(1-q^{-m_0})\cdot\Den^{r}(M^{\times},T),\\
&\quad
+ q^{4r}\cdot\Pden(I_{m_0},\langle\pi\rangle)\cdot\Den^{r}(M^{\bullet},T),
& \textup{if}\,\,0\leq r\leq n,
\end{aligned}\\\\
\begin{aligned}
& q^{2n+2m_1+2m_0-1}\Pden(I_{m_1},\langle\pi\rangle)\cdot\Den^{n}(M^{\circ},T)\\
&\quad
+ 2q^{3n+m_1+2m_0}\cdot(1-q^{-m_1})(1-q^{-m_0})\cdot\Den^{n}(M^{\times},T),\\
&\quad
+ q^{4n+2m_0}\cdot\Pden(I_{m_0},\langle\pi\rangle)\cdot\Den^{n}(M^{\bullet},T),
& \textup{if}\,\,r=n+1.
\end{aligned}
\end{cases}\notag
\end{align}
        \item [(3).] In case 2b, 
        \begin{align}\label{limit-formula-her-ra}
&(1-q^{n+1-m_1-2m_0})\cdot\lim\limits_{m\rightarrow\infty}\Den^{r}\left(M,\begin{pmatrix}
            \pi^{m} & \\
             & T
        \end{pmatrix}\right) \\
&=
\begin{cases}
\begin{aligned}
& q^{3r+n-2m_0}\cdot\Pden(I_{m_1}^\varepsilon,\langle\pi\rangle)\cdot\Den^{r}(M^{\circ},T) \\
&\quad
+ q^{4r}\cdot\Pden(H_{m_0},\langle\pi\rangle)\cdot\Den^{r}(M^{\bullet},T),
& \textup{if}\,\,0\leq r\leq n,
\end{aligned}\\\\
\begin{aligned}
& q^{3n+2m_1+4m_0-1}\cdot\Pden(I_{m_1}^\varepsilon,\langle\pi\rangle)\cdot\Den^{n}(M^{\circ},T)\\
&\quad
+ q^{4n+m_1+4m_0}\cdot\Pden(H_{m_0},\langle\pi\rangle)\cdot\Den^{n}(M^{\bullet},T),
& \textup{if}\,\,r=n+1.
\end{aligned}
\end{cases}\notag
\end{align}
    \end{itemize}    
\end{corollary}
\begin{proof}
    By the same idea as the proof of \cite[Lemma 2.2.4]{zhu2024}, for fixed $d$, the following identity holds for sufficiently large integers $m$ if all the involving weighted local density exist:
    \begin{align*}
        \#\rrep_{P_1(m)}(T,d)=\#\left(\mathcal{O}/\pi\right)^{dn+r}\cdot\#\rrep_{M^{\circ}}(T,d),\,\,\,\,
        \#\rrep_{P_2(m)}(T,d)=\#\left(\mathcal{O}/\pi\right)^{dn+r}\cdot\#\rrep_{M^{\bullet}}(T,d).
    \end{align*}
    Therefore $\lim\limits_{m\rightarrow\infty}\Den^{r}(P_1(m),T)=\#\left(\mathcal{O}/\pi\right)^{r}\cdot\Den^{r}(M^{\circ},T)$ and $\lim\limits_{m\rightarrow\infty}\Den^{r}(P_2(m),T)=\#\left(\mathcal{O}/\pi\right)^{r}\cdot\Den^{r}(M^{\bullet},T)$. Then (\ref{limit-formula-1})--(\ref{limit-formula-her-ra}) follow from (\ref{diff-formula-local-density})--(\ref{diff-formula-local-density-her-sp-2}).

    The case 2a$^+$ is more complicated and deserves more details. For $0\leq r\leq n$, let
    \begin{align*}
        f(m)&=\sum\limits_{t=0}^{m-1}\,c(t)q^{t(n+1-m_1-m_0)+2n+1-2m_0}\cdot\Pden\left(I_{m_1},\langle\pi^{m-t-1}\rangle\right)\cdot\Den^{r}\left(P_1(m-t),T\right)\\
        &+\sum\limits_{t=0}^{m}c(t)q^{2r+t(n+1-m_1-m_0)}\cdot\Pden\left(I_{m_0},\langle\pi^{m-t}\rangle\right)\cdot\Den^{r}\left(P_2(m-t),T\right)\\
        &+\sum\limits_{\substack{0\leq t\leq m\\\ast\in\{\pm\}}}c(t)q^{t(n+1-m_1-m_0)+r+n+1-m_0}\cdot(1-q^{-m_1})(1-q^{-m_0})\cdot\Den^{r}\left(P_{3,\ast}(m-t),T\right)
    \end{align*}
    By (\ref{diff-formula-local-density-her-sp}),
    \begin{equation}\label{com}
        \left(1-q^{2n+2-2m_1-2m_0}\right)\cdot\lim\limits_{m\rightarrow\infty}\Den^{r}\left(M,\begin{pmatrix}
            \pi^{m} & \\
             & T
        \end{pmatrix}\right)=\lim\limits_{m\rightarrow\infty}f(m).
    \end{equation}
    Since $\lim\limits_{m\rightarrow\infty}\Den^{r}(P_{3,\ast}(m),T)=\#\left(\mathcal{O}/\pi\right)^{r}\cdot\Den^{r}(M^{\times},T)$ if the involved local densities exist, we get
    \begin{align}\label{f1}
        \frac{\lim\limits_{m\rightarrow\infty}\left(f(m)-q^{n+1-m_1-m_0}f(m-1)\right)}{1+q^{n+1-m_1-m_0}}=&q^{2r+2n+1-2m_0}\Pden(I_{m_1},\langle\pi\rangle)\cdot\Den_{M^\circ}^r(T)\\
        &+2q^{3r+n+1-m_0}(1-q^{-m_1})(1-q^{-m_0})\cdot\Den_{M^\times}^r(T)\notag\\
        &+q^{4r}\Pden(I_{m_0},\langle\pi\rangle)\cdot\Den_{M^\bullet}^r(T).\notag
    \end{align}
    The final formula follows by combining (\ref{com}) and (\ref{f1}).
\end{proof}
\begin{remark}
    Notice that the lattices $M^\circ$, $M^\bullet$ and $M^\times$ with the prescribed type in (\ref{lower-rk-induct}) can be imaginary. All formulae are still true if we take the corresponding local densities involving imaginary lattices in (\ref{limit-formula-1})--(\ref{limit-formula-her-ra}) to be $0$.
\end{remark}

\subsection{Decomposition formula for degenerate local density}
Fix a simple vertex lattice $M$. Let $n$ be a positive integer and $0\leq r\leq n$ be an integer. By the absolute convergence of the integral (\ref{intertwining-operator}), the following limit exists when the rank of the self-dual part of $M$ is sufficiently large:
\begin{equation}\label{limit-r-weighted}
    \Den^{r}_n(M)\coloneqq\lim\limits_{T\in N_n(F)\rightarrow0}\Den^{r}(M,T).
\end{equation}
Now we introduce some notations and modifications of the quantity $\Den_{n}^{r}(M)$ to make the decomposition formula and relation to the intertwining operators more clear.
\par
For integers $n\in\mathbb{Z}$ and $\varepsilon\in\{\pm\}$, we use $P(n,\varepsilon)$ and $P(n)$ to denote the following quantity
\begin{equation}
    P(n,\varepsilon)=\begin{cases}
        \Pden(H_{n}^{\varepsilon},\langle\pi\rangle), &\textup{case 1 and $n\geq1$;}\\
        \Pden(I_{n}^{\varepsilon},\langle\pi\rangle), &\textup{case 2b and $n\geq1$;}\\
        0, &\textup{otherwise.}
    \end{cases}\,\,\,\,\,P(n)=\begin{cases}
        \Pden(I_{n},\langle\pi\rangle), &\textup{case 2a and $n\geq1$;}\\
        \Pden(H_{n},\langle\pi\rangle), &\textup{case 2b and $n\geq1$;}\\
        0, &\textup{otherwise.}
    \end{cases}
\end{equation}
\par
Let $M$ be the vertex lattice in (\ref{decom-J-I}) or (\ref{decom-J-I-her}). Let $n\geq1$ be an integer and $0\leq r\leq n$ be another integer. Define
\begin{equation}\label{modify-beta}
    \beta_{n}^{r}(M)\coloneqq\Den_{n}^{r}(M)\cdot\begin{cases}
        q^{-rm_0}, &\textup{case 1;}\\
        q^{-2rm_0}, &\textup{case 2a;}\\
        q^{-r(m_1+4m_0)}, &\textup{case 2b.}
    \end{cases}
\end{equation}
We also define $\beta_0^0(L)=1$ for all simple vertex lattices $L$. Moreover, we extend the definition of $\beta_n^r$ to imaginary lattices by taking the number to be $0$.
\begin{lemma}\label{limit-decomposition}
    Let $M$ be a simple vertex lattice in (\ref{decom-J-I}) or (\ref{decom-J-I-her}). Define $M^{\circ}$, $M^{\bullet}$ and $M^\times$ as in (\ref{lower-rk-induct}). Let $n$ be a positive integer and $0\leq r\leq n$ be an integer. Then the following identities hold when $m_0$ is sufficiently large:
    \begin{itemize}
        \item [(1).] In case 1,
        \begin{align}\label{beta-decom}
        &(1-q^{n+1-m_1-m_0})\cdot\beta_n^{r}(M)\\
        &=\begin{cases}
            q^{r+n-m_0}\cdot P(m_1,\varepsilon_1)\cdot\beta_{n-1}^{r}(M^{\circ})+P(m_0,\varepsilon_0)\cdot\beta^{r}_{n-1}(M^{\bullet}), &\textup{if $r < n$;}\\
            q^{n+m_1-2}\cdot P(m_1,\varepsilon_1)\cdot\beta_{n-1}^{n-1}(M^{\circ})+P(m_0,\varepsilon_0)\cdot\beta^{n-1}_{n-1}(M^{\bullet}), &\textup{if $r= n$.}
        \end{cases}\notag
    \end{align}
    \item[(2).] In case 2a$^-$, 
    \begin{align}\label{beta-decom-her-un}
        &(1-q^{2n-2m_1-2m_0})\cdot\beta_n^{r}(M)\\
        &=\begin{cases}
            q^{2r+2n-2m_0-1}\cdot P(m_1)\cdot\beta_{n-1}^{r}(M^{\circ})+P(m_0)\cdot\beta^{r}_{n-1}(M^{\bullet}), &\textup{if $r < n$;}\\
            q^{2n+2m_1-3}\cdot P(m_1)\cdot\beta_{n-1}^{n-1}(M^{\circ})+P(m_0)\cdot\beta^{n-1}_{n-1}(M^{\bullet}), &\textup{if $r= n$.}
        \end{cases}\notag
    \end{align}
    In case 2a$^+$,
    \begin{align}\label{beta-decom-her-sp}
&(1-q^{n-m_1-m_0})^2\cdot\beta_n^{r}(M) \\
&=
\begin{cases}
\begin{aligned}
& q^{2r+2n-2m_0-1}\cdot P(m_1)
  \cdot\beta_{n-1}^{r}(M^{\circ}) + P(m_0)\cdot\beta^{r}_{n-1}(M^{\bullet})\\
&\quad
+2q^{r+n-m_0}(1-q^{-m_1})(1-q^{-m_0})\cdot\beta_{n-1}^r(M^\times),
& \textup{if}\,\,r<n,
\end{aligned}\\\\
\begin{aligned}
& q^{2n+2m_1-3}\cdot P(m_1)
  \cdot\beta_{n-1}^{n-1}(M^{\circ}) + P(m_0)\cdot\beta^{n-1}_{n-1}(M^{\bullet})\\
&\quad
+2q^{n+m_1-1}(1-q^{-m_1})(1-q^{-m_0})\cdot\beta_{n-1}^{n-1}(M^\times),
& \textup{if}\,\,r=n.
\end{aligned}
\end{cases}\notag
\end{align}
    \item[(3).] In case 2b, 
    \begin{align}\label{beta-decom-her-ra}
        &(1-q^{n-m_1-2m_0})\cdot\beta_n^{r}(M)\\
        &=\begin{cases}
            q^{r+n-2m_0-1}\cdot P(m_1,\varepsilon)\cdot\beta_{n-1}^{r}(M^{\circ})+P(m_0)\cdot\beta^{r}_{n-1}(M^{\bullet}), &\textup{if $r < n$;}\\
            q^{n+m_1-2}\cdot P(m_1,\varepsilon)\cdot\beta_{n-1}^{n-1}(M^{\circ})+P(m_0)\cdot\beta^{n-1}_{n-1}(M^{\bullet}), &\textup{if $r= n$.}
        \end{cases}\notag
    \end{align}
    \end{itemize}   
\end{lemma}
\begin{proof}
    This follows from Corollary \ref{limit-naive}, the definition (\ref{limit-r-weighted}) and the definition (\ref{modify-beta}).
\end{proof}
Following notations in $\S$\ref{weil-rep}, we have the following modified version of Corollary \ref{intertwining-cal}.
\begin{lemma}\label{inter-beta}
     Let $M\subset V_v$ be a full rank simple vertex lattice as in (\ref{decom-J-I}) and (\ref{decom-J-I-her}). Let $\Phi_v=\lambda(\boldsymbol{1}_{M^{n}})\in I_{n,v}(V_v,s)$. For integers $0\leq r\leq n$ and a sufficiently large integer $k$, we have
    \begin{equation}\label{beta-M}
        \cM_{n,v}\left(k+s_0\right)\Phi_v\left(\eta_{r}^{n}\left(\underline{w}_r^{-1}\right)\right)=\gamma(V_v)^{-n-r}\cdot\beta^{r}_n(M\obot H^k)\cdot\begin{cases}
            q^{-m_1(n+r)/2}\vert2\vert_v^{n(n-1)/4}, &\textup{case 1;}\\
            q^{-m_1(n+r)}, &\textup{case 2a;}\\
            q^{-m_1(n+r)/2}\vert\Delta_{E_v/F_v}\vert_v^{n(n-1)/4}, &\textup{case 2b.}
        \end{cases}
    \end{equation}
\end{lemma}
\begin{proof}
    By Remark \ref{volume-L}, the volume of $M$ is given by
    \begin{equation*}
        \vol(M)=\begin{cases}
            q^{-m_1/2}, &\textup{case 1 or 2b;}\\
            q^{-m_1}, &\textup{case 2a.}\\
        \end{cases}
    \end{equation*}
    Formula (\ref{beta-M}) follows from combining (\ref{alpha-M}) and the definition (\ref{modify-beta}).
\end{proof}

\section{Proof of the main theorem}\label{sec:proof}
\subsection{Simple vertex lattices and isotropic subspaces}\label{ver-iso-corre}
Following the notations of $\S$\ref{coe-fuctioms-summart}, let $V$ be a quadratic or Hermitian space and $M\subset V$ be a simple vertex lattice. The quotient $M^\vee/M$ carries a natural nondegenerate quadratic or Hermitian form in the following way
\begin{equation}\label{redu-pairing}
    \overline{q}(\overline{x})\coloneqq\overline{\pi q(x)}\,\textup{(case 1)},\quad\left(\overline{x},\overline{y}\right)\coloneqq\overline{\pi(x,y)}\,\textup{(case 2)}.
\end{equation}
Let $M=J\obot I$ be the decomposition (\ref{L=J-I}). Except the case 2a$^+$, the quotient $\mathcal{O}/\varpi$ is a field, the dimension of $M^\vee/M$ over this field is given by
\begin{equation*}
    \dim_{\mathcal{O}/\varpi}M^\vee/M=\textup{rank}_{\mathcal{O}}J.
\end{equation*}
In the case 2a$^+$, the quotient $\mathcal{O}/\varpi\simeq\mathbb{F}_q\times\mathbb{F}_q$, and $M^\vee/M\simeq U\times U^\prime$ where $\dim_{\mathbb{F}_q}U=\dim_{\mathbb{F}_q}U^\prime=\textup{rank}_\mathcal{O}J$. The Hermitian form (\ref{redu-pairing}) on $M^\vee/M$ is equivalent to a perfect pairing $\langle\cdot,\cdot\rangle:U\times U^\prime\rightarrow\mathbb{F}_q$ and (\ref{redu-pairing}) is given by
\begin{equation*}
    \left((x_1,y_1),(x_2,y_2)\right)=\left(\langle x_2,y_1\rangle,\langle x_1,y_2\rangle\right),\,\,x_i\in U,y_i\in U^\prime.
\end{equation*}

Define $m(l,M)$ to be the number of $l$-dimensional totally isotropic subspaces of $M^\vee/M$, the number only depends on the $J$-part of the lattice $L$. The explicit formula of $m(l,M)$ is given as follows:
\begin{itemize}
    \item [(1).] Case 1 (\cite[Lemma 3.2.2]{LZ2}) and Case 2b (\cite[Lemma 5.18]{HSY3}), $J\simeq H_{m_1}^{\varepsilon}[\pi]$ (case 1) or $J\simeq I_{m_1}^{\varepsilon}$ (case 2b) for $m_1\geq0$ and $\varepsilon\in\{\pm1\}$,
    \begin{equation}\label{m0l}
    m(l,M)=\begin{cases}
    \frac{\left(q^{m_1/2}-\varepsilon\right)\left(q^{m_1/2-l}+\varepsilon\right)\prod_{i=1}^{l-1}(q^{m_1-2i}-1)}{\prod_{i=1}^{l}(q^{i}-1)}, &\textup{$m_1$ is even;}\\
    \frac{\prod_{i=0}^{l-1}(q^{m_1-1-2i}-1)}{\prod_{i=1}^{l}(q^{i}-1)}, &\textup{$m_1$ is odd.}
    \end{cases}
\end{equation}
\item [(2).] Case 2a$^-$, $J\simeq I_{m_1}[\pi]$, 
\begin{equation}\label{2a-ml}
    m(l,M)=\frac{\prod\limits_{i=0}^{2l-1}(q^{m_1-i}-(-1)^{m_1-i})}{\prod\limits_{i=1}^{l}(q^{2i}-1)}.
\end{equation}
\item[(3).] Case 2a$^+$, $J\simeq I_{m_1}[\pi]$. Due to the lack of references, we provide detailed computations here. A length $l$ isotropic $\mathcal{O}/\pi\simeq\mathbb{F}_q\times\mathbb{F}_q$-submodule $W$ of $M^\vee/M=J^\vee/J\simeq U\times U^\prime$ takes the form
$W\simeq W_1\times W_2$ where $W_1\subset U$, $W_2\subset U^\prime$ and $\dim_{\mathbb{F}_q}W_1+\dim_{\mathbb{F}_q}W_2=l$. The isotropicity implies that $W_1$ and $W_2$ are perpendicular to each other under the perfect pairing $\langle\cdot,\cdot\rangle$. We say the isotropic subspace $W$ is type $(s,t)$ if $\dim_{\mathbb{F}_q}W_1=s$ and $\dim_{\mathbb{F}_q}W_2=t$. Denote by $m\left((s,t),M\right)$ the number of the totally isotropic subspaces of $M^\vee/M$ of type $(s,t)$. Hence
\begin{equation}
    m\left((s,t),M\right)=\binom{m_1}{s}_q\binom{m_1-s}{t}_q,
\end{equation}
where $\binom{\cdot}{\cdot}_q$ is the $q$-binomial number. Therefore 
\begin{equation}
    m\left(l,M\right)=\sum\limits_{s+t=l}m\left((s,t),M\right)=\sum\limits_{s=0}^l\binom{m_1}{s}_q\binom{m_1-s}{l-s}_q=\sum\limits_{s=0}^l\binom{m_1}{l}_q\binom{l}{s}_q=\binom{m_1}{l}_q\sum\limits_{s=0}^l\binom{l}{s}_q.
\end{equation}
\end{itemize}

For another simple vertex lattice $M^\prime\supset M$, the quotient $M^\prime/M$ is a subspace of $M^\vee/M$. By the definition of the pairing on $M^\vee/M$ in (\ref{redu-pairing}) since $M^\prime$ is integral, the subspace $M^\vee/M$ is isotropic. Therefore we get the following map
\begin{align}\label{ver-to-iso}
    \{\textup{Simple vertex lattices}\,\,M^\prime\supset M\}&\rightarrow\{\textup{Isotropic subspaces of}\,\,M^\vee/M\}\\
    M^\prime&\mapsto M^\prime/M\notag
\end{align}

\begin{lemma}\label{ver-l-iso}
    Let $M$ be a simple vertex lattice. The map (\ref{ver-to-iso}) is a bijection. Moreover, simple vertex lattices $M^\prime\supset M$ with $l(M^\prime/M)=l$ correspond to $l$-dimensional isotropic subspaces of $M^\vee/M$.
\end{lemma}
\begin{proof}
    Let $M^\prime\supset M$ be a simple vertex lattice such that $l(M^\prime/M)=l$. The quotient $M^\prime/M$ is an $\mathcal{O}/\varpi$-module of length $l$, which is an $l$-dimensional isotropic subspace of $M^\vee/M$. Notice that the lattice $M^\prime$ is determined by its image $\overline{M^\prime}=M'/M$ in $M^\vee/M$, hence the map (\ref{ver-to-iso}) is injective.
    
    Given an isotropic subspace $W\subset M^\vee/M$ of dimension $l$, we obtain a simple vertex lattice $M^\prime$ containing $M$ with $l(M^\prime/M)=l$ by pulling it back via the reduction map $M^\vee\rightarrow M^\vee/M$. Now we are going to prove that $M'$ is a simple vertex lattice. We only give the detailed proof for case 1. By \cite[Theorem 1.38]{schulzepillot2021lecture}, the isotropic subspace $W$ spanned by $\{\overline{e}_i\}_{i=1}^l$ extends to a hyperbolic subspace of dimension $2l$ spanned by $\{\overline{e}_i,\overline{f}_i\}_{i=1}^l$ inside the nondegenerate quadratic space $M^\vee/M=\pi^{-1}J/J$, with $(\overline{e}_i,\overline{f}_j)=\delta_{ij}$. By \cite[Corollary 5.19]{schulzepillot2021lecture}, this $2l$-dimensional subspace lifts to a lattice isometric to $H_{2l}^{+}$ in the self-dual lattice $(\pi^{-1}J,\pi q_{J})$ spanned by $\{e_i,f_i\}_{i=1}^l$ with $(e_i,f_j)_{\pi q_J}=\delta_{ij}$ and $\pi q_{J}(e_i)=\pi q_{J}(f_j)=0$. Hence $M\simeq\obot_{i=1}^l\langle\pi e_i, f_i\rangle\obot H_{m_1-2l}^{\varepsilon_1}[\pi]\obot H_{m_0}^{\varepsilon_0}$ and
    \begin{equation*}
        M'\simeq\obot_{i=1}^l\langle e_i, \pi f_i\rangle\obot H_{m_1-2l}^{\varepsilon_1}[\pi]\obot H_{m_0}^{\varepsilon_0}\simeq H_{m_1-2l}^{\varepsilon_1}[\pi]\obot H_{m_0+2l}^{\varepsilon_0}.
    \end{equation*}
    Therefore $M'$ is also a simple vertex lattice.
\end{proof}

\subsection{Reformulation of Theorem \ref{local-conj}}\label{reformulation}
In this subsection we give a reformulation of Theorem \ref{local-conj} which is more convenient for the proof. This reformulation is based on the following lemma.
\begin{lemma}\label{iso-section}
    Let $M_1, M_2\subset V$ be two isometric lattices. For all $n\geq1$ and $s\in\mathbb{C}$,
    \begin{equation}
        \Phi_{M_1^n}(\cdot,s)=\Phi_{M_2^n}(\cdot,s).
    \end{equation}
\end{lemma}
\begin{proof}
    Since $M_1$ and $M_2$ are isometric, there exists an element $h\in\textup{O}(V)(F_v)$ (case 1) or $\textup{U}(V)$ (case 2) such that $M_2=h\cdot M_1$, therefore $\omega_v(h)\boldsymbol{1}_{M_1^n}=\boldsymbol{1}_{M_2^n}$. Then for $g\in\textup{G}_n(F_v)$,
    \begin{equation*}
        \left(\omega_v(g)\boldsymbol{1}_{M_2^n}\right)(0)=\left(\omega_v(g)\omega_v(h)\boldsymbol{1}_{M_1^n}\right)(0)=\omega_v(h)\left(\omega_v(g)\boldsymbol{1}_{M_1^n}\right)(0)=\left(\omega_v(g)\boldsymbol{1}_{M_1^n}\right)(0).
    \end{equation*}
    Therefore $\Phi_{M_1^n}(\cdot,s)=\Phi_{M_2^n}(\cdot,s)$ since both are Siegel--Weil sections.
\end{proof}
For a simple vertex lattice $M$, define $m(M)$ to be the largest number $l(M^\prime/M)$ when $M^\prime$ ranges over all the simple vertex lattices containing $M$. Explicitly,
\begin{itemize}
    \item [(1).] Case 1, the lattice $M\simeq H_{m_1}^{\varepsilon_1}[\pi]\obot H_{m_0}^{\varepsilon_0}$,
    \begin{equation*}
        m(M)=\begin{cases}
        \left[\frac{m_1}{2}\right]-1, &\textup{$m_1$ is even and $\varepsilon_1=-1$;}\\
        \left[\frac{m_1}{2}\right], &\textup{otherwise.}
    \end{cases}
    \end{equation*}
    \item [(2a).] Case 2a, the lattice $M\simeq I_{m_1}[\pi]\obot I_{m_0}$,
    \begin{equation*}
        m(M)=\begin{cases}
        m_1, &\textup{case 2a$^+$;}\\
        \left[\frac{m_1}{2}\right], &\textup{case 2a$^-$.}
    \end{cases}
    \end{equation*}
    \item[(2b).] Case 2b, the lattice $M\simeq I_{m_1}^{\varepsilon}\obot H_{m_0}$, 
    \begin{equation*}
        m(M)=\begin{cases}
        \left[\frac{m_1}{2}\right]-1, &\textup{$m_1$ is even and $\varepsilon=-1$;}\\
        \left[\frac{m_1}{2}\right], &\textup{otherwise.}
    \end{cases}
    \end{equation*}
\end{itemize}

By the classification of the $l$-dimensional isotropic subspace in $\S$\ref{ver-iso-corre}, except the case 2a$^+$, all the simple vertex lattices $M^\prime\supset M$ with $l(M^\prime/M)=l$ are isometric to each other under the group $U(M)$, denote one such by $M_l$. For the case 2a$^+$, the orbits of all such lattices under the group $U(M)$ are indexed by $(a,b)$ with $a,b\geq0$ and $a+b=l$, we denote the corresponding lattice by $M_{(a,b)}$. For all such pairs $(a,b)$, the lattice $M_{(a,b)}\simeq I_{m_1-l}[\pi]\obot I_{m_0+l}$, so the associated Siegel--Weil sections are the same by Lemma \ref{iso-section}. Define $M_l=M_{(l,0)}$.

Except the case 2a$^+$, define $c_n^{M}(s,l)=m(l,M)\cdot c_n^M(s,M_l)$. In the case 2a$^+$, define
\begin{equation*}
    c_n^{M}(s,l)=\binom{m_1(M)}{l}_q\cdot\sum\limits_{a=0}^l\binom{l}{a}_q\cdot c_n^M\left(s,M_{(a,l-a)}\right).
\end{equation*}
Formula (\ref{local-conj-identity}) is then equivalent to
\begin{equation}\label{refor-1}
    \left(\mathcal{M}_{n,v}(s)\Phi_{M^n}\right)(g,-s)=\sum\limits_{l=0}^{m(M)}c_n^{M}(s,l)\cdot\Phi_{M_l^n}(g,-s)
\end{equation}
by Lemma \ref{ver-l-iso} and Lemma \ref{iso-section}. 

In the following, denote by $\tilde{c}_n^M(s,l)$ the following modified coefficient function
\begin{align}\label{modi-coeff}
    \tilde{c}_n^M(s,l)&=\gamma(V)^{n}\textup{vol}(M)^{-n}\cdot c_n^{M}(s,l)\cdot\begin{cases}
        \vert2\vert_v^{-n(n-1)/4}, &\textup{case 1;}\\
        \vert\Delta_{E/F}\vert_v^{-n(n-1)/4}, &\textup{case 2.}\end{cases}
\end{align}
By \cite[Théorème IV.1.1.]{Waldspurger}, $c_n^M(s,M')$ is a rational function of $q^{-s}$. In particular, to determine $c_n^M(s,M')$, it suffices to determine the value of  $c_n^M(s,M')$ at $s=k$ for $k\in \mathbb{N}_+$. Then by Lemma \ref{chiv-coset}, Lemma \ref{inter-beta}, formula (\ref{refor-1}) is equivalent to the following identity for sufficiently large integers $k\geq0$ and $0\leq r\leq n$,
\begin{equation}\label{reform-beta}
    \beta_n^r(M\obot H^k)=
        \sum\limits_{l=0}^{m(M)}\tilde{c}_n^M(k+s_0,l)\cdot\begin{cases}
            q^{2lr}, &\textup{case 2a$^-$;}\\
            q^{lr}, &\textup{otherwise.}
        \end{cases} 
\end{equation}

\subsection{The ``nonexistent" base case: $n=0$}\label{basec=0}
Our goal is to prove (\ref{reform-beta}) for all simple vertex lattices $L$ and all $n\geq1$, but it's worth noticing that the definitions of both sides can be extended to $n=0$. For the number $\beta_n^r$, our convention is $\beta_0^0(L)=1$ for all simple vertex lattices. Most importantly, Lemma \ref{limit-decomposition} is still true for $n=1$ with this convention. For $\tilde{c}_n^M(s,l)$ in (\ref{modi-coeff}), it has the following explicit expression
\begin{align}\label{exp-c-tilde}
    \tilde{c}_n^M(s,l)=\begin{cases}
    \binom{m_1(M)}{l}_q\cdot\sum\limits_{a=0}^l\binom{l}{a}_q\cdot c_{M_{(a,l-a)}}\cdot Z_n^M\left(s,M_{(a,l-a)}\right), &\textup{case 2a$^+$;}\\
        m(l,M)\cdot c_{M_l}\cdot Z_n^{M}(s,M_l), &\textup{otherwise.}
    \end{cases}
\end{align}
the number $c_{M_l}$ has nothing to do with $n$, and the functions $Z_n^M(s,M_l)$ and $Z_n^M\left(s,M_{(a,l-a)}\right)$ can also be naturally extended to $n=0$ by our convention in \eqref{eq: product convention}.
\begin{theorem}\label{thecasen=0}
    Let $M$ be a simple vertex lattice. Then
    \begin{equation}\label{basen=011}
        \sum\limits_{l=0}^{m(M)}\tilde{c}_0^M(s,l)=1.
    \end{equation}
\end{theorem}
\begin{proof}
    We only give the proof for the following case: Case 1 and both $m_0(M)$ and $m_1(M)$ are odd. In that case, let $m_1(M)=2t+1$ for integers $t\geq0$. Combining (\ref{even-c}) and explicit formulae for $c_L$ and $m(l,M)$, we are left to prove the following identity for all $s\in\mathbb{C}$:
    \begin{align}\label{oo-1}
        1=\sum\limits_{l=0}^{t}(-1)^{t+l}q^{t^2+l(l-2t)}\cdot\frac{\prod\limits_{i=0}^{l-1}(q^{2t-2i}-1)}{\prod\limits_{i=1}^l(q^i-1)}\cdot\frac{\prod\limits_{i=0}^{t-1}\zeta_q(2s+1-2t+2i)}{\prod\limits_{i=1}^{t-l}\zeta_q(2s-1+2i)\prod\limits_{i=0}^{l-1}\zeta_q(2s-i)}.
    \end{align}
    For simplicity, we replace $q$ by $y$ and $q^{-2s}$ by $x$, then (\ref{oo-1}) reduces to the following identity:
    \begin{equation}\label{combin-id}
        \prod\limits_{i=1}^{t}(1-y^{2i-1}x)=\sum\limits_{l=0}^{t}\frac{\prod\limits_{i=t-l+1}^t(y^{2i}-1)}{\prod\limits_{i=1}^{l}(y^{i}-1)}\cdot\prod\limits_{i=1}^{t-l}(x-y^{2i-1})\cdot\prod\limits_{i=0}^{l-1}(1-y^{i}x).
    \end{equation}

    We will prove (\ref{combin-id}) inductively. For $t=0$, both sides are equal to $1$. Now we assume (\ref{combin-id}) holds for $t$, we will show it also holds for $t+1$. For simplicity, define our basis polynomials:
    \begin{equation*}
        U_k(x) = \prod_{i=1}^k (x - y^{2i-1}),\,\,\,\, V_l(x) = \prod_{i=0}^{l-1} (1 - y^i x),\,\,\,\,C_t(l)=\frac{\prod\limits_{i=t-l+1}^t(y^{2i}-1)}{\prod\limits_{i=1}^{l}(y^{i}-1)}.
    \end{equation*}
    The identity we want to prove simplifies to showing that $S_t(x) = \prod_{i=1}^{t}(1-y^{2i-1}x)$, where:
\[
S_t(x) = \sum_{l=0}^t C_t(l) U_{t-l}(x) V_l(x).
\]

By definition, $S_{t+1}(x) = \sum_{l=0}^{t+1} C_{t+1}(l) U_{t+1-l}(x) V_l(x)$. Letting $C_t(-1)=0$, the following identity is true for $l\geq0$,
\[
C_{t+1}(l) = C_t(l) + y^{2t-2l+2} (1 + y^l) C_t(l-1).
\]
Substitute this into $S_{t+1}(x)$ and split it into two sums:
\[
S_{t+1}(x) = \sum_{l=0}^{t} C_t(l) U_{t+1-l}(x) V_l(x) + \sum_{l=1}^{t+1} y^{2t-2l+2} (1 + y^l) C_t(l-1) U_{t+1-l}(x) V_l(x)
\]

Notice that $U_{t+1-l}(x) = U_{t-l}(x)(x - y^{2t-2l+1})$. For the second sum, shift the index by letting $k = l-1$, and notice that $V_{k+1}(x) = V_k(x)(1 - x y^k)$. Combining both sums under a single index $l$ yields:
\[
S_{t+1}(x) = \sum_{l=0}^t C_t(l) U_{t-l}(x) V_l(x) \underbrace{\left[ (x - y^{2t-2l+1}) + y^{2t-2l} (1 + y^{l+1})(1 - x y^l) \right]}_{B_l(x)}
\]
We want to show that this equals $(1 - x y^{2t+1}) S_t(x)$. Equivalently, we must show that the difference is zero:
\[
\sum_{l=0}^t C_t(l) U_{t-l}(x) V_l(x) \Delta_l(x) = 0
\]
where $\Delta_l(x) = B_l(x) - (1 - x y^{2t+1})=x - y^{2t-2l+1} + y^{2t-2l} - x y^{2t-l} + y^{2t-l+1} - 1$. Notice that we can factor $\Delta_l(x)$ into our basis multipliers:
\[
\Delta_l(x) = (1 - y^l)(x - y^{2t-2l+1}) - (1 - y^{2t-2l})(1 - x y^l)
\]

Substitute this factorization back into the sum:
\[
\sum_{l=0}^t C_t(l) U_{t-l}(x) V_l(x) \left[ (1 - y^l)(x - y^{2t-2l+1}) - (1 - y^{2t-2l})(1 - x y^l) \right]
\]

Using the properties $U_{t-l}(x)(x - y^{2t-2l+1}) = U_{t-l+1}(x)$ and $V_l(x)(1 - x y^l) = V_{l+1}(x)$, the sum splits perfectly into two telescoping parts:
\begin{align*}
    &\sum_{l=1}^t C_t(l) (1 - y^l) U_{t-l+1}(x) V_l(x) - \sum_{l=0}^{t-1} C_t(l) (1 - y^{2t-2l}) U_{t-l}(x) V_{l+1}(x)\\
    =&\sum_{k=0}^{t-1} \left[ C_t(k+1)(1 - y^{k+1}) - C_t(k)(1 - y^{2t-2k}) \right] U_{t-k}(x) V_{k+1}(x)
\end{align*}

Finally, it's easy to check that the bracketed coefficient
\[
C_t(k+1)(1 - y^{k+1}) - C_t(k)(1 - y^{2t-2k}) = 0.
\]

Therefore the sum collapses completely, establishing that $S_{t+1}(x) = (1 - x y^{2t+1}) S_t(x)$, which completes the proof. The proofs for all the other cases are similar, we convert (\ref{basen=011}) to an algebraic identity like (\ref{oo-1}) by explicit formulae (\ref{even-c}), (\ref{odd-c}) and (\ref{uc}), then prove the algebraic identity inductively. For example, in the inert case, that algebraic identity is
    \begin{equation}\label{in-n=0}
    \prod\limits_{i=0}^{t-1}(1-y^{i}x)=\sum\limits_{l=0}^{[t/2]}(-1)^{l}\cdot\frac{\prod\limits_{i=t-2l+1}^t(y^{i}-1)}{\prod\limits_{i=1}^{l}(y^{2i}-1)}\cdot\prod\limits_{i=0}^{t-2l-1}(y^{i}-x)\cdot\prod\limits_{i=0}^{l-1}(1-y^{2i}x^{2}).
\end{equation}
where $y=-q$, $t=m_1(M)$ and $x=(-1)^{\mathrm{rank}M}q^{-2s}$. The idea of the proof is similar to that of (\ref{oo-1}).
\end{proof}

\subsection{Induction relations between coefficients}\label{ssec: inductive relations}
We extend the definition of $\tilde{c}_n^M(s,l)$ in \eqref{modi-coeff} to all $l\in\mathbb{Z}$ by defining $\tilde{c}_n^M(s,l)=0$ for $l\leq -1$ or $l>m(M)$. For imaginary lattices, all these coefficients are zero by our convention in Remark \ref{imaginary}. 

The goal of this section is to establish inductive relations among these coefficient functions. These relations parallel those satisfied by the numbers $\beta_n^r$ in Lemma \ref{limit-decomposition}, and will play a key role in proving Theorem \ref{local-conj}. In what follows, we extend the functions $P(\cdot)$ and $P(\cdot,\varepsilon)$ to complex numbers by replacing $n$ with a complex variable in the explicit formulas \eqref{pden-1}, \eqref{pri-her-a}, \eqref{pri-her-b1}, and \eqref{pri-her-b2}.
\begin{proposition}\label{ind-c-coe}
    Let $M$ be a simple vertex lattice. For $n\geq1$ and $l\in\mathbb{Z}$,
    \begin{itemize}
        \item [(1).] In case 1, $M\simeq H_{m_1}^{\varepsilon_1}[\pi]\obot H_{m_0}^{\varepsilon_0}$,
        \begin{align}\label{co-in-o}
            (1-q^{-2s})\cdot\tilde{c}_n^M(s,l)=&q^{m_1-1-2s}P(m_1,\varepsilon_1)\cdot\tilde{c}_{n-1}^{M^\circ}\left(s-\frac{1}{2},l-1\right)\\
            &+P(2s+n+1-m_1,\varepsilon_0)\cdot\tilde{c}_{n-1}^{M}\left(s-\frac{1}{2},l\right).\notag
        \end{align}
        \item [(2a).] In case 2a, $M\simeq I_{m_1}[\pi]\obot I_{m_0}$. 
        \begin{itemize}
            \item [(2a$^+$).]In case 2a$^+$, let $M^{\star}=I_{m_1-1}[\pi]\obot I_{m_0+1}$,
        \begin{align}\label{co-in-2a+}
            (1-q^{-2s})^2\cdot\tilde{c}_n^M(s,l)=&q^{2m_1-1-4s}P(m_1)\cdot\tilde{c}_{n-1}^{M^\circ}\left(s-\frac{1}{2},l-2\right)\\
            &+2q^{m_1-2s}(1-q^{-m_1})(1-q^{m_1-n-2s})\cdot\tilde{c}_{n-1}^{M^\star}\left(s-\frac{1}{2},l-1\right)\notag\\
            &+P(2s+n-m_1)\cdot\tilde{c}_{n-1}^{M}\left(s-\frac{1}{2},l\right),\notag
        \end{align}
            \item[(2a$^-$).] In case 2a$^-$, 
            \begin{align}\label{co-in-2a-}
            (1-q^{-4s})\cdot\tilde{c}_n^M(s,l)=&q^{2m_1-1-4s}P(m_1)\cdot\tilde{c}_{n-1}^{M^\circ}\left(s-\frac{1}{2},l-1\right)\\
            &+P(2s+n-m_1)\cdot\tilde{c}_{n-1}^{M}\left(s-\frac{1}{2},l\right).\notag
        \end{align}
        \end{itemize}
        \item [(2b).] In case 2b, $M\simeq I_{m_1}^{\varepsilon}\obot H_{m_0}$,
        \begin{align}\label{co-in-2b}
            (1-q^{-2s})\cdot\tilde{c}_n^M(s,l)=&q^{m_1-1-2s}P(m_1,\varepsilon)\cdot\tilde{c}_{n-1}^{M^\circ}\left(s-\frac{1}{2},l-1\right)\\
            &+P\left(s+\frac{n-m_1}{2}\right)\cdot\tilde{c}_{n-1}^{M}\left(s-\frac{1}{2},l\right).\notag
        \end{align}
    \end{itemize}
\end{proposition}
\begin{proof}
    It suffices to consider $0 \leq l \leq m(M )$, since all other terms vanish by the convention
above. We give the detailed proof in the following two cases: (i) Case 1, both $m_0$ and $m_1$ are odd. (ii) Case 2a$^+$.

    For (i), by (\ref{pden-1}), (\ref{co-in-o}) is equivalent to
    \begin{align}\label{co-in-o-2}
            (1-q^{-2s})\cdot\tilde{c}_n^M(s,l)=&q^{-2s}(q^{m_1-1}-1)\cdot\tilde{c}_{n-1}^{M^\circ}\left(s-\frac{1}{2},l-1\right)\\
            &+(1-q^{m_1-n-2s})\cdot\tilde{c}_{n-1}^{M}\left(s-\frac{1}{2},l\right).\notag
        \end{align}
    By (\ref{cl-o}) and (\ref{even-c}), 
    \begin{align*}
        (q^{m_1-1}-1)\cdot\tilde{c}_{n-1}^{M^\circ}\left(s-\frac{1}{2},l-1\right)&=(q^{l}-1)\cdot\tilde{c}_n^M(s,l),\\
        (1-q^{m_1-n-2s})\cdot\tilde{c}_{n-1}^{M}\left(s-\frac{1}{2},l\right)&=(1-q^{l-2s})\cdot\tilde{c}_n^M(s,l).
    \end{align*}
    Formula (\ref{co-in-o-2}) follows from the above two formulae by noticing that $q^{-2s}(q^{l}-1)+(1-q^{l-2s})=1-q^{-2s}$.

    For (ii), by (\ref{pri-her-a}), (\ref{co-in-2a+}) is equivalent to
    \begin{align}
            &(1-q^{-2s})^2\cdot\tilde{c}_n^M(s,l)\label{split-lhs}\\
            =&q^{-4s}(q^{m_1}-1)(q^{m_1-1}-1)\cdot\tilde{c}_{n-1}^{M^\circ}\left(s-\frac{1}{2},l-2\right)\label{split-1}\\
            +&2q^{-2s}(q^{m_1}-1)(1-q^{m_1-n-2s})\cdot\tilde{c}_{n-1}^{M^\star}\left(s-\frac{1}{2},l-1\right)\label{split-2}\\
            +&(1-q^{m_1-n-2s})(1-q^{1+m_1-n-2s})\cdot\tilde{c}_{n-1}^{M}\left(s-\frac{1}{2},l\right).\label{split-3}
        \end{align}
    Define $h_l(s)=\sum\limits_{a=0}^l\binom{l}{a}_q\prod\limits_{i=0}^{a-1}\zeta_q(2s-i)^{-1}\cdot\prod\limits_{i=0}^{l-a-1}\zeta_q(2s-i)^{-1}$ and denote $m_1(M)$ simply by $m_1$, by the explicit formula in (\ref{uc}) and (\ref{fllpie}), 
    \begin{equation*}
        \tilde{c}_n^M(s,l)=\binom{m_1}{l}_q\cdot(-1)^{m_1-l}\cdot q^{\frac{(m_1-l)(m_1-l-1)}{2}}\cdot\frac{\prod\limits_{i=0}^{n-1}\zeta_q(2s-n+i+1)}{\prod\limits_{i=0}^{m_1-l-1}\zeta_q(2s-n+i)\prod\limits_{i=1}^{n-m_1}\zeta_q(2s+i)}\cdot h_l(s).
    \end{equation*}
    By the above explicit formula, it's easy to verify that
    \begin{align*}
        (\ref{split-1})&=(\ref{split-lhs})\cdot q^{-4s}(q^{l}-1)(q^{l-1}-1)\cdot\frac{h_{l-2}\left(s-\frac{1}{2}\right)}{h_l(s)},\\
        (\ref{split-2})&=(\ref{split-lhs})\cdot 2q^{-2s}(q^{l}-1)\cdot\frac{h_{l-1}\left(s-\frac{1}{2}\right)}{h_l(s)},\\
        (\ref{split-3})&=(\ref{split-lhs})\cdot \frac{h_{l}\left(s-\frac{1}{2}\right)}{h_l(s)}.
    \end{align*}
    Then (\ref{co-in-2a+}) is equivalent to 
    \begin{align*}
        h_l(s)=h_{l}\left(s-\frac{1}{2}\right)+2q^{-2s}(q^l-1)h_{l-1}\left(s-\frac{1}{2}\right)+q^{-4s}(q^l-1)(q^{l-1}-1)h_{l-2}\left(s-\frac{1}{2}\right).
    \end{align*}
    Replacing $q$ by $y$ and $q^{-2s}$ by $x$, we are left to prove the following purely algebraic identity:
    \begin{align}\label{al-id-split}
    &\sum\limits_{a=0}^{l}\binom{l}{a}_y\cdot\prod\limits_{i=0}^{a-1}(1-y^{i}x)\cdot\prod\limits_{i=0}^{l-a-1}(1-y^{i}x)\\
        =&x^2\sum\limits_{a=2}^{l}(y^a-1)(y^{a-1}-1)\binom{l}{a}_y\cdot\prod\limits_{i=1}^{a-2}(1-y^{i}x)\cdot\prod\limits_{i=1}^{l-a}(1-y^{i}x)\label{al-1}\\
        +&2x\sum\limits_{a=1}^{l}(y^a-1)\binom{l}{a}_y\cdot\prod\limits_{i=1}^{a-1}(1-y^{i}x)\cdot\prod\limits_{i=1}^{l-a}(1-y^{i}x)\label{al-2}\\
        +&\sum\limits_{a=0}^{l}\binom{l}{a}_y\cdot\prod\limits_{i=1}^{a}(1-y^{i}x)\cdot\prod\limits_{i=1}^{l-a}(1-y^{i}x)\label{al-3}
    \end{align}
    Let $P(k) = \prod_{i=1}^{k}(1-y^{i}x)$ with $P(0)=1$ and $P(-1)=(1-x)^{-1}$. The proof relies on the algebraic recurrence:
\begin{equation}\label{recurr}
    P(a) - x(1-y^a)P(a-1) = P(a-1)(1 - y^a x - x + x y^a) = (1-x)P(a-1) = \prod_{i=0}^{a-1}(1-y^{i}x)
\end{equation}

Substituting (\ref{recurr}) into the expression (\ref{al-id-split}) allows us to expand the summand:
\begin{align*}
    &\left[ P(a) - x(1-y^a)P(a-1) \right] \left[ P(l-a) - x(1-y^{l-a})P(l-a-1) \right] \\
    &= P(a)P(l-a) - x(1-y^a)P(a-1)P(l-a) \\
    &\quad - x(1-y^{l-a})P(a)P(l-a-1) + x^2(1-y^a)(1-y^{l-a})P(a-1)P(l-a-1)
\end{align*}

Multiplying by the $y$-binomial coefficient $\binom{l}{a}_y$ and summing over $a=0, \dots, l$ partitions the summation into four sub-sums, $S_1, S_2, S_3, S_4$,
\begin{itemize}
    \item [(1)] For $S_1$, notice that
\[ S_1 = \sum_{a=0}^{l}\binom{l}{a}_y P(a)P(l-a) \]
This directly matches (\ref{al-3})
    \item [(2)] For $S_2$ and $S_3$, shifting the index $a \to l-b$ in $S_3$ and utilizing the symmetry $\binom{l}{a}_y = \binom{l}{l-a}_y$, we see that $S_2$ and $S_3$ are identical. Their combined sum is:
\[ S_2 + S_3 = 2x\sum_{a=1}^{l}(y^a-1)\binom{l}{a}_y P(a-1)P(l-a) \]
This perfectly matches (\ref{al-2}).
\item[(3)] For $S_4$, notice that for $l\geq2$ and $1\leq a\leq l-1$,
\[ \binom{l}{a}_y (1-y^a)(1-y^{l-a}) = (y^l-1)(y^{l-1}-1)\binom{l-2}{a-1}_y. \]
For $l\leq 1$, $S_4=0$ and $(\ref{al-1})=0$ since it is an empty sum. For $l\geq 2$,
\begin{align*}
    S_4=&x^2\sum\limits_{a=1}^{l-1}(y^l-1)(y^{l-1}-1)\binom{l-2}{a-1}_y P(a-1)P(l-a-1)\\
    =&x^2\sum\limits_{a=1}^{l-1}(y^{a+1}-1)(y^{a}-1)\binom{l}{a+1}_y P(a-1)P(l-a-1)\\
    =&x^2\sum\limits_{k=2}^{l}(y^{k}-1)(y^{k-1}-1)\binom{l}{k}_y P(k-2)P(l-k)=(\ref{al-1}).
\end{align*}
\end{itemize}
\end{proof}

\subsection{Proof of Theorem \ref{local-conj}}\label{sec: proof of local main theorem}
In $\S$\ref{reformulation}, we showed that Theorem \ref{local-conj} is equivalent to the formula (\ref{reform-beta}): for $0\leq r\leq n$ and sufficiently large integers $k$,
\begin{equation*}
    \beta_n^r(M\obot H^k)=
        \sum\limits_{l=0}^{m(M)}\tilde{c}_n^M(k+s_0,l)\cdot\begin{cases}
            q^{2lr}, &\textup{case 2a$^-$;}\\
            q^{lr}, &\textup{otherwise.}
        \end{cases} 
\end{equation*}
Our proof is inductive on the non-negative integer $n$. For the base case $n=0$, the proof is given in Theorem \ref{thecasen=0}. We only give the proof for the case 2a$^-$, the proof for all the other cases are similar so we omit them. Now we assume (\ref{reform-beta}) holds for $n-1$, we will show it also holds for $n$.

By Lemma \ref{limit-decomposition}, 
\begin{align*}
(1-q^{-4(k+s_0)})\cdot\beta_n^{r}(M\obot H^k) =
\begin{cases}
\begin{aligned}
& q^{2m_1-1+2r-4(k+s_0)}\cdot P(m_1)\cdot\beta_{n-1}^{r}(M^{\circ}\obot H^k) \\
&\quad
+ P(2(k+s_0)+n-m_1)\cdot\beta_{n-1}^{r}(M\obot H^{k-1}),
& \textup{if}\,\,r< n,
\end{aligned}\\\\
\begin{aligned}
& q^{2m_1-1+2n-2}\cdot P(m_1)\cdot\beta_{n-1}^{n-1}(M^{\circ}\obot H^k)\\
&\quad
+ P(2(k+s_0)+n-m_1)\cdot\beta_{n-1}^{n-1}(M\obot H^{k-1}),
& \textup{if}\,\,r=n.
\end{aligned}
\end{cases}\notag
\end{align*}
By our inductive assumption, the formula (\ref{reform-beta}) holds for $\beta_{n-1}^{r}$, hence for $r<n$, 
\begin{align*}
    (1-q^{-4(k+s_0)})\cdot\beta_n^{r}(M\obot H^k)=&\sum\limits_{l=0}^{[m_1/2]}q^{2m_1-1-4(k+s_0)}\cdot P(m_1)\cdot\tilde{c}_{n-1}^{M^\circ}\left(k+s_0-\frac{1}{2},l-1\right)q^{2lr}\\
    &+\sum\limits_{l=0}^{[m_1/2]}P(2(k+s_0)+n-m_1)\cdot\tilde{c}_{n-1}^M\left(k+s_0-\frac{1}{2},l\right)q^{2lr}
\end{align*}
By Proposition \ref{ind-c-coe}, 
\begin{align*}
    (1-q^{-4(k+s_0)})\cdot\beta_n^{r}(M\obot H^k)=\sum\limits_{l=0}^{[m_1/2]}(1-q^{-4(k+s_0)})\cdot\tilde{c}_{n}^M\left(k+s_0,l\right)q^{2lr}.
\end{align*}
Canceling the common term $(1-q^{-4(k+s_0)})$ on both sides, (\ref{reform-beta}) holds for $0\leq r\leq n-1$.

For $r=n$, notice that
\begin{align*}
    &(1-q^{-4(k+s_0)})\left(\beta_n^{n}(M\obot H^k)-\beta_n^{n-1}(M\obot H^k)\right)\\=&q^{2n-2}(1-q^{-4(k+s_0)})q^{2m_1-1}P(m_1)\cdot\beta_{n-1}^{n-1}(M^\circ\obot H^k)\\
    =&q^{2n-2}(1-q^{-4(k+s_0)})\left(q^{m_1}-(-1)^{m_1}\right)\left(q^{m_1-1}-(-1)^{m_1-1}\right)\cdot\beta_{n-1}^{n-1}(M^\circ\obot H^k).
\end{align*}
Therefore
\begin{align*}
    \beta_n^{n}(M\obot H^k)=q^{2n-2}\left(q^{m_1}-(-1)^{m_1}\right)\left(q^{m_1-1}-(-1)^{m_1-1}\right)\cdot\beta_{n-1}^{n-1}(M^\circ\obot H^k)+\beta_n^{n-1}(M\obot H^k).
\end{align*}
Formula \eqref{2a-ml} implies that
\begin{equation*}
    (q^{m_1}-(-1)^{m_1})(q^{m_1-1}-(-1)^{m_1-1})m(l,M^\circ) = (q^{2l+2}-1)m(l+1,M).
\end{equation*}
Therefore by the inductive assumption, 
\begin{align*}
    &q^{2n-2}\left(q^{m_1}-(-1)^{m_1}\right)\left(q^{m_1-1}-(-1)^{m_1-1}\right)\cdot\beta_{n-1}^{n-1}(M^\circ\obot H^k)\\=&\sum\limits_{l=0}^{[m_1/2]-1}q^{2n-2}(q^{2l+2}-1)m(l+1,M)\cdot c_{M^\circ_{l}}\cdot Z_{n-1}^{M^\circ}\left(k+s_0-\frac{1}{2},M^\circ_l\right)\cdot q^{2l(n-1)}\\
    =&\sum\limits_{l=1}^{[m_1/2]}(1-q^{-2l})m(l,M)\cdot c_{M^\circ_{l-1}}\cdot Z_{n-1}^{M^\circ}\left(k+s_0-\frac{1}{2},M^\circ_{l-1}\right)\cdot q^{2ln}.
\end{align*}
What we have proved for $r=n-1$ implies that
\begin{equation*}
    \beta_n^{n-1}(M\obot H^k)
    =\sum\limits_{l=0}^{[m_1/2]}q^{-2l}m(l,M)\cdot c_{M_{l}}\cdot Z_{n}^{M}\left(k+s_0,M_{l}\right)\cdot q^{2ln}
\end{equation*}
By the explicit formulae (\ref{con-uc}) and (\ref{uc}),
\begin{equation*}
    c_{M^\circ_{l-1}}=c_{M_{l}},\,\,\,\,Z_{n-1}^{M^\circ}\left(k+s_0-\frac{1}{2},M^\circ_{l-1}\right)=Z_{n}^{M}\left(k+s_0,M_{l}\right).
\end{equation*}
Therefore $\beta_n^{n}(M\obot H^k)=\sum\limits_{l=0}^{[m_1/2]}m(l,M)\cdot c_{M_{l}}\cdot Z_{n}^{M}\left(k+s_0,M_{l}\right)\cdot q^{2ln}=\sum\limits_{l=0}^{[m_1/2]}\tilde{c}_n^M(k+s_0,l)\cdot q^{2ln}$, i.e., (\ref{reform-beta}) holds also for $r=n$, hence (\ref{reform-beta}) holds for all $n\geq0$.

\section{Functional equations of Whittaker functions and local density polynomials}
\subsection{Functional equations of Whittaker functions}
We keep the same notations as $\S$\ref{fourier-coe-def}. Let $v$ be a non-archimedean place of $F$. Throughout this subsection, we assume that the additive character $\psi_v$ defining the Whittaker function \eqref{local-whittaker} has conductor $\mathcal{O}_{F_v}$. For integers $n\geq1$ and a nonsingular matrix $T\in N_n(F_v)$, the uniqueness of Whittaker functional implies that there exists  a meromorphic function $\gamma_{n,v}(s,\chi_V,T)$ such that for all $\Phi_v\in I_{n,v}(V,s)$,
\begin{equation}\label{gamma-equations}
    W_{T,v}\left(g_v,-s,\mathcal{M}_{n,v}(s)\Phi_v\right)=\gamma_{n,v}(s,\chi_V,T)\cdot W_{T,v}(g_v,s,\Phi_v).
\end{equation}
Our goal in this section is to compute $\gamma_n(s,\chi_V,T)$  based on Theorem \ref{local-conj} and explicit computation of primitive local density.
\begin{theorem}\label{gamma factor}
    For a nonsingular matrix $T\in N_n(F_v)$, the meromorphic function $\gamma_{n,v}(s,\chi_V,T)$ is given by the following formula
    \begin{itemize}
        \item [(1a).] The group $\textup{G}_n=\textup{Mp}_{2n}$, the place $v$ is odd. 
        \begin{itemize}
            \item $n$ is even,
            \begin{align}
            \gamma_{n,v}(s,\chi_V,T)=\vert\det T\vert_v^{-s}\prod\limits_{i=1}^{n/2}\frac{\zeta_q(2s-n-1+2i)}{\zeta_q(-2s+n+2-2i)}\cdot\frac{\chi_V(-1)^{n/2}(\det T,-\det V)_v\varepsilon_v(T)}{\gamma_v(\det V,\psi_{1/2,v})^{n}}\notag
        \end{align}
        \item $n$ is odd,
        \begin{align}
            \gamma_{n,v}(s,\chi_V,T)=&\vert\det T\vert_v^{-s}\frac{L_q\left(\frac{1}{2}-s,\chi_V\chi_T\right)}{L_q\left(\frac{1}{2}+s,\chi_V\chi_T\right)}\cdot\prod\limits_{i=1}^{(n+1)/2}\frac{\zeta_q(2s-n-1+2i)}{\zeta_q(-2s+n+2-2i)}\\
            &\times\frac{\chi_V(-1)^{(n-1)/2}}{\gamma_v(\det V,\psi_{1/2,v})^{n}}\begin{cases}
                1, &\textup{$\chi_V\chi_T$ is unramified;}\\
                q^{-s}, &\textup{$\chi_V\chi_T$ is ramified.}
            \end{cases}\notag
        \end{align}
        \end{itemize}
        
        \item [(1b).] The group $\textup{G}_n=\textup{Sp}_{2n}$, the place $v$ is either odd, or it is even with $\chi_V$ unramified at $v$.
        Denote by $\Delta_T$ the discriminant ideal of the extension $F_v(\sqrt{\mathrm{disc}\,T})$ of $F_v$
        \begin{itemize}
            \item $n$ is odd,
            \begin{equation}
\begin{aligned}
\gamma_{n,v}(s,\chi_V,T)={}&|\det T|_v^{-s}|2|_v^{n(n-1)/4-(n-1)s}
\gamma_v(\operatorname{disc}V,\psi_v)\chi_V(\det T)\epsilon_v(T)\\
&\times(-1,-1)_v^{(n-1)(n-3)/8}\chi_T(-1)^{(n-1)/2}\frac{L_q\!\left(s-\frac{n-1}{2},\chi_V\right)}{L_q\!\left(-s+\frac{n+1}{2},\chi_V\right)}\\
&\times\prod_{i=1}^{(n-1)/2}\frac{\zeta_q(2s-n+2i)}{\zeta_q(-2s+n+1-2i)}\begin{cases}
1, &\text{$\chi_V$ is unramified;}\\
q^{s-n/2}, &\text{$\chi_V$ is ramified.}
\end{cases}
\end{aligned}
\end{equation}
        \item $n$ is even,
        \begin{equation}
\begin{aligned}
\gamma_{n,v}(s,\chi_V,T)={}&|\det T|_v^{-s}|2|_v^{n(n-1)/4-ns}\chi_V(-1)^{n/2}\frac{L_q\!\left(\frac12-s,\chi_V\chi_T\right)}{L_q\!\left(\frac12+s,\chi_V\chi_T\right)}\\
&\times\frac{L_q\!\left(s-\frac{n-1}{2},\chi_V\right)}{L_q\!\left(-s+\frac{n+1}{2},\chi_V\right)}\prod_{i=1}^{n/2}\frac{\zeta_q(2s-n+2i)}{\zeta_q(-2s+n+1-2i)}\\
&\times
\begin{cases}
|\Delta_T|_v^s, &\text{$\chi_V$ is unramified;}\\
q^{-n/2}|\Delta_T|_v^{-s}, &\text{$\chi_V$ is ramified.}
\end{cases}
\end{aligned}
\end{equation}
        \end{itemize}

        \item [(2).] The group $\textup{G}_n=\textup{U}(n,n)$, the place $v$ is either odd, or it is even with $\chi_V$ unramified at $v$. Recall that the unitary character $\chi$ defining $\chi_V$ \eqref{chi-v-her} satisfies that $\chi\vert_{F_v^\times}=\eta^m$ for some positive integer $m$.
\begin{equation}
\begin{aligned}
\gamma_{n,v}(s,\chi_V,T)={}&|\det T|_v^{-2s}\eta(\det T)^{m+n-1}\gamma_{E_v}\!\left(\bar\psi_v\circ N_{E_v/F_v}\right)^{\frac{n(n-1)}{2}+\left\lfloor\frac{m+n}{2}\right\rfloor-\left\lfloor\frac{m}{2}\right\rfloor}\\
&\times|\Delta_{E_v/F_v}|_v^{\frac{n(n-(-1)^m)}{4}-2s\left(\left\lfloor\frac{m+n}{2}\right\rfloor-\left\lfloor\frac{m}{2}\right\rfloor\right)}\prod_{i=0}^{n-1}\frac{L_q\!\left(2s-n+1+i,\eta^i\chi_V|_{F_v^\times}\right)}{L_q\!\left(-2s+n-i,\eta^i\chi_V|_{F_v^\times}\right)}.
\end{aligned}
\end{equation}
    \end{itemize}
\end{theorem}
\begin{proof} 
We only give the proof in case 1$a$, $n$ is even and $v$ is odd. The other cases are essentially the same so we omit the details. 
We first show that for $a\in \GL_n(F_v)$,
\begin{align}\label{eq: gamma ind}
\gamma_{n,v}(s, \chi_V, {^{t}a}Ta)= |\det a|_v^{-2s}\gamma_{n,v}(s, \chi_V, T)
\end{align}
so that we can reduce to a simple $T$.

By change of variables $b\in N_n(F_v)\mapsto ab{^{t}a}$, we have $$
W_T(\underline{m}(a)g_v,s,\Phi_v)= \chi_V(\underline{m}(a))|\det a|_v^{(n+1)/2-s} W_{{^{t}a}T a}(g_v,s,\Phi_v).
$$ Here we are using the fact that $\chi_V$ is a quadratic character.

On the one hand, by the functional equation, we have
\begin{equation}\label{compare-1}
    W_T(\underline{m}(a)g_v,-s,\cM_{n,v}(s)\Phi_v)=\gamma_{n,v}(s, \chi_V, T)W_{T}(\underline{m}(a)g_v,s,\Phi_v).
\end{equation}
On the other hand,
\begin{align}\label{compare-2}
    W_T(\underline{m}(a)g_v,-s,\cM_{n,v}(s)\Phi_v)&=\chi_V(\underline{m}(a))|\det a|_v^{(n+1)/2+s} W_{{^{t}a}T a}(g_v,-s,\cM_{n,v}(s)\Phi_v)\\&=\chi_V(\underline{m}(a))|\det a|_v^{(n+1)/2+s}\gamma_{n,v}(s, \chi_V, {^{t}a}T a)  W_{{^{t}a}T a}(g_v,s,\Phi_v)\notag\\&= |\det a|_v^{2s}\gamma_{n,v}(s, \chi_V, {^{t}a}T a)  W_{T}(\underline{m}(a)g_v,s,\Phi_v).\notag
\end{align}
Therefore \eqref{eq: gamma ind} follows by comparing (\ref{compare-1}) and (\ref{compare-2}). Formula (\ref{eq: gamma ind}) implies that we only need to compute $\gamma_{n,v}(s,\chi_V,T)$ when $T$ is the moment matrix of the following $8$ kinds of simple vertex lattices:
\begin{equation*}
    H_{n}^{\varepsilon},\,\,\,\,H_1^{\varepsilon}[\pi]\obot H_{n-1}^{\varepsilon^\prime},\,\,\,\, H_{2}^{-}[\pi]\obot H_{n-2}^{\varepsilon} ,\,\,\varepsilon,\varepsilon^\prime\in\{\pm1\}.
\end{equation*}
We only give the details for $T=H_{2}^{-}[\pi]\obot H_{n-2}^{\varepsilon}$  and other cases are similar. Here our convention is that $\varepsilon=+$ if $n=2$.
\begin{itemize}
    \item [(1).]If $\chi_V$ is unramified, we can assume that $V$ is the quadratic space containing the self-dual lattice $H_{n+1}^{\varepsilon_0}$, where $\varepsilon_0\in\{\pm1\}$, since the quadratic character $\chi_V$ depends only on the discriminant of $V$. Then $\gamma(V)=1$.
    
    Take $\Phi_v$ to be the Siegel--Weil section induced by the characteristic function of the lattice $\left(H_{n+1}^{\varepsilon_0}\right)^n\subset V^n$. By Theorem \ref{local-conj},
    \begin{equation*}
        \left(\cM_{n,v}(s)\Phi_v\right)(g_v,-s)=\prod\limits_{i=1}^{n/2}\frac{\zeta_q\left(2s-(n+1)+2i\right)}{\zeta_q(2s+n+2-2i)}\cdot\Phi_v(g_v,-s).
    \end{equation*}   
  Let $T$ be the moment matrix of the lattice $H_2^-[\pi]\obot H_{n-2}^{\varepsilon}$, for sufficiently large integers $k\geq0$,
        \begin{align*}
            &W_T(e,k,\Phi_v)=\den\left(H_{n+1+2k}^{\varepsilon_0},H_2^-[\pi]\obot H_{n-2}^{\varepsilon}\right)\\&=\den(H_{n+1+2k}^{\varepsilon_0}, H_{1}^{+}[\pi])\cdot\den\left(H_1^{\chi_F(-1)}[\pi]\obot H_{n-1+2k}^{\varepsilon_0},H_1^{-\chi_F(-1)}[\pi]\obot H_{n-2}^\varepsilon\right)\\&=(1-q^{-n-2k})\cdot\den(H_{n-1+2k}^{\varepsilon_0},H_{n-2}^\varepsilon)\cdot\den\left(H_{2k+1}^{\varepsilon_0\varepsilon},H_1^{-\chi_F(-1)}[\pi]\right)\\&=(1-q^{-n-2k})(1-q^{-2k})\prod\limits_{i=1}^{n/2-1}(1-q^{-2i-2k}).
        \end{align*}
        The above identity is also true if we replace the integer $k$ by a complex variable $s\in\mathbb{C}$ since both sides are rational functions in $q^{-s}$.
        Therefore by (\ref{gamma-equations})
        \begin{align*}
            \gamma_{n,v}(s,\chi_V,T)&=\prod\limits_{i=1}^{n/2}\frac{\zeta_q\left(2s-(n+1)+2i\right)}{\zeta_q(2s+n+2-2i)}\cdot\frac{W_T(e,-s,\Phi_v)}{W_T(e,s,\Phi_v)}\\&=-q^{2s}\prod\limits_{i=1}^{n/2}\frac{\zeta_q\left(2s-(n+1)+2i\right)}{\zeta_q(-2s+n+2-2i)}
        \end{align*}
        Notice that $\left(\det T,-\det V\right)_v=1$ and $\varepsilon_v(T)=-1$. Therefore $$\chi_V(-1)^{n/2}\left(\det T,-\det V\right)_v\varepsilon_v(T)=-1.$$
    
    \item [(2).]If $\chi_V$ is ramified, we assume that $V$ is the quadratic space containing the almost self-dual lattice $H_1^{\varepsilon_1}[\pi]\obot H_{n}^{\varepsilon_0}$, where $\varepsilon_0,\varepsilon_1\in\{\pm1\}$, since the quadratic character $\chi_V$ depends only on the discriminant of $V$. Then $\gamma(V)^{-n}=\gamma(\det V,\psi_{1/2,v})^{-n}$.
    
    Take $\Phi_v$ to be the Siegel--Weil section induced by the characteristic function of the lattice $\left(H_1^{\varepsilon_1}[\pi]\obot H_{n}^{\varepsilon_0}\right)^n\subset V^n$. By Theorem \ref{local-conj},
    \begin{align*}
        &\left(\cM_{n,v}(s)\Phi_v\right)(g_v,-s)\\
        &=\gamma(V)^{-n}q^{-n/2}\frac{\zeta_q(2s+n)L_q\left(s-\frac{n}{2},\chi_0\right)}{\zeta_q(2s-n)L_q\left(s+\frac{n}{2},\chi_0\right)}\prod\limits_{i=1}^{n/2}\frac{\zeta_q\left(2s-(n+1)+2i\right)}{\zeta_q(2s+n+2-2i)}\cdot\Phi_v(g_v,-s).
    \end{align*}
   Let $T$ be the moment matrix of the lattice $H_2^-[\pi]\obot H_{n-2}^{\varepsilon}$, for sufficiently large integers $k\geq0$,
        \begin{align*}
            &\gamma(V)^{n}q^{n/2}W_T(e,k,\Phi_v)\\&=\den\left(H_{1}^{\varepsilon_1}[\pi]\obot H_{n+2k}^{\varepsilon_0},H_2^-[\pi]\obot H_{n-2}^{\varepsilon}\right)\\&=\den\left(H_{1}^{\varepsilon_1}[\pi]\obot H_{n+2k}^{\varepsilon_0},H_1^{-\varepsilon_1}[\pi]\obot H_1^{\chi_F(-1)\varepsilon_1}[\pi]\obot H_{n-2}^{\varepsilon}\right)\\&=\den(H_{n+2k}^{\varepsilon_0}, H_{1}^{-\varepsilon_1}[\pi])\cdot\den\left(H_2^{-}[\pi]\obot H_{n-2+2k}^{\varepsilon_0},H_1^{\chi_F(-1)\varepsilon_1}[\pi]\obot H_{n-2}^\varepsilon\right).
        \end{align*}
        Notice that
        \begin{align*}
            &\den\left(H_2^{-}[\pi]\obot H_{n-2+2k}^{\varepsilon_0},H_1^{\chi_F(-1)\varepsilon_1}[\pi]\obot H_{n-2}^\varepsilon\right)\\&=q^{1-2k}\Pden(H_{2}^{-},H_1^{\chi_F(-1)\varepsilon_1})\den(H_{1}^{-\varepsilon_1}[\pi]\obot H_{n-2+2k}^{\varepsilon_0},H_{n-2}^\varepsilon)\\&\,\,\,\,\,\,\,\,\,\,+\Pden(H_{n-2+2k}^{\varepsilon_0},H_1^{\chi_F(-1)\varepsilon_1}[\pi])\den(H_{n-4+2k}^{\varepsilon_0},H_{n-2}^\varepsilon)\\&=q^{1-2k}(1+q^{-1})(1-\varepsilon_0 q^{1-n/2-k})(1-\varepsilon_0\varepsilon q^{-k})^{-1}\prod\limits_{i=0}^{n/2-2}(1-q^{-2i-2k})\\&\,\,\,\,\,\,\,\,\,\,+(1-\varepsilon_0 q^{1-n/2-k})(1-q^{4-n-2k})(1-\varepsilon_0\varepsilon q^{1-k})^{-1}\prod\limits_{i=0}^{n/2-2}(1-q^{-2i-2k+2})\\&=\frac{1+q^{-2k}+\varepsilon_0\varepsilon q^{-k}(q-1)}{1-\varepsilon_0\varepsilon q^{-k}}(1-\varepsilon_0 q^{1-n/2-k})\prod\limits_{i=0}^{n/2-2}(1-q^{-2i-2k}).
        \end{align*}
        Therefore 
        \begin{align*}
            &\gamma(V)^{n}q^{n/2}W_T(e,k,\Phi_v)\\&=(1-\varepsilon_0 q^{-n/2-k})\frac{1+q^{-2k}+\varepsilon_0\varepsilon q^{-k}(q-1)}{1-\varepsilon_0\varepsilon q^{-k}}\prod\limits_{i=0}^{n/2-1}(1-q^{-2i-2k}).
        \end{align*}
        The above identity is also true if we replace the integer $k$ by a complex variable $s\in\mathbb{C}$ since both sides are rational functions in $q^{-s}$.
        Therefore by (\ref{gamma-equations}), we have
        \begin{align*}
            &\gamma_{n,v}(s,\chi_V,T)\\
            &=\gamma(V)^{-n}q^{-n/2}\frac{\zeta_q(2s+n)L_q\left(s-\frac{n}{2},\chi_0\right)}{\zeta_q(2s-n)L_q\left(s+\frac{n}{2},\chi_0\right)}\prod\limits_{i=1}^{n/2}\frac{\zeta_q\left(2s-(n+1)+2i\right)}{\zeta_q(2s+n+2-2i)}\cdot\frac{W_T(e,-s,\Phi_v)}{W_T(e,s,\Phi_v)}\\&=\varepsilon q^{2s}\cdot\gamma(\det V,\psi_{1/2,v})^{-n}\prod\limits_{i=1}^{n/2}\frac{\zeta_q\left(2s-(n+1)+2i\right)}{\zeta_q(-2s+n+2-2i)}
        \end{align*}
        Notice that $\left(\det T,-\det V\right)_v=-\varepsilon(-1,\pi)_v^{n/2}$ and $\varepsilon_v(T)=-1$. Therefore $$\chi_V(-1)^{n/2}\left(\det T,-\det V\right)\varepsilon_v(T)=\varepsilon.$$
    
\end{itemize}
\end{proof}
\begin{remark}
    All formulae are previously known, only our method is new.
    
    In case 1, the functions $\gamma_{n,v}(s,\chi_V,T)$ are computed (up to some exponential functions and constants) by Piatetski-Shapiro and Rallis \cite[Proposition 2.2]{piatetski1986epsilon} (case 1b), Sweet \cite[Theorem 6.4.7]{Sweet:1990:MetaplecticWeilSiegel} (case 1a). The most explicit formula is determined by Ikeda \cite[Theorem 2.1, 2.2]{IkedaJNT}.

    In case 2, the explicit formula is computed by Kudla and Sweet \cite[Proposition 3.1]{kudla1997degenerate}, see also \cite[Proposition 3.1]{IkedaHermitian}.
\end{remark}
\begin{remark}\label{gamma-2}
    If the residue characteristic of the place $v$ is $2$, our argument may fail in some cases because either some quadratic (resp. Hermitian) spaces with specific requirements do not exist, or certain (primitive) local density formulas are unavailable. The first issue is conceptual, while the second is merely technical. For example, in case 1, there is no odd-rank simple vertex lattice under our convention $\S$\ref{ssec: vertex lattice}, therefore, our argument doesn't apply to the group $\textup{Mp}_{2n}$.
    
    In case 1b and the character $\chi_V$ is unramified at $v$, we can assume that $V_v$ contains the lattice $H_{2k}^+$ ($\chi_V$ trivial) or $H_{2k}^{-}$ ($\chi_V$ non-trivial) with $2k=\dim_F V$. The argument is exactly the same, because the explicit formula for the (primitive) local density is proved \cite[Theorem 3.14]{CY}.

    In case 2 and the character $\chi_V$ unramified at $v$, we can assume that $V_v$ contains a self-dual lattice, either $I_{k}$ ($E/F$ is unramified at $v$), or $H^{k}$ ($E/F$ is ramified at $v$).
\end{remark}

\subsection{Local density polynomial}
Following the notations of $\S$\ref{coe-fuctioms-summart}, let $L$ be a nondegenerate integral quadratic (case 1) or Hermitian (case 2) lattice of rank $r$. Define the  fundamental invariants of $L$ to be the non-decreasing integers $a_i$ with $1\le i\le r$ such that $L^\vee/L \cong \oplus_{1\le i\le r} \mathcal{O}/(\varpi^{a_i})$. Define
\[\textup{val}(L)=a_1+a_2+\cdots+a_r.\]
It is a well known fact that the local density is interpolated by a polynomial. We sketch this fact in the following lemma and describe the degree for the local density polynomials that are considered in the current paper.
\begin{lemma}\label{poly-den}
Let $M,L$ be two nondegenerate integral quadratic (case 1) or Hermitian (case 2) lattices over $\mathcal{O}$ of rank $m$ and $n$ respectively.
    Then there exists a polynomial $\den(M,L,X)\in\mathbb{Q}[X]$ with constant term $1$ such that for integers $k\geq0$,
    \begin{equation}\label{local-density-poly}
        \den(M,L,X)\big\vert_{X=\vert\mathcal{O}/\varpi\vert^{-k}}=\den(M\obot H^k,L).
    \end{equation}
\end{lemma}
\begin{proof}
Let $T\in N_n(F_v)$ be the moment matrix of the lattice $L$. By our hypothesis on $L$, the matrix $T\in N_n(\mathcal{O}_{F_v})^\ast$ and is nonsingular. 
There exists an integer $r>0$ such that all lattices with moment matrix in the range
$T+\pi^{r}N_n(\mathcal{O}_{F_v})^{\ast}$ are isometric to the lattice $L$. Therefore
by \eqref{eq: r-weighted local density} and Lemma \ref{extreme case},
\begin{equation}\label{eq: den-int-st}
\begin{aligned}
    \den(M\obot H^k,L)&=q^{rd_n}\vol(M)^{-n}\int\limits_{\left(M\obot H^k\right)^{n}}\boldsymbol{1}_{\pi^r N_n(\mathcal{O}_{F_v})^\ast}(q(\boldsymbol{x})-T)\textup{d}\boldsymbol{x}\\
    &=\vol(M)^{-n}\sum\limits_{b\in\pi^{-r}N_n(\mathcal{O}_{F_v})/N_n(\mathcal{O}_{F_v})}\int\limits_{\left(M\obot H^k\right)^{n}}\psi_v\left(\mathrm{tr}\,b(q(\boldsymbol{x})-T)\right)\textup{d}\boldsymbol{x}
\end{aligned}
\end{equation}
where $d_n=\dim N_n(F_v)$ and the second equality follows from the fact that for $q(\boldsymbol{x})-T\in N_n(\mathcal{O}_{F_v})^\ast$ for elements $\boldsymbol{x}\in\left(M\obot H^k\right)^n$, 
\begin{equation*}
    \boldsymbol{1}_{\pi^r N_n(\mathcal{O}_{F_v})^\ast}(S)=q^{-rd_n}\sum\limits_{b\in\pi^{-r}N_n(\mathcal{O}_{F_v})/N_n(\mathcal{O}_{F_v})}\psi_v(\mathrm{tr}(bS)),\quad\quad S\in N_n(\mathcal{O}_{F_v})^\ast.
\end{equation*}
We decompose an element $\boldsymbol{x}\in\left(M\obot H^k\right)^{n}$ as $\boldsymbol{x}=\boldsymbol{z}+\sum\limits_{i=1}^k\boldsymbol{y}_i$, where $\boldsymbol{z}\in M^n$ and $\boldsymbol{y}_i\in H^n$. Then
\begin{equation}\label{eq: formula for den poly}
    \begin{aligned}
        \den(M\obot H^k,L)=\sum\limits_{b\in\pi^{-r}N_n(\mathcal{O}_{F_v})/N_n(\mathcal{O}_{F_v})}\left(\int\limits_{M^{n}}\frac{\psi_v\left(\textup{tr}\,b(q(\boldsymbol{z})-T)\right)}{\vol(M)^{n}}\textup{d}\boldsymbol{z}\right)\cdot\left(\int\limits_{H^n}\psi_v\left(\textup{tr}\,bq(\boldsymbol{y})\right)\textup{d}\boldsymbol{y}\right)^k
    \end{aligned}
\end{equation}
Then it suffices to show that there exists an integer $d(b)\geq0$ such that 
\begin{equation}\label{eq: ppoly key}
    \int\limits_{H^n}\psi_v\left(\textup{tr}\,bq(\boldsymbol{y})\right)\textup{d}\boldsymbol{y}=\vert\mathcal{O}/\varpi\vert^{-d(b)}.
\end{equation}

We only give the detailed proof for case 1, because other cases are similar. By the definition of $H$, the lattice $H^n\simeq\mathcal{O}_{F_v}^n\times\mathcal{O}_{F_v}^n$,
with the moment matrix for $\boldsymbol{y}=(\boldsymbol{u},\boldsymbol{v})$, 
where $\boldsymbol{u}$, $\boldsymbol{v}$ are column vectors in $\mathcal{O}_{F_v}^n$, 
is given by $q((\boldsymbol{u},\boldsymbol{v}))=1/2(\boldsymbol{u}\cdot{^t\boldsymbol{v}}+\boldsymbol{v}\cdot{^t\boldsymbol{u}})$. Hence $\mathrm{tr}(bq(\boldsymbol{y}))={^t\boldsymbol{v}}b\boldsymbol{u}$. Therefore for fixed $\boldsymbol{u}\in\mathcal{O}_{F_v}^n$,
\begin{equation}
    \int\limits_{\mathcal{O}_{F_v}^n}\psi_v\left({^t\boldsymbol{v}}b\boldsymbol{u}\right)\textup{d}\boldsymbol{v}=\begin{cases}
        1, &\textup{if $b\boldsymbol{u}\in\mathcal{O}_{F_v}^n$;}\\
        0, &\textup{otherwise.}
    \end{cases}
\end{equation}
Let $\Lambda_b=\{\boldsymbol{u}\in\mathcal{O}_{F_v}^n: b\boldsymbol{u}\in\mathcal{O}_{F_v}^n\}$, then we have $\pi^r\mathcal{O}_{F_v}^n\subset\Lambda_b\subset\mathcal{O}_{F_v}^n$. Therefore
\begin{equation}
    \int\limits_{H^n}\psi_v\left(\textup{tr}\,bq(\boldsymbol{y})\right)\textup{d}\boldsymbol{y}=\int\limits_{\mathcal{O}_{F_v}^n}\int\limits_{\mathcal{O}_{F_v}^n}\psi_v\left({^t\boldsymbol{v}}b\boldsymbol{u}\right)\textup{d}\boldsymbol{v}\textup{d}\boldsymbol{u}=\left(\#\mathcal{O}_{F_v}^n/\Lambda_b\right)^{-1}.
\end{equation}
Hence \eqref{eq: ppoly key} is true with $d(b)=\mathrm{length}_{\mathcal{O}_{F_v}}\mathcal{O}_{F_v}^n/\Lambda_b\geq 0$. The polynomial has $\mathbb{Q}$-coefficients because the value of the polynomial at $X=\vert\mathcal{O}/\varpi\vert^{-k}=q^{-k}$ are all rational numbers.

Formula \eqref{eq: formula for den poly} can also be written as
\begin{equation}\label{eq: formula for den poly - 2}
    \begin{aligned}
        \den(M,L,X)=\sum\limits_{b\in\pi^{-r}N_n(\mathcal{O}_{F_v})/N_n(\mathcal{O}_{F_v})}\left(\int\limits_{M^{n}}\frac{\psi_v\left(\textup{tr}\,b(q(\boldsymbol{z})-T)\right)}{\vol(M)^{n}}\textup{d}\boldsymbol{z}\right)\cdot X^{d(b)}
    \end{aligned}
\end{equation}
The constant term $\den(M,L,0)$ corresponds to the term $b\in N_n(\mathcal{O}_{F_v})$ of \eqref{eq: formula for den poly - 2} since all the other terms have positive degrees. Therefore $\den(M,L,0)=1$.
\end{proof}
\begin{remark}\label{2bdifferent}
    For the case 2b, our definition of the local density polynomial is slightly different from that of \cite{HLSY} in that they use the substitution $X=q^{-2k}$, while our substitution is $X=q^{-k}$. In other words, for case 2b,
    \begin{equation*}
        \den\left(M,L,X^{2}\right)\,\,\textup{from \cite{HLSY}}=\den(M,L,X)\,\,\textup{from (\ref{local-density-poly})}.
    \end{equation*}
\end{remark}

\subsection{Examples}\label{examplespoly}
We give some examples of the local density polynomials in the case 1, which can be computed by \cite[Theorem 2.0.1]{HZ26}. Moreover, we write down the corresponding functional equations explicitly. Assume throughout these examples that $v$ has odd residue characteristic.
\begin{enumerate}
    \item  Assume $M=H_4^+$ and $L=H_2^-[\pi]\obot H_1$. We have
    \begin{align*}
    \Den(H_4^+,H_2^-[\pi]\obot H_1,X)&=  
\left(1-q^{-2}X\right)\left(1-q^{-2}X^2\right)\left(1-X^2\right),\\
 \Den(H_4^+,H_3,X)&=  
\left(1-q^{-2}X\right)\left(1-q^{-2}X^2\right).
    \end{align*}
    Therefore the normalized local density function is
    \begin{equation*}
        \frac{\Den(H_4^+,H_2^-[\pi]\obot H_1,X)}{\Den(H_4^+,H_3,X)}=1-X^2.
    \end{equation*}
    Notice that $X^2(1-X^{-2})=-(1-X^2)$. In other words, we have the following functional equation
    \begin{align*}
       X^2\frac{ \Den(H_4^+,H_2^-[\pi]\obot H_1,X^{-1})}{\Den(H_4^+,H_3,X^{-1})}=-\frac{ \Den(H_4^+,H_2^-[\pi]\obot H_1,X)}{\Den(H_4^+,H_3,X)}. 
    \end{align*}
Here, the negative sign in the RHS of the above equation is explained as the product of the Hasse invariants of $H_4^+$ and $H_2^-[\pi]\obot H_1$.

    \item 
    Assume $M=H_2^+[\pi]\obot H_2^+$ and $L=H_2^-[\pi]\obot H_1$. We have
    \begin{align*}
    \Den(H_2^+[\pi]\obot H_2^+,H_2^-[\pi]\obot H_1,X)&=(1-q^{-1}X)(1-X^2)^2
 ,\\
 \Den(H_2^+,H_1,X)&= 1-q^{-1}X,\\
 \Den(H_4^+,H_3,X)&=  
\left(1-q^{-2}X\right)\left(1-q^{-2}X^2\right).
    \end{align*}
    Consider the following normalized local density function
    \begin{equation*}
        \frac{ \Den(H_2^+[\pi]\obot H_2^+,H_2^-[\pi]\obot H_1,X)}{\Den(H_2^+,H_1,X)}=\left(1-X^2\right)^2,
    \end{equation*}
    Notice that
    \begin{equation*}
        X^4\left((1-X^{-2})^2+2(X^{-2}-1)(1-X^{-2}) \right) =-\left(1-X^2\right)^2
    \end{equation*}
    In other words, we have the following functional equation
    \begin{align*}
       &X^4\left(\frac{ \Den(H_2^+[\pi]\obot H_2^+,H_2^-[\pi]\obot H_1,X^{-1})}{\Den(H_2^+,H_1,X^{-1})}+2(X^{-2}-1) \frac{ \Den(H_4^+,H_2^-[\pi]\obot H_1,X^{-1})}{\Den(H_4^+,H_3,X^{-1})}\right)\\
       &=-\frac{ \Den(H_2^+[\pi]\obot H_2^+,H_2^-[\pi]\obot H_1,X)}{\Den(H_2^+,H_1,X)}.
    \end{align*}
Here the $2$ in front of $(X^{-2}-1)$ should be interpreted as the number of lattices that are isometric to $H_4^+$ and contain a fixed $H_2^+[\pi]\obot H_2^+$. The negative sign from the last row is again the product of Hasse invariants.
\end{enumerate}

\subsection{Compensation factor}
Let $M$ be a simple vertex lattice, for another simple vertex lattice $M^\prime\supset M$, define the compensation factor as the following polynomial,
\begin{equation}
    p_{M}^{M^\prime}(X)=\begin{cases}
        \prod\limits_{i=0}^{l(M^\prime/M)-1}(X^2-q^{i}), &\textup{case 1;}\\
        \prod\limits_{i=0}^{l(M^\prime/M)-1}(X^2-q^{2i}), &\textup{case 2a$^-$;}\\
        \prod\limits_{i=0}^{a(M^\prime/M)-1}(X-q^{i})\prod\limits_{i=0}^{b(M^\prime/M)-1}(X-q^{i}), &\textup{case 2a$^+$;}\\
        \prod\limits_{i=0}^{l(M^\prime/M)-1}(X^2-q^{i}), &\textup{case 2b.}
    \end{cases}
\end{equation}
Recall that we defined a nonzero constant $c_M$ in $\S$\ref{coe-fuctioms-summart}, see \eqref{cl-o} and \eqref{con-uc}. The compensation factors have the following surprising relation with the constant $c_M$. 
\begin{lemma}
    Let $M$ be a simple vertex lattice, then
    \begin{equation}\label{eq: sum of constant terms}
        \sum\limits_{\substack{M\subset M^\prime\subset M^{\prime\vee}\\\textup{$M'$ simple vertex}}}p_{M}^{M^\prime}(0)=c_M.
    \end{equation}
\end{lemma}
\begin{proof}
    Theorem \ref{thecasen=0} implies that
    \begin{equation}\label{eq: case 0 ungroup}
        \sum\limits_{\substack{M\subset M^\prime\subset M^{\prime\vee}\\\textup{$M'$ simple vertex}}}c_0^M(s,M')=1
    \end{equation}
    By our convention in $\S$\ref{basec=0}, $c_0^M(s,M')=c_{M'}\cdot Z_0^{M}(s, M')$.
    By formulas \eqref{even-c}--\eqref{eq: c_n unitary}, 
    \begin{equation}
        \lim\limits_{s\rightarrow-\infty} Z_0^{M}(s, M')=(c_Mc_{M'})^{-1}p_{M}^{M'}(0).
    \end{equation}
    Taking limits $s\rightarrow-\infty$ on both sides of \eqref{eq: case 0 ungroup}, we get
    \begin{equation}
        \sum\limits_{\substack{M\subset M^\prime\subset M^{\prime\vee}\\\textup{$M'$ simple vertex}}}c_M^{-1}p_{M}^{M'}(0)=1,
    \end{equation}
    which is exactly \eqref{eq: sum of constant terms}.
\end{proof}

\subsection{Functional equations}
As we have observed in $\S$\ref{examplespoly}, the local density polynomials possess some hidden symmetries. In this section we state and prove these special properties, which are called functional equations, satisfied by them.

We keep the same notations as Lemma \ref{poly-den}. Let $M,L$ be two quadratic (case 1) or Hermitian (case 2) lattices over $\mathcal{O}$ such that 
\begin{equation}\label{rank-relation}
    \textup{rank}_\mathcal{O}M-\textup{rank}_\mathcal{O}L=\begin{cases}
        1, &\textup{case 1;}\\
        0, &\textup{case 2.}
    \end{cases}
\end{equation} 
Let $V=M\otimes_{\mathcal{O}_F}F$ be the underlying vector space over $F$ (case 1) or $E$ (case 2), we say $L$ is represented by $V$ if there exists an isometric embedding $L\rightarrow V$. Define
\begin{equation}
    \epsilon(L,V)\coloneqq\begin{cases}
        1, &\textup{if $L$ is represented by $V$;}\\
        -1, &\textup{otherwise.}
    \end{cases}
\end{equation} 
It can be computed in the following way:
\begin{equation}
    \epsilon(L,V)=\begin{cases}
        (\det L,-\det V)_v\epsilon_v(L)\epsilon_v(V), &\textup{case 1;}\\
        (\det L\det V,\Delta)_v, &\textup{case 2.}
    \end{cases}
\end{equation}
Suppose that $M$ is a simple vertex lattice and (\ref{rank-relation}) holds. Then 
\begin{equation*}
    M\simeq J\obot I
\end{equation*}
as in (\ref{L=J-I}). Recall that we use $m_0(M)$ to denote the rank of $I$. Define the following normalizing factor of degree $m_0(M)-1$ in case 1 and degree $m_0(M)$ in case 2,
\begin{equation}\label{eq: normalizing factor}
    \textup{Nor}(M,X)=\begin{cases}
        \left(1-\textup{sgn}(I)\cdot q^{m_0(M)/2}X\right)\prod\limits_{i=1}^{\left[\left(m_0(M)-1\right)/2\right]}\left(1-q^{-2i}X^2\right), &\textup{case 1;}\\
        \prod\limits_{i=1}^{m_0(M)}\left(1-\left(\eta(\pi)q\right)^{-i}X\right), &\textup{case 2a;}\\
        \prod\limits_{i=1}^{m_0(M)/2}\left(1-q^{-2i}X^2\right), &\textup{case 2b.}
    \end{cases}
\end{equation}
Here $\mathrm{sgn}(I)=\chi_F(I)$ if $m_0(M)$ is even, and $0$ otherwise. Notice $\mathrm{Nor}(M,X)=(1+X)^{-1}$ if $m_0(M)=0$ in case 1 by our convention \eqref{eq: product convention}.
Define the normalized local density function:
\begin{equation}\label{nor-local-den}
    \den^M(L,X)=\frac{\den(M,L,X)}{\textup{Nor}(M,X)}.
\end{equation}
\begin{theorem}\label{thm: fe local density}
    Let $M,L$ be two quadratic (case 1) or Hermitian (case 2) lattices over $\mathcal{O}$ such that $M$ is a simple vertex lattice and (\ref{rank-relation}) holds. The normalized local density $\den^M(L,X)$ is a polynomial of the following degree 
    \begin{equation}\label{eq: degree formula}
        d_{M,L}\coloneqq m_1(M)+\textup{val}(L)-\begin{cases}
            \nu_v(2), &\textup{case 1;}\\
            0, &\textup{otherwise.}
        \end{cases}
    \end{equation}
    The leading and constant coefficients of $\den^M(L,X)$ are $\epsilon(L,V)c_M$ and $1$ respectively.
    Moreover, it satisfies the following functional equation
    \begin{align}\label{eq: formulation 1}
        \den^M\left(L,X\right)=\epsilon(L,V)\cdot X^{d_{M,L}}\sum\limits_{\substack{M\subset M^\prime\subset M^{\prime\vee}\\\textup{$M'$ simple vertex}}}p_{M}^{M^\prime}(X^{-1})\cdot\den^{M^\prime}(L,X^{-1}).
    \end{align}
\end{theorem}
\begin{proof}
    We first prove \eqref{eq: formulation 1} as an identity of rational functions by combining
    Theorem \ref{gamma factor} and Theorem \ref{local-conj}. Then we prove that the normalized local density
    function $\den^M(L,X)$ has no poles, hence it is a polynomial. Finally we prove that the degree
    of the normalized local density polynomial $\den^M(L,X)$ is given by the formula \eqref{eq: degree formula}, 
    and compute the leading and constant coefficients of it.
    
    We give the proof of \eqref{eq: formulation 1} for case 2a$^-$, proofs for the other cases are similar. Let $\Phi$ be the Siegel--Weil section associated to the Schwartz function $\boldsymbol{1}_{M^n}$. Let $T$ be the moment matrix of the lattice $L$. By Theorem \ref{local-conj} and Corollary \ref{intertwining-cal}, formula (\ref{gamma-equations}) translates to
    \begin{align}\label{whit-den-equa}
        &(-1)^{n(n-1)/2}\eta(\det T)\cdot q^{-n(n+1)/2}X^{-n-\textup{val}(L)}\prod\limits_{i=0}^{n-1}\frac{1-(-q)^{n-i}X}{1+(-q)^{n-i-1}X}\cdot\den(M,L,X)
        \bigg\vert_{X=q^{-2s}}\\=&\sum\limits_{\substack{M\subset M^\prime\subset M^{\prime\vee}\\\textup{$M'$ simple vertex}}}c_n^{M}(s,M^\prime)\cdot q^{2l(M^\prime/M)n}\cdot\den(M^\prime,L,X^{-1})\bigg\vert_{X=q^{-2s}}.\notag
    \end{align}
    By (\ref{uc})-\eqref{eq: c_n unitary}, the coefficient $c_n^M(s,M^\prime)$ is
    \begin{align}\label{formula-ccc}
        c_n^M(s,M^\prime)&=\gamma(V)^{-n}(-1)^{[m_1(M^\prime)/2]}q^{-nm_1+\frac{m_1(M^\prime)\left(m_1(M^\prime)-1\right)}{2}}\\&\times\frac{\prod\limits_{i=0}^{m_1-2l(M^\prime/M)-1}(1-(-q)^{n-i}X)\prod\limits_{i=1}^{n-m_1}(1-(-q)^{-i}X)\prod\limits_{i=0}^{l(M^\prime/M)-1}(1-q^{2j}X^{2})}{\prod\limits_{i=0}^{n-1}(1+(-q)^{n-i-1}X)}\bigg\vert_{X=q^{-2s}}\notag
    \end{align}
    Notice that $\eta(\det T)=(-1)^{m_1}\epsilon(L,V)$ and $\gamma(V)=(-1)^{m_1}$, formula (\ref{eq: formulation 1}) follows by combining our normalization (\ref{nor-local-den}) with (\ref{whit-den-equa}) and (\ref{formula-ccc}).

    In case $1$, the formula for $d_{M,L}$ has a factor $\nu_v(2)$ because
    by our definition, $\val(L)=\nu_v(\det 2T)$ where $T$ is the moment matrix of the lattice $L$.

    Next, we prove the normalized local density $\den^M(L,X)$ is a polynomial. By the 
    definition of the normalizing factor $\mathrm{Nor}(M,X)$, the poles of the local 
    density function $\den^M(L,X)$ are of the form $\pm q^i$ where $i\geq1$. However,
    the possible poles of the right hand side of \eqref{eq: formulation 1} are of the
    form $\pm q^{-i}$ where $i\geq1$. Hence there are no poles for the rational function 
    $\den^M(L,X)$ by the functional equation \eqref{eq: formulation 1}.
    
    Finally, we prove the degree formula \eqref{eq: degree formula} of the normalized local density polynomial
    $\den^M(L,X)$. It's easy to see that $\den^M(L,0)=1$ by Lemma \ref{poly-den} and the fact that $\mathrm{Nor}(M,0)=1$. In \eqref{eq: formulation 1}, let $X\rightarrow\infty$,
    \begin{equation*}
        \lim\limits_{X\rightarrow +\infty}X^{-d_{M,L}}\den^M(L,X)=\epsilon(L,V)\sum\limits_{\substack{M\subset M^\prime\subset M^{\prime\vee}\\\textup{$M'$ simple vertex}}}p_{M}^{M'}(0)\den^{M'}(L,0)=\epsilon(L,V)c_M
    \end{equation*}
    Therefore the leading and constant coefficients of $\den^M(L,X)$ are $\epsilon(L,V)c_M$ and $1$ respectively.  
\end{proof}
\begin{corollary}\label{cor: alternative formulation}
    Let $M,L$ be two quadratic (case 1) or Hermitian (case 2) lattices over $\mathcal{O}$ such that $M$ is a simple vertex lattice and (\ref{rank-relation}) holds. Define the symmetrized local density polynomial to be:
    \begin{equation}
        \mathrm{SDen}^M(L,X)\coloneqq  \sum\limits_{\substack{M\subsetneq M^\prime\subset M^{\prime\vee}\\\textup{$M'$ simple vertex}}}p_{M}^{M^\prime}(X)\cdot\den^{M^\prime}(L,X).
    \end{equation}
    Then
    \begin{align}\label{eq: formulation 3}
        \epsilon(L,V)\cdot X^{d_{M,L}}  \mathrm{SDen}^M(L,X^{-1}) =  -\mathrm{SDen}^M(L,X).
    \end{align}
\end{corollary}
\begin{proof}
    By our definition and \eqref{eq: formulation 1},
    \begin{equation}\label{eq: sden expression}
        \mathrm{SDen}^M(L,X) = \epsilon(L,V)X^{d_{M,L}}\Den^M(L,X^{-1})-\Den^M(L,X)
    \end{equation}
    The functional equation \eqref{eq: formulation 3} follows directly from \eqref{eq: sden expression}.
\end{proof}

\section{Functional equation of Eisenstein series}\label{sec:s8-fe}
In this section, we write an explicit functional equation for certain Eisenstein series. We follow the notation in \S \ref{sec: Eisenstein series}. In particular, $V$ represents a non-degenerate quadratic space over $F$ or a Hermitian space over $E$ of dimension $m$.
We fix the additive character $\psi=\psi_{\Q}\circ\tr_{F/\Q}$
of $F\backslash\A_F$, where $\psi_{\Q}$ is the standard character of $\Q\backslash\A_{\Q}$
with $\psi_{\Q,\infty}(x)=e^{2\pi i x}$. For our totally real field $F$, its local components satisfy
\[
  \psi_v(x)=e^{2\pi i x}\quad(v\mid\infty),\qquad
  \textup{conductor of }\psi_v=\mathfrak d_v^{-1}\quad(v\nmid\infty),
\]
where $\mathfrak d_v$ is the different of $F_v/\Q_p$ for $v\mid p$.

\subsection{Archimedean sections and intertwining coefficients}\label{sec:s8-arch}
Fix a real place $v$, and let $(a_v,b_v)$ be the signature of $V_v$.
Denote by $\lambda_v=(\lambda_{1,v}\geq\cdots\geq\lambda_{n,v})$ a dominant weight.
Denote by $K_{n,v}\subset\mathrm{G}_n(F_v)$ the maximal compact subgroup.

\begin{enumerate}
    \item Case 1. The group  $K_{n,v}\simeq\U(n)$ in case 1b, or is its inverse
image $\Tilde{\U}(n)$ in the metaplectic cover in case 1a.
For a weight $\lambda$ where all the components $\lambda_{j,v}\in\mathbb{Z}$ (resp. $1/2+\mathbb{Z}$), denote by $W_\lambda$
the irreducible representation of $\U(n)$ (resp. $\Tilde{\U}(n)$) with highest weight $\lambda$.
By \cite[(3.2), (4.1)]{LZ13},
the $K_{n,v}$-finite part of the induced representation is
\begin{equation}\label{eq:s8-real-types}
 I_{n,v}(V_v,s)_{K_{n,v}\text{-fin}}
   =\bigoplus_{\lambda_{j,v}\in (a_v-b_v)/2+2\Z\ (1\le j\le n)} W_{\lambda_v}.
\end{equation}
\item Case 2. The group $K_{n,v}\simeq\U(n)\times\U(n)$. The unitary character $\chi_v$ is given by $\chi_v(z)=(z/|z|)^{k_v}$ for some integer $k_v$ such that $k_v\equiv m\pmod 2$.
By \cite[\S3.3, pp.~315--316]{LeeLoke02},
\begin{equation}\label{eq:s8-unitary-types}
 I_{n,v}(V_v,s)_{K_{n,v}\text{-fin}}
  =\!\bigoplus_{\lambda_{1,v}\ge\cdots\ge\lambda_{n,v},\ \lambda_j\in\Z}
       W_{\lambda_v}\boxtimes(\det\nolimits^{k_v}\otimes W_{\lambda_v}^\vee).
\end{equation}
Notice that the weight of $\det\nolimits^{k_v}\otimes W_{\lambda_v}^\vee$ is $(k_v-\lambda_{n,v},\ldots,k_v-\lambda_{1,v})$. 
\end{enumerate}
Each component in
\eqref{eq:s8-real-types} and \eqref{eq:s8-unitary-types} has multiplicity one.

Given a dominant weight $\lambda_v=(\lambda_{1,v},\cdots,\lambda_{n,v})$ occurring in \eqref{eq:s8-real-types} or \eqref{eq:s8-unitary-types},
define the following constants
\[
 \iota=
 \begin{cases}
   1,&\text{case 1},\\
   2,&\text{case 2}.
 \end{cases}\qquad l_{j}(\lambda_v)=\begin{cases}
   \lambda_{j,v},&\text{case 1},\\
   2\lambda_{j,v}-k,&\text{case 2}.
 \end{cases}\qquad\eta_{j}(\lambda_v)=\tfrac{\iota}{2}(n+1-2j)+l_j(\lambda_v).
\]
and the following function
\[
 \Gamma_n(s)=\pi^{\iota n(n-1)/4}
             \prod_{j=0}^{n-1}\Gamma\!\left(s-\tfrac{\iota j}{2}\right).
\]

\begin{theorem}\label{thm:s8-arch}
Let $\Phi_{v}^{\lambda_v}(\cdot,s)$ be a standard section in the $\lambda_v$-th component in \eqref{eq:s8-real-types} or \eqref{eq:s8-unitary-types} such that $\Phi_{v}^{\lambda_v}(e,s)=1$. We have
\begin{equation}\label{eq:s8-arch-action}
 \left(\cM^{\psi_v}_{n,v}(s)\Phi_{v}^{\lambda_v}\right)(g,-s)
  =c_{n,v}(s,\lambda_v)\,\Phi_{v}^{\lambda_v}(g,-s),
\end{equation}
where the meromorphic coefficient $c_{n,v}(s,\lambda_v)$ is given by
\begin{equation}\label{eq:s8-arch-c}
 c_{n,v}(s,\lambda_v)=
 \frac{e^{-\pi i\sum_j l_j(\lambda_v)/2}\,
  2^{\,n(1-\iota s)+\iota n(n-1)/4}\pi^n\Gamma_n(\iota s)}
 {\displaystyle\prod_{j=1}^n
   \Gamma\!\left(\frac{1+\iota s+\eta_j(\lambda_v)}{2}\right)
   \Gamma\!\left(\frac{1+\iota s-\eta_j(\lambda_v)}{2}\right)} .
\end{equation}
\end{theorem}
\begin{proof}
Since the intertwining operator is $\mathrm{G}_{n}(F_v)$-equivariant, the multiplicity one in the summation \eqref{eq:s8-real-types} and \eqref{eq:s8-unitary-types} implies the existence of the meromorphic function $c_{n,v}(s,\lambda_v)$ in \eqref{eq:s8-arch-action}. We compute it first for $\mathrm{Re}(s)$ sufficiently large.

Define $\delta_v=(\iota(a_v-b_v)/2,\cdots,\iota(a_v-b_v)/2)$ to be the scalar weight. We first compute $c_{n,v}(s,\delta_v)$. Notice that the irreducible representation $W_{\delta_v}$ is $1$-dimensional and is given by a character on $K_{n,v}$ by \cite[(3.11)]{GS}. Take $b\in N_n(F_v)$ with eigenvalues $b_1,\ldots,b_n$, and put
\[
 \sigma+\tau=\iota s-1-\iota(n-1)/2,\qquad\sigma-\tau=\delta_v.
\]
By the Iwasawa decomposition
\[
 \Phi_v^{\delta_v}(\underline{w}_n^{-1}\underline{n}(b),s)
 =
 \prod_{j=1}^n
 (b_j+i)^{-\sigma-1-\iota(n-1)/2}
 (b_j-i)^{-\tau-1-\iota(n-1)/2},
\]
with principal arguments, as in \cite[\S3]{GS}. Evaluating the intertwining integral at the identity thus gives Shimura's matrix integral \cite{Shi82} at $y=I_n$ and $T=0$. Hence \cite[(1.25), (1.31)]{Shi82} gives
\[
 c_{n,v}(s,\delta_v)=
 \frac{e^{-\pi i n\delta_v/2}
       2^{\,n(1-\iota s)+\iota n(n-1)/4}\pi^n\Gamma_n(\iota s)}
      {\displaystyle\prod_{j=1}^n
       \Gamma(1+\sigma+\iota(n-j)/2)
       \Gamma(1+\tau+\iota(j-1)/2)}.
\]

For the general $\lambda_v$, let $H_v=K_{n,v}\cap P(F_v)$ and $\mathrm{d}h$ be the Haar measure on $H_v$ such that the total volume of $H_v$ is $1$. Taking the average
\[
 \widetilde{\Phi}_v^{\lambda_v}(g,s)=\int_{H_v}\chi_{\delta_v}(h)^{-1}\Phi_v^{\lambda_v}(gh,s)\,\mathrm{d}h.
\]
The resulting standard section $\widetilde{\Phi}_v^{\lambda_v}$ still belongs to the $\lambda_v$-component and transforms on the right under $H_v$ by $\chi_{\delta_v}$. We may therefore use this average to compute
$c_{n,v}(s,\lambda_v)$.

Let $\mu_{v,j}=(l_j(\lambda_v)-\iota(a_v-b_v)/2)/2$. The quotient $\widetilde{\Phi}_v^{\lambda_v}/\Phi_v^{\delta_v}$ is bi-$H_v$-invariant and determined by its restriction to $K_{n,v}$. The quotient is therefore the normalized spherical function of either the highest weight $2\mu_v$ in case 1 or the representation $W_{\mu_v}\boxtimes W_{\mu_v}^{\vee}$ in case 2 by \cite[\S3.3, (3.8)--(3.9)]{Ner07}. Let $z_j=(b_j-i)/(b_j+i)$. By \cite[\S1.1, (1.2)--(1.3)]{OO98},
\[
 \frac{\widetilde{\Phi}_v^{\lambda_v}
          (\underline{w}_n^{-1}\underline{n}(b),s)}
      {\Phi_v^{\delta_v}(\underline{w}_n^{-1}\underline{n}(b),s)}
 =
 \frac{P_{\mu_v}(z_1,\ldots,z_n;\iota/2)}
      {P_{\mu_v}(1,\ldots,1;\iota/2)}
\]

Write $z_j=e^{i\theta_j}$. The Weyl integration formula implies that
\begin{equation}\label{eq: weight formula}
    \Phi_v^{\delta_v}(\underline{w}_n^{-1}\underline{n}(b),s)\mathrm{d}\underline{n}(b)=\prod_{j=1}^n(1-z_j)^\sigma(1-\overline{z_j})^\tau
 \prod_{r<j}|z_r-z_j|^\iota\,
 \mathrm{d}\theta_1\cdots\mathrm{d}\theta_n,\qquad\theta_j\in[0,2\pi].
\end{equation}
 Let $L_{\mu_v}$ denote the integral of $P_{\mu_v}(z_1,\ldots,z_n;\iota/2)$ against \eqref{eq: weight formula} over $[0,2\pi]^n$. Therefore
\begin{equation}\label{eq: quotient of c}
 \frac{c_{n,v}(s,\lambda_v)}{c_{n,v}(s,\delta_v)}
 =
 \frac{L_{\mu_v}}{P_{\mu_v}(1,\ldots,1;\iota/2)L_{\boldsymbol{0}}}.
\end{equation}
The integral $L_{\mu_v}$ is computed explicitly in \cite[Proposition 3.3]{Ner07} for each dominant weight $\mu_v$. The number $P_{\mu_v}(1,\ldots,1;\iota/2)=v_{\mu_v}/v_{\boldsymbol{0}}$ is computed in \cite[(6.4)]{OO98}, we obtain
\[
 \frac{c_{n,v}(s,\lambda_v)}{c_{n,v}(s,\delta_v)}
 =
 (-1)^{\sum_j\mu_{v,j}}
 \prod_{j=1}^n
 \frac{\Gamma(1+\sigma+\iota(n-j)/2)
       \Gamma(1+\tau+\iota(j-1)/2)}
      {\Gamma(1+\sigma+\iota(n-j)/2+\mu_{v,j})
       \Gamma(1+\tau+\iota(j-1)/2-\mu_{v,j})}.
\]
This proves \eqref{eq:s8-arch-c}, and meromorphic continuation gives \eqref{eq:s8-arch-action} for all $s$.
\end{proof}

\subsection{The global functional equation for a \texorpdfstring{$\psi$}{psi}-simple vertex lattice}\label{sec:s8-global}
Let $M\subset V$ be a $\psi$-simple vertex lattice of full rank, i.e., $M\otimes_{\mathcal{O}_F}F=V$ and $M_v\coloneqq M\otimes_{\mathcal{O}_F}\mathcal{O}_{F_v}$ is a $\psi_v$-simple vertex lattice
at every finite place $v$. 
Define
\begin{equation}\label{eq:s8-index}
 \mathcal{A}(M)=\{M'\supseteq M : M'\text{ is a $\psi$-simple vertex lattice in }V\}.
\end{equation}
For each finite place $v$, define $\mathcal{A}_v(M)=\{M_v'\supseteq M_v : M_v'\text{ is a $\psi_v$-simple vertex lattice in }V_v\}$.
Since for almost all finite places $v$, the lattice $M$ is $\psi_v$-self dual at $v$, the set $\mathcal{A}_v(M)=\{M_v\}$.
\begin{lemma}\label{lem: local-global correspondence}
    Let $M\subset V$ be a $\psi$-simple vertex lattice of full rank. There is a bijection between the following sets:
    \begin{equation}
         \mathcal{A}(M)\xrightarrow{\ \sim\ }\prod_{v\nmid\infty}\mathcal{A}_v(M_v),
 \qquad M'\longmapsto(M'_v)_{v\nmid\infty}.
    \end{equation}
    The inverse map sends $(M_v')_{v\nmid\infty}$ to $M'\coloneqq\{x\in V:x\otimes1\in M_v'\textup{ for all $v\nmid\infty$}\}$.
\end{lemma}
\begin{proof}
    This is proved by \cite[Theorem 9.4.9 and Lemma 9.5.3]{Voi21}.
\end{proof}

At each real place $v$, for a dominant weight $\lambda_v$ occurring in in \eqref{eq:s8-real-types} or \eqref{eq:s8-unitary-types}, take $\Phi_{v}^{\lambda_v}(\cdot,s)$ to be a standard section such that $\Phi_{v}^{\lambda_v}(e,s)=1$. For $\lambda=(\lambda_v)_{v\vert \infty}$ where each $\lambda_v$ is such a dominant weight, define
\begin{equation}
    \Phi_{\infty}^\lambda(\cdot,s)\coloneqq\otimes_{v\vert \infty}\Phi_{v}^{\lambda_v}(\cdot,s).
\end{equation}
For $M'\in\mathcal{A}(M)$, define
\begin{equation}\label{eq:s8-section}
 \Phi_{M'^n}^\lambda(\cdot,s)=
 \Phi_{\infty}^\lambda(\cdot,s)\otimes\left(\otimes_{v\nmid\infty}'\Phi_{M_v'^n}(\cdot,s)\right),
\end{equation}
where $\Phi_{M_v'^n}$ is defined in \S\ref{sec: vertex lattice and sections} as $\lambda_{v,s}(\boldsymbol{1}_{M_v'^n})$.

\begin{theorem}\label{thm: main theorem global}
Let $\lambda=(\lambda_v)_{v\vert \infty}$ where each $\lambda_v$ is a dominant weight occurring in in \eqref{eq:s8-real-types} or \eqref{eq:s8-unitary-types}. Let $M$ be a $\psi$-simple vertex lattice, and $M'\in\mathcal{A}(M)$.
Define
\begin{equation}\label{eq:s8-coeff}
 c_n^M(s,\lambda,M')
 = |\disc(F/\Q)|^{-\dim N_n/2}
   \prod_{v\nmid\infty} c_n^{M_v[\psi_v]}(s,M'_v[\psi_v])
   \prod_{v\mid\infty} c_{n,v}(s,\lambda_v),
\end{equation}
The product is initially taken for $\mathrm{Re}(s)$ sufficiently large and continued meromorphically. Then
\begin{equation}\label{eq:s8-section-fe}
 \left(\cM_n^\psi(s)\Phi_{M^n}^\lambda\right)(g,-s)=\sum_{M'\in\mathcal{A}(M)}c_n^M(s,\lambda,M')\Phi_{M'^n}^\lambda(g,-s).
\end{equation}
\end{theorem}
\begin{proof}
    By definition, $\cM_n^\psi(s)=\otimes_v\cM^{\psi_v}_{n,v}(s)$. We will compute each piece $\cM_{n,v}^{\psi_v}(s)$ and combine them together.
    For a finite place $v$, \eqref{local-conj-psi} implies that
    \begin{equation}
        \left(\mathcal{M}_{n,v}^{\psi_v}(s)\Phi_{M_v^{n}}\right)(g_v,-s)=\sum\limits_{M_v'\in \mathcal{A}_v(M_v)}c_n^{M_v[\psi_v]}(s,M_v^\prime[\psi_v])\cdot\Phi_{M_v^{\prime n}}(g_v,-s)\cdot\vert\mathfrak d_v\vert_v^{\dim N_n/2}
    \end{equation}
    Notice that the norm--discriminant identity gives $\prod_{v\nmid\infty}\vert\mathfrak d_v\vert_v=|\disc(F/\Q)|^{-1}$. Hence
    \begin{equation}\label{eq: finite section global}
        \begin{aligned}
            &\left(\otimes_{v\nmid\infty}\cM^{\psi_v}_{n,v}(s)\Phi_{M_v^n}\right)(g_f,-s)=\\&\qquad\qquad\qquad|\disc(F/\Q)|^{-\dim N_n/2}\sum\limits_{M'\in \mathcal{A}(M)}\prod_{v\nmid\infty} c_n^{M_v[\psi_v]}(s,M'_v[\psi_v])\left(\otimes_{v\nmid\infty}\Phi_{M_v'^n}\right)(g_f,-s)
        \end{aligned}
    \end{equation}
by Lemma \ref{lem: local-global correspondence}.
Then \eqref{eq:s8-section-fe} follows from \eqref{eq: finite section global} and Theorem \ref{thm:s8-arch}.
\end{proof}
\begin{corollary}\label{cor: fe of Eisen}
    Under the same setup as Theorem \ref{thm: main theorem global}, we have
    \begin{equation}
        E(g,s,\Phi_{M^n}^\lambda)=\sum_{M'\in\mathcal{A}(M)}c_n^M(s,\lambda,M')E(g,-s,\Phi_{M'^n}^\lambda).
    \end{equation}
\end{corollary}
\begin{proof}
    It follows from the functional equation $E(g,s,\Phi)=E(g,-s,\cM^\psi_{n}(s)\Phi)$ and Theorem \ref{thm: main theorem global}.
\end{proof}

\bibliographystyle{alpha}
\bibliography{reference}
\end{document}